\documentclass[11pt,reqno]{amsart}
\usepackage[a4paper,left=2.5cm,right=2.5cm,top=3cm,bottom=2cm]{geometry}
\usepackage{amsmath,amssymb}
\usepackage{float}
\usepackage{graphicx}
\usepackage[colorlinks=true, linkcolor=blue,%
citecolor=red, urlcolor=blue, pdfstartview={}]{hyperref}
\hypersetup{pdftitle={Normal forms, sharp recovery, and finite presentability for Berele actions},
  pdfkeywords={Berele insertion, King tableaux, plactic monoid, action congruences, normal forms, tableau recovery, finite presentability}}

\theoremstyle{plain}
\newtheorem{theorem}{Theorem}[section]
\newtheorem{lemma}[theorem]{Lemma}
\newtheorem{proposition}[theorem]{Proposition}
\newtheorem{corollary}[theorem]{Corollary}

\theoremstyle{definition}
\newtheorem{definition}[theorem]{Definition}
\newtheorem{example}[theorem]{Example}

\numberwithin{equation}{section}

\makeatletter
\newcommand{\VisualPanelLabel}[3]{%
  \begingroup
    \edef\@currentlabel{\getrefnumber{#1}(#2)}%
    \edef\@currentHref{\getrefbykeydefault{#1}{anchor}{}}%
    \label{#3}%
  \endgroup
}
\makeatother

\newcommand{\PA}{P_{\mathrm A}}
\newcommand{\PB}{P_{\mathrm B}}
\newcommand{\sh}{\operatorname{sh}}
\newcommand{\rw}{\operatorname{row}}
\newcommand{\cw}{\operatorname{col}}
\newcommand{\ct}{\operatorname{ct}}
\newcommand{\Z}{\mathbb Z}
\newcommand{\N}{\mathbb Z_{\ge 0}}

\title[Berele action congruences]
{Normal forms, sharp recovery, and finite presentability for Berele actions}

\author{Shaolong Han}
\address{Department of Mathematics, Shantou University, Shantou 515821, People's Republic of China}
\email{slhan@stu.edu.cn}

\subjclass[2020]{Primary 20M05; Secondary 05E10, 05A05}
\keywords{Berele insertion, King tableaux, plactic monoid, action congruences, normal forms, tableau recovery, finite presentability}

\usepackage{xcolor}
\usepackage{ytableau}
\ytableausetup{centertableaux,centerboxes,boxsize=15pt,boxframe=.45pt}
\newcommand{\hole}{\bigcirc}
\colorlet{entryshade}{black!15}
\colorlet{pathshade}{black!25}
\newcommand{\RunTableau}[1]{\begin{ytableau}[\scriptstyle]#1\end{ytableau}}
\newcommand{\FitTableauCell}[1]{\resizebox{14pt}{!}{\(\scriptstyle #1\)}}

\begin{document}
\raggedbottom

\begin{abstract}
In this paper, we characterize pairs of words that act identically by Berele insertion on every King tableau of a given rank. In rank $n$, equal actions force the ordinary insertion tableaux, after deletion of all full columns, to agree on the first $n+1$ letters of the alphabet. This cutoff is sharp for $n\ge2$. We construct a complete invariant for the action in the form of a vector of Laurent polynomials whose support size is bounded in terms of $n$ alone. We prove that the resulting action monoid is finitely presented if and only if $n\le2$. In rank three, we construct pairs of arbitrarily long equivalent words that differ only in the order of their first two letters. No sequence of shorter valid substitutions connects the two words, even when full-column moves are allowed freely.
\end{abstract}

\maketitle

\section{Introduction}

\subsection{Row insertion and Berele actions}

Schensted row insertion \cite{Schensted} defines an action of words
on semistandard Young tableaux. Knuth \cite{Knuth} proved that two
words have the same insertion tableau precisely when they are
related by Knuth moves. These moves define the plactic monoid
\cite{Fulton} and are valid in every context. Thus the image of
the empty tableau determines the action on all tableaux.

Berele \cite{Berele} adapted row insertion to King's tableau model
for symplectic characters \cite{King}. A letter may cancel its
barred partner, in which case a cell is removed by jeu de taquin.
In their work on the RSK correspondence for King tableaux,
Kobayashi and Matsumura \cite{KM} proved that two words are
Knuth equivalent in type \(C\) if and only if Berele insertion
from the empty tableau gives the same tableau for both.

This equivalence is preserved under a common suffix but may fail
under a common prefix. Number the King alphabet in increasing order
from \(1\) to \(2n\). In rank two the word \(21\) fixes the empty
tableau but erases the column obtained by inserting \(43\).

We determine which pairs remain equivalent after every common
prefix. Since every King tableau arises from its row word \cite{KM},
this amounts to deciding when two words act identically on all
rank-\(n\) King tableaux. The resulting relation \(\sim_n\) is the
largest two-sided congruence contained in type-\(C\) Knuth equivalence.
Ordinary Knuth moves preserve the action, so the action monoid
\(M_n\) is a quotient of the plactic monoid.

\subsection{Results}

We prove that equality in \(M_n\) is decidable in every rank
and that \(M_n\) is finitely presented if and only if \(n\le2\)
(Theorem~\ref{thm:main} and Corollary~\ref{cor:finite-presentation}).
For comparison, Lecouvey's symplectic plactic monoid
\cite{Lecouvey}, defined using Kashiwara--Nakashima tableaux
\cite{KN}, admits a finite convergent presentation in every rank
\cite{CGM,Hage}.

Deleting full columns from an ordinary insertion tableau preserves
the Berele action. From the action we recover the content of the
reduced tableau, the multiplicity of each \(j\) in row \(j\), and
the subtableau on the first \(n+1\) letters
(Theorem~\ref{thm:content} and Corollary~\ref{cor:frozen}).

Greene's theorem recovers ordinary insertion shapes from disjoint
weakly increasing subsequences \cite{Fulton,Greene}. In Berele
insertion, a single cancellation can affect several rows.
To recover the shape on the first \(j\) letters for
\(3\le j\le n+1\), we restrict the action to the first \(j-1\) pairs
(Lemma~\ref{lem:paired-restriction}) and evaluate it on a staircase
tableau. When the constant blocks are at least as long as the input
word, the changes in row lengths and the known content give parts
\(3,\ldots,j\) of the shape (Theorem~\ref{thm:stairs}).
A separate first-row test and the size of the subtableau
give the other two.

Using Watanabe's interpretation of Berele insertion via quantum
symmetric pairs of type AII \cite{W25,W26}, we prove a rectangular
complement identity (Lemma~\ref{lem:cap-weight}). Suppose every
column of an ordinary tableau contains the largest \(s\) letters,
\(1\le s<n\). The first \(s\) row lengths after Berele insertion
of its row word agree with those of the rotated complement of its
shape in the \(2n\)-row rectangle of the same width.
The staircase construction extends each column and the rectangle
by the same amount, preserving this complement.

Choffrut's grammic monoid \cite{Choffrut} records the action of
ordinary insertion on a single row. To prove sharpness, we determine
which members of a particular subfamily of the four-letter grammic
relations studied by Luo, Xie, and Zhang \cite{LXZ} hold in \(M_n\).
Proposition~\ref{prop:sharp} and ordinary Knuth equivalence give
\[
j21i\sim_n21ji
\quad\Longleftrightarrow\quad j\ge n+2
\qquad(n\ge2,\quad 2\le i<j\le2n).
\]
At \(j=n+2\) the two ordinary tableaux are already reduced and place
\(j\) in rows three and two, respectively. Together with recovery,
this yields sharp stabilization. For \(H\ge3\), the least rank at
which action equivalence agrees with Knuth equivalence on all words
over the first \(H\) letters is \(H-1\)
(Corollary~\ref{cor:bounded-alphabet-stability}).

These four-letter relations show that distinct reduced tableaux
can induce the same action. Ordinary plactic monoids of finite rank
admit faithful tropical representations \cite{JK} and an interpretation
in Presburger arithmetic \cite{Turaev}. Our complete invariant for
\(M_n\) is a vector of Laurent polynomials with support size bounded
in terms of \(n\) alone. After precomputation at fixed rank, a bounded
number of integer operations suffices to compute this vector from
the row multiplicities of the reduced tableau
(Theorem~\ref{thm:main}).

At fixed rank, row words have a bounded number of constant runs.
Applying the interlacing rules \cite{CM,Nteka} to whole runs gives
the displacement of the initial tableau. Extended by zero outside
the interlacing cone, it is affine on the lattice points of each
cell of a hyperplane arrangement with fixed normals.
A product of directional second differences annihilates it outside
fixed-radius neighborhoods of the vertices. On generating series
this amounts to multiplication by a nonzero Laurent polynomial,
so the remaining terms determine the entire action.

We obtain computable canonical representatives and an effective
semilinear description of \(\sim_n\) in row multiplicities.
The Knuth relations, full-column deletion, and finitely many affine
relation schemes generate \(\sim_n\) (Corollary~\ref{cor:normal}).
A single scheme can produce arbitrarily long relations. We therefore
ask whether valid relations of bounded length suffice.

In rank one the relation \(21=\varepsilon\) suffices. In rank two
the Knuth relations, full-column deletion, and the two relations
\(4212=2412\) and \(4213=2413\) present \(M_2\)
(Theorem~\ref{thm:rank-two-finite}). In rank three we prove
\[
463\,5^k2^k3\sim_3 643\,5^k2^k3\qquad(k\ge1).
\]
Only the first two letters change, yet every derivation by valid
relations requires one of length at least \(2k+4\), even with
free full-column moves (Theorem~\ref{thm:rank3-nonfinite}).

To control arbitrarily long intermediate words, we erase all
\(1\)'s and delete the full columns of the ordinary insertion
tableau on the remaining alphabet. The endpoints project to
distinct tableaux differing only in the row of a single \(6\).
Every intermediate word projects to one of them
(Lemmas~\ref{lem:contract} and~\ref{lem:contract-family}).
At a step connecting the two tableaux, we remove the common contexts
by synchronized reverse row and column insertion. Each remaining
factor has length at least \(2k+4\) (Lemma~\ref{lem:contract-degree}).

Each lift to the next rank doubles the word length. To descend,
we erase all \(1\)'s and record the letters bumped from an initially
empty first row, subtracting two from each. This sends derivations
to the preceding rank without increasing relator lengths and recovers
the original endpoints up to Knuth equivalence
(Lemmas~\ref{lem:descent} and~\ref{lem:lift}).
Thus for each \(n\ge3\) we obtain relations of arbitrarily large
length \(L\) requiring a relator of length at least \(2^{3-n}L\)
(Theorem~\ref{thm:nonfinite-all-ranks}).

Since these pairs have equal content, the congruence requiring
both equal actions and equal content is also not finitely generated
for \(n\ge3\). It contains Knuth equivalence and preserves the
lengths of longest weakly increasing subsequences on every alphabet
interval (Corollary~\ref{prop:interval-first-rows}). Hence it is
contained in grammic equivalence \cite{JM}. With \(i=2\), the
choices \(j=n+2\) and \(j=3\) in the four-letter family witness
the two strict inclusions, respectively. 

\subsection{Organization}

Section~\ref{sec:preliminaries} develops the grouped insertion rules.
Section~\ref{sec:laurent} constructs the Laurent normal form and the
affine relation schemes. Section~\ref{sec:staircase} proves sharp
recovery and stabilization. Section~\ref{sec:finite-presentation}
gives the low-rank presentations and proves the relator-length bounds.

\section{Tableaux and the action}\label{sec:preliminaries}
\setlength{\abovedisplayskip}{4.25pt plus 4.5pt minus 2pt}
\setlength{\belowdisplayskip}{\abovedisplayskip}

\subsection{Notation and insertion}

Fix a positive integer \(n\) and put \(h=2n\) in Sections~\ref{sec:preliminaries}--\ref{sec:staircase}.
Write \([a,b]=\{j\in\Z:a\le j\le b\}\) and \([b]=[1,b]\).
Identify \([h]\) in order with the King alphabet
\[
1<\bar1<2<\bar2<\cdots<n<\bar n.
\]
We use numerical indices in text and diagrams unless stated otherwise.
A panel or tableau with barred letters uses King notation throughout.
For an alphabet \(I\), let \(I^*\) be the free monoid with empty word
\(\varepsilon\). Set \(x_+=\max(x,0)\) and write \(\mathbf1_E\)
for the indicator of \(E\).

Ordinary tableaux are straight semistandard Young tableaux on \([h]\)
unless specified otherwise. Rows increase weakly, columns strictly.
Write \(T(i,j)\) for the entry in cell \((i,j)\).

\begin{definition}\label{def:King-tableau}
	A \emph{King tableau of rank \(n\)} is a semistandard Young
	tableau of straight shape on the King alphabet, with at most
	\(n\) rows, such that every entry in row \(i\) is at least
	\(i\) in the alphabet order.
\end{definition}

In numerical indices, the row condition in
Definition~\ref{def:King-tableau} is \(T(i,j)\ge 2i-1\)
for every cell \((i,j)\).

\begin{example}
	The following is a King tableau of rank \(4\)
	and shape \((6,5,4,2)\).
	\[
	\begin{ytableau}
		1      & \bar1 & 2     & 2     & \bar2 & 3\\
		\bar2  & \bar2 & 3     & 3     & \bar3\\
		3      & \bar3 & \bar3 & 4\\
		\bar4  & \bar4
	\end{ytableau}
	\]
\end{example}

Write \(\sh(T)\) for the shape padded by zeros and \(\varnothing\)
for the empty tableau or partition. A word, tableau or row block
(contiguous row segment) \(X\) has content \(\ct(X)=(\ct_a(X))_{a\in[h]}\),
where \(\ct_a(X)\) counts the \(a\)'s in \(X\).
Use \(|\cdot|\) for length or size and \(X+c\) for entrywise translation by \(c\in\Z\).

Number rows \(T_i\) from the top, with \(T_i=\varepsilon\) if absent.
Write \(T=(T_1;T_2;\ldots)\), \(T_{>i}=(T_{i+1};T_{i+2};\ldots)\)
and \((R;T)=(R;T_1;T_2;\ldots)\) for a row \(R\).
Let \(X|_I\) retain the entries in \(I\subseteq[h]\).
Content and restriction use the current alphabet.
For \(0\le a\le h\), put
\[
\begin{aligned}
	X_{\le a}&=X|_{[1,a]}, &
	X_{<a}&=X|_{[1,a-1]}, &
	U_{>a}&=U|_{[a+1,h]}\quad(U\text{ a row}),\\
	T_{i,\le a}&=(T_i)_{\le a}, &
	T_{i,<a}&=(T_i)_{<a}.
\end{aligned}
\]

The row word \(\rw(T)\) reads rows from bottom to top, each from left to right.
The column word \(\cw(T)\) reads columns from left to right, each from bottom to top.
We identify a column with its entry set and list its vertical blocks from top to bottom.
Write \(R_j\) for the \(j\)-th letter of a row block \(R\) and \(a^m\) for \(m\) copies of \(a\).
Compare words and blocks with letters entrywise.
``Through \(a\)'' means restricted to letters \(\le a\).

In diagrams, expand boxed blocks to locate columns, omit empty blocks
and retain the original row numbers.
Write \(\hole\) for a hole and \(u\downarrow_r\) for the word \(u\)
passed to row \(r\), omitting \(r\) for the next row.
Read east and south slides \(\mathrm E,\mathrm S\)
from left to right.

For an ordinary tableau \(T\) and \(x\in[h]\), the row insertion
\(T\leftarrow x\) starts with \(i=1\) and \(a=x\).
In row \(R=T_i=R_1\cdots R_\ell\), define the
\emph{insertion cut} by
\[
c=\min\bigl(\{j\in[1,\ell]:R_j>a\}\cup\{\ell+1\}\bigr).
\]
If \(c=\ell+1\), append \(a\) and stop.
Otherwise replace \(b=R_c\) by \(a\) and insert the bumped letter \(b\)
into row \(i+1\).
The letters bumped from a row, in order, form its \emph{emission}.

\begin{definition}[Berele insertion]\label{def:berele-insertion}
	For a rank-\(n\) King tableau \(T\) and \(x\in[h]\),
	Berele insertion \(T\xleftarrow{\mathrm B}x\) follows
	ordinary row insertion with the following exception.
	
	If \(a=2i-1\) would bump \(b=2i\) in row \(i\),
	terminate the bumping process by \emph{cancellation}.
	Replace \(b\) by \(a\) and remove the leftmost \(a\)
	in row \(i\), leaving a hole at \((i,1)\).
	
	While the hole has an east or south neighbor, move the
	smaller neighbor into the hole, choosing the south neighbor
	in a tie and treating a missing neighbor as \(+\infty\).
	The vacated cell becomes the new hole.
	Delete the hole when it reaches an outer corner.
\end{definition}

\begin{figure}[H]
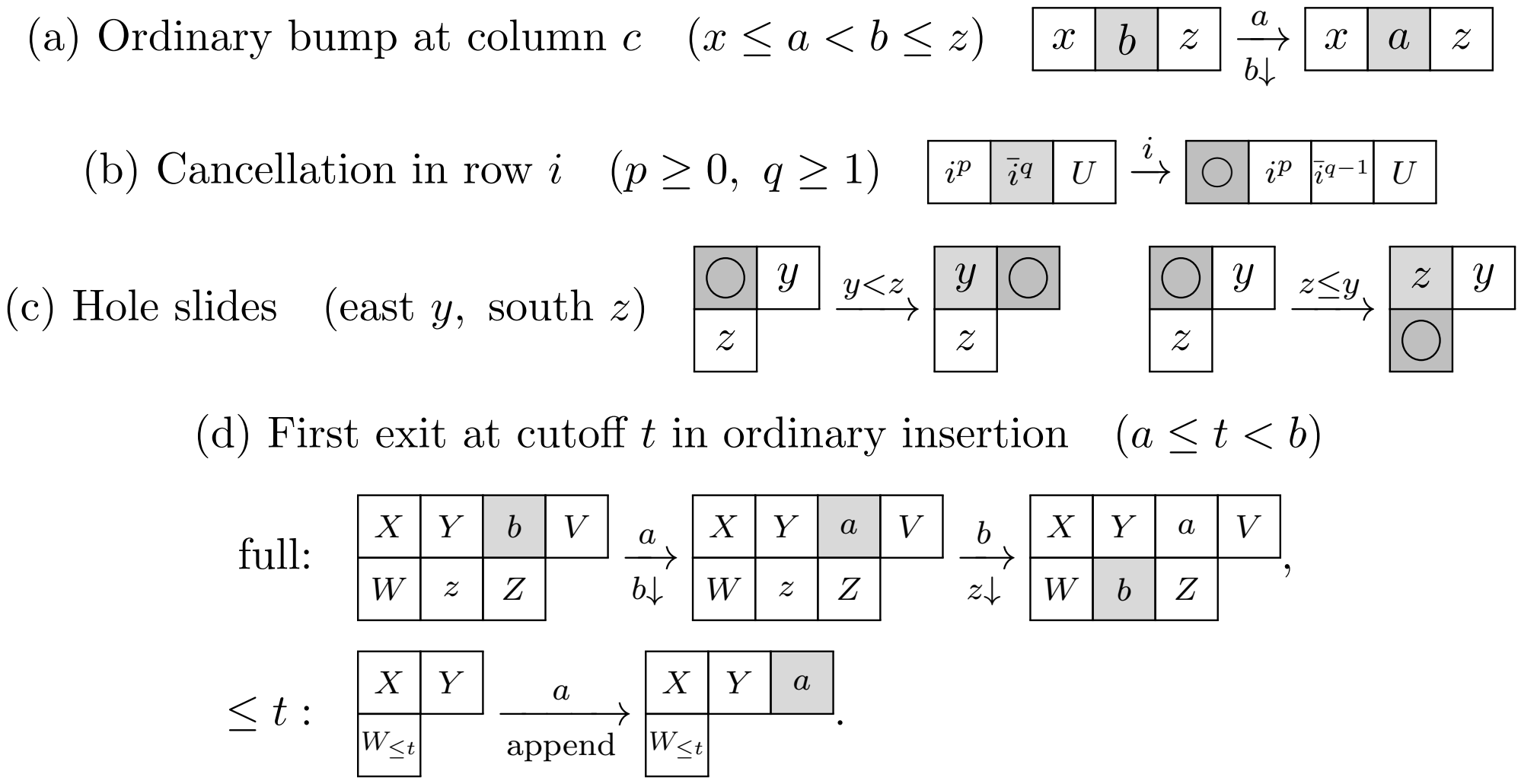

	\centering
	\[
	\begin{gathered}
		\text{(a) Ordinary bump at column }c
		\quad(x\le a<b\le z)\quad
		\begin{ytableau}
			x & *(entryshade)b & z
		\end{ytableau}
		\xrightarrow[b\downarrow]{a}
		\begin{ytableau}
			x & *(entryshade)a & z
		\end{ytableau}
		\\[6pt]
		\text{(b) Cancellation in row }i
		\quad(p\ge0,\ q\ge1)\quad
		\RunTableau{i^p & *(entryshade)\bar i^q & U}
		\xrightarrow{i}
		\RunTableau{*(pathshade)\hole & i^p &
			\FitTableauCell{\bar i^{q-1}} & U}
		\\[6pt]
		\text{(c) Hole slides}
		\quad(\text{east }y,\ \text{south }z)\quad
		\begin{ytableau}
			*(pathshade)\hole & y\\ z
		\end{ytableau}
		\xrightarrow{y<z}
		\begin{ytableau}
			*(entryshade)y & *(pathshade)\hole\\ z
		\end{ytableau}
		\qquad
		\begin{ytableau}
			*(pathshade)\hole & y\\ z
		\end{ytableau}
		\xrightarrow{z\le y}
		\begin{ytableau}
			*(entryshade)z & y\\ *(pathshade)\hole
		\end{ytableau}
		\\[6pt]
		\text{(d) First exit at cutoff }t
		\text{ in ordinary insertion}
		\quad(a\le t<b)
		\\[3pt]
		\begin{aligned}
			\text{full:}\quad&
			\RunTableau{X & Y & *(entryshade)b & V\\ W & z & Z}
			\xrightarrow[b\downarrow]{a}
			\RunTableau{X & Y & *(entryshade)a & V\\ W & z & Z}
			\xrightarrow[z\downarrow]{b}
			\RunTableau{X & Y & a & V\\ W & *(entryshade)b & Z},
			\\[3pt]
			\le t:\quad&
			\RunTableau{X & Y\\ \FitTableauCell{W_{\le t}}}
			\xrightarrow[\text{append}]{a}
			\RunTableau{X & Y & *(entryshade)a\\
				\FitTableauCell{W_{\le t}}}.
		\end{aligned}
	\end{gathered}
	\]
	\caption{Local rules for ordinary and Berele insertion.}
	\label{fig:cancel-local}
	\VisualPanelLabel{fig:cancel-local}{a}{fig:cancel-local-ordinary}
	\VisualPanelLabel{fig:cancel-local}{b}{fig:cancel-local-cancellation}
	\VisualPanelLabel{fig:cancel-local}{c}{fig:cancel-local-slides}
	\VisualPanelLabel{fig:cancel-local}{d}{fig:ordinary-cutoff-exit}
\end{figure}

The output of Definition~\ref{def:berele-insertion} is a King tableau
\cite[Definition~4.2.1 and Theorem~4.2.2]{W26}.
Figure~\ref{fig:cancel-local} illustrates ordinary
and Berele insertion.
In (a), \(x,z\) are the left and right neighbors of \(b\),
when present. In (b), \(U>\bar i\) in King notation.

In (d), suppose that \(a\) bumps \(b\) in row \(i\)
with \(a\le t<b\). Set \(W=T_{i+1,\le b}\).
By column strictness,
\[
|W|\le |T_{i,<b}|=|T_{i,\le t}|=c-1.
\]
Write \(T_i=XYbV\) with \(|X|=|W|\).
If \(T_{i+1}=WzZ\), then \(b\) bumps \(z\).
If \(T_{i+1}=W\), then \(b\) appends.
\par\nobreak

For ordinary and Berele row insertion, read \(w\) from left to right and set
\[
\PA(w)=\varnothing\leftarrow w,\qquad
\PB(w)=\varnothing\xleftarrow{\mathrm B}w.
\]

For \(u,v\in[h]^*\), write \(u\sim_n v\) if
\(T\xleftarrow{\mathrm B}u=T\xleftarrow{\mathrm B}v\)
for every rank-\(n\) King tableau \(T\).
This is a two-sided congruence with quotient \(M_n=[h]^*/{\sim_n}\).

For \(0\le t\le h\), ordinary insertion satisfies
\begin{equation}\label{eq:ordinary-restriction}
	\PA(w)_{\le t}=\PA(w_{\le t}).
\end{equation}
For \(x\le t\), the insertions of \(x\) into \(T\) and \(T_{\le t}\)
follow the same path until both append or the insertion into \(T\)
bumps a letter greater than \(t\). In the latter case the insertion into
\(T_{\le t}\) appends (Figure~\ref{fig:ordinary-cutoff-exit}).
Inputs and carries \(>t\) preserve the truncation.
Induction on \(|w|\) gives \eqref{eq:ordinary-restriction}.

\begin{example}
	In rank three, take
	\[
	T=(1\bar1\,2\,3;2\bar2\bar3;3\,3),\qquad
	w=2\bar1,
	\]
	using King letters for all entries.
	The insertion of \(2\) involves no cancellation, so
	\[
	S=T\xleftarrow{\mathrm B}2=T\leftarrow2.
	\]
	Figure~\ref{fig:berele-example-bumps} shows the first exit at the
	numerical cutoff \(t=3\). In the notation of Figure~\ref{fig:ordinary-cutoff-exit},
	we have \(a=2<3=b\) in King letters, with
	\[
	\begin{gathered}
		X=1\bar1,\quad Y=2,\quad W=2\bar2,\quad z=\bar3,\\
		V=Z=\varepsilon,\qquad W_{\le t}=2.
	\end{gathered}
	\]
	\par\nobreak
	\begin{figure}[H]
		\centering
		\[
		\begin{gathered}
			T=
			\RunTableau{1&\bar1&2&*(entryshade)3\\2&\bar2&\bar3\\3&3}
			\xrightarrow[3\downarrow_2]{2}
			\RunTableau{1&\bar1&2&*(entryshade)2\\2&\bar2&*(entryshade)\bar3\\3&3}
			\xrightarrow[\bar3\downarrow_3]{3}
			\RunTableau{1&\bar1&2&2\\2&\bar2&*(entryshade)3\\3&3}
			\xrightarrow[\text{append}]{\bar3}
			\RunTableau{1&\bar1&2&2\\2&\bar2&3\\3&3&*(entryshade)\bar3}
			=S,\\[7pt]
			T_{\le t}=
			\RunTableau{1&\bar1&2\\2}
			\xrightarrow[\text{append}]{2}
			\RunTableau{1&\bar1&2&*(entryshade)2\\2}
			=S_{\le t}.
		\end{gathered}
		\]
		\caption{Inserting the King letter \(2\) and restricting at numerical cutoff \(t=3\).}
		\label{fig:berele-example-bumps}
	\end{figure}
	
	In \(S\), \(\bar1\) bumps \(2\) in column \(3\)
	(Figure~\ref{fig:cancel-local-ordinary} with \(x=\bar1\), \(z=2\)).
	The bumped \(2\) cancels \(\bar2\) in row two
	(Figure~\ref{fig:cancel-local-cancellation} with \(i=2\), \(p=q=1\), \(U=3\)).
	Following the rule in Figure~\ref{fig:cancel-local-slides}, the hole
	moves \(\mathrm E\mathrm S\mathrm E\) (Figure~\ref{fig:berele-example-cancel}).
	\par\nobreak
	\begin{figure}[H]
		\centering
		\[
		\begin{gathered}
			S
			\xrightarrow[2\downarrow_2]{\bar1}
			\RunTableau{1&\bar1&*(entryshade)\bar1&2\\2&*(entryshade)\bar2&3\\3&3&\bar3}
			\xrightarrow[\bar2\mapsto2]{2}
			\RunTableau{1&\bar1&\bar1&2\\2&*(entryshade)2&3\\3&3&\bar3}
			\xrightarrow{\text{open hole}}
			\RunTableau{1&\bar1&\bar1&2\\*(pathshade)\hole&2&3\\3&3&\bar3}
			\xrightarrow[2<3]{\mathrm E}
			\RunTableau{1&\bar1&\bar1&2\\2&*(pathshade)\hole&3\\3&3&\bar3}
			\\[7pt]
			\RunTableau{1&\bar1&\bar1&2\\2&*(pathshade)\hole&3\\3&3&\bar3}
			\xrightarrow[3=3]{\mathrm S}
			\RunTableau{1&\bar1&\bar1&2\\2&*(entryshade)3&3\\3&*(pathshade)\hole&\bar3}
			\xrightarrow[\bar3<+\infty]{\mathrm E}
			\RunTableau{1&\bar1&\bar1&2\\2&3&3\\3&\bar3&*(pathshade)\hole}
			\xrightarrow{\text{delete hole}}
			\RunTableau{1&\bar1&\bar1&2\\2&3&3\\3&\bar3}.
		\end{gathered}
		\]
		\caption{Insertion of \(\bar1\) with cancellation in row two.}
		\label{fig:berele-example-cancel}
	\end{figure}
	
Thus $T\xleftarrow{\mathrm B}w
=(1\bar1\bar1\,2;2\,3\,3;3\bar3)$.
\end{example}

\subsection{Knuth equivalence and full columns}

On \([h]^*\) the Knuth congruence is generated by
\[
xzy\equiv_{\mathrm K}zxy \quad(x\le y<z),
\qquad
yxz\equiv_{\mathrm K}yzx \quad(x<y\le z).
\]
By Knuth's theorem \cite[Theorems~5 and~6]{Knuth} and the equivalence
of row and column words \cite[Proposition~3.2.5]{W26},
\[
u\equiv_{\mathrm K}v
\quad\Longleftrightarrow\quad
\PA(u)=\PA(v),
\qquad
\PA(\rw(Q))=\PA(\cw(Q))=Q
\]
for every ordinary tableau \(Q\).

For Berele insertion we have
\[
u\equiv_{\mathrm K}v
\quad\Longrightarrow\quad
\PB(u)=\PB(v),
\qquad
\PB(\rw(T))=\PB(\cw(T))=T
\]
for every King tableau \(T\).
For the type-\(C\) criterion see \cite[Theorem~3.17 and Corollary~3.18]{KM}.
We prove the implication directly after Lemma~\ref{lem:cap-weight}.
Inserting each row of \(T\) bumps the rows already inserted down one
place by column strictness. A letter bumped from row \(j\)
comes from a lower row of \(T\) and is at least \(2j+1\).
No cancellation occurs. The column word gives the same result by
Knuth equivalence. Prefixing \(u\equiv_{\mathrm K}v\) by \(\rw(T)\) gives
\begin{equation}\label{eq:knuth-action}
	T\xleftarrow{\mathrm B}u
	=\PB(\rw(T)u)
	=\PB(\rw(T)v)
	=T\xleftarrow{\mathrm B}v.
\end{equation}

A \emph{full} column contains every letter of the ambient alphabet,
by default \([2n]\) in rank \(n\). For positive even \(j\), set \(D_j=j(j-1)\cdots1\in[j]^*\).
Figure~\ref{fig:full-column-cancellation} shows the two
insertion rules for \(D_h\).
In Figure~\ref{fig:full-column-ordinary},
\(V\) denotes the vertical block \(k+2,\ldots,h\).
\par\nobreak
\begin{figure}[H]
	\centering
	\[
	\begin{gathered}
		\text{(a) Ordinary insertion after }a\,h\cdots(k+1),
		\quad a\in[h],\quad 1\le k<h
		\\[2pt]
		a\le k:\quad
		\RunTableau{a & *(entryshade)\FitTableauCell{k+1}\\ V}
		\xrightarrow{k}
		\RunTableau{a & *(entryshade)k\\
			*(entryshade)\FitTableauCell{k+1}\\ V}
		\qquad
		k<a:\quad
		\RunTableau{*(entryshade)\FitTableauCell{k+1} & a\\ V}
		\xrightarrow{k}
		\RunTableau{*(entryshade)k & a\\
			*(entryshade)\FitTableauCell{k+1}\\ V}
		\\[6pt]
		\text{(b) Berele insertion of \(r\) into
			\((r+1;\ldots;2r)\), last two rows}
		\quad(2\le r\le n)
		\\[2pt]
		(a,b,c)=(2r-2,2r-1,2r),\quad
		\begin{ytableau} *(entryshade)b\\ c \end{ytableau}
		\xrightarrow[b\downarrow]{a}
		\begin{ytableau} a\\ *(entryshade)c \end{ytableau}
		\xrightarrow{b}
		\begin{ytableau} a\\ *(pathshade)\hole \end{ytableau}
		\xrightarrow{\text{delete hole}}
		\begin{ytableau} a \end{ytableau}.
	\end{gathered}
	\]
	\caption{Full-column insertion.}
	\label{fig:full-column-cancellation}
	\VisualPanelLabel{fig:full-column-cancellation}{a}
	{fig:full-column-ordinary}
	\VisualPanelLabel{fig:full-column-cancellation}{b}
	{fig:full-column-berele}
\end{figure}

Starting with \(\PA(ah)=(a\,h)\), apply
Figure~\ref{fig:full-column-ordinary} for \(k=h-1,\ldots,1\).
Since \(a\) appends to the first row of \(\PA(D_h)\),
\begin{equation}\label{eq:full-column-centrality}
	\PA(D_h a)=\PA(aD_h)=(1a;2;\ldots;h)
	\qquad(a\in[h]).
\end{equation}
Hence \(D_h\) is central in the ordinary plactic monoid \([h]^*/{\equiv_{\mathrm K}}\).

For \(j=h,\ldots,n+1\), the letter entering row \(i\) is
\(j+i-1>2i-1\), since \(i\le h-j+1<j\). Thus
\[
\PB(h\cdots j)=(j;j+1;\ldots;h).
\]
For \(r=n,\ldots,2\), the letter \(r+i-1\) bumps \(r+i\)
in row \(i<r\), and \(2r-1\) cancels \(2r\) in row \(r\)
as in Figure~\ref{fig:full-column-berele}. Hence
\[
(r+1;\ldots;2r)\xleftarrow{\mathrm B}r
=(r;\ldots;2r-2).
\]
Finally, \((2)\xleftarrow{\mathrm B}1=\varnothing\).
Thus \(\PB(D_h)=\varnothing\), and
\eqref{eq:knuth-action} and \eqref{eq:full-column-centrality}
give
\begin{equation}\label{eq:full-column-neutrality}
	T\xleftarrow{\mathrm B}D_h
	=\PB(\rw(T)D_h)
	=\PB(D_h\rw(T))=T,
	\qquad D_h\sim_n\varepsilon.
\end{equation}

Write \(Q^{\mathrm{red}}\) for the tableau obtained by deleting
all full columns of an ordinary tableau \(Q\).
Call \(Q\) \emph{determinant-free} or \emph{normalized}
if \(Q=Q^{\mathrm{red}}\).
For either tableau type, set
\[
q_{i,a}(T)=\ct_a(T_i)
\qquad((i,a)\in[h]^2),
\]
with coordinates in lexicographic order.

For \(Q=\PA(w)\), column reading gives
\[
w\equiv_{\mathrm K}\cw(Q)
=D_h^{q_{h,h}(Q)}\cw(Q^{\mathrm{red}}).
\]
By \eqref{eq:knuth-action} and \eqref{eq:full-column-neutrality},
\begin{equation}\label{eq:determinant-free-representative}
	w\sim_n\rw(\PA(w)^{\mathrm{red}}).
\end{equation}
A tableau \(Q\) represents \(w\) if \(\rw(Q)\sim_n w\).
Call \(\rw(\PA(w)^{\mathrm{red}})\) the \emph{reduced row word} of \(w\).
Set \(q(w)=\bigl(q_{i,a}(\PA(w)^{\mathrm{red}})\bigr)_{i,a}\).

\subsection{Interlacing coordinates and growth rules}

The \(d=n(n+1)\) \emph{admissible} pairs \((a,i)\) satisfy
\(1\le a\le h\) and \(1\le i\le\lceil a/2\rceil\).
They index the coordinates of \(x\) in lexicographic order.
Set \(x_{a,i}=0\) for all other pairs and put
\[
\mathcal K_n=\{x\in\mathbb R_{\ge0}^d:
x_{a+1,i+1}\le x_{a,i}\le x_{a+1,i}
\ \text{for admissible }(a,i)\text{ with }a<h\}.
\]
Level \(a\) records \(\sh(T_{\le a})\). The bijection between rank-\(n\)
King tableaux and \(\mathcal K_n\cap\Z^d\) is given by
\[
x_{a,i}(T)=|T_{i,\le a}|,\qquad
q_{i,a}(T)=x_{a,i}(T)-x_{a-1,i}(T).
\]
To invert this map, list the letters of each row in weakly increasing order
with these multiplicities. Interlacing gives column strictness and the zero
convention gives the King condition.
For the row counts \(q=(q_{i,a}(Q))_{i,a}\) of an ordinary tableau \(Q\),
define
\[
F_q(x(T))=x(T\xleftarrow{\mathrm B}\rw(Q)).
\]

At an admissible pair \((a,i)\), a positive unit attempts to add a cell
to row \(i\) at level \(a\), and a negative unit removes one.
A run \((\sigma,a,i,s)\) groups \(s\in\Z_{>0}\) consecutive units
of sign \(\sigma\in\{+1,-1\}\) at \((a,i)\).
Consider only runs generated as follows.
In decreasing order of \(r\), then increasing order of \(a\), start one
run \((+,a,1,s)\) per pair \((r,a)\) with \(s=q_{r,a}(Q)>0\).
At level \(h\), add \(\sigma s\) to \(x_{h,i}\) and end the run.
For \(a<h\), put \(b=a+1\) and compute before updating
\begin{align}
	g_+&=x_{b,i}-x_{a,i},\quad
	c_+=\min\{s,g_+\},\quad  e_+=s-c_+,
	\label{eq:grouped-positive}\\
	g_-&=x_{a,i}-x_{b,i+1},\quad
	c_-=\min\{s,g_-\},\quad e_-=s-c_-.
	\label{eq:grouped-negative}
\end{align}
Apply the increment \(\Delta x_{a,i}\) in Table~\ref{tab:grouped-updates}.
Process the nonempty runs in the last column (the \emph{children})
from left to right, completing each child and its descendants in turn.
\par\nobreak
\begin{table}[H]
	\centering
	\[
	\begin{array}{|c|c|l|}
		\hline
		\text{run} & \Delta x_{a,i} & \text{child runs}\\ \hline
		+,\ a\ne 2i-1 & s
		& (+,b,i+1,c_+),\quad(+,b,i,e_+)\\ \hline
		+,\ a=2i-1 & e_+
		& (-,b,i,c_+),\quad(+,b,i,e_+)\\ \hline
		- & -s
		& (-,b,i,c_-),\quad(-,b,i+1,e_-)\\ \hline
	\end{array}
	\]
	\caption{Updates at level \(a\) and child runs at level \(b=a+1\).}
	\label{tab:grouped-updates}
\end{table}

We first verify Table~\ref{tab:grouped-updates} for \(s=1\) and \(a<h\).
For each unit, let \(T\) be the tableau before the corresponding letter is inserted.

At a positive unit, the letter \(u\) entering row \(i\) satisfies
\[
2i-1\le u\le a,\qquad T_{i,\le u}=T_{i,\le a}.
\]
Initially \(u=a\). If \(g_+=0\), the same \(u\) continues in
row \(i\) at level \(b\), where \(b\ge2i\) precludes cancellation.
Suppose \(g_+>0\). The first entry greater than \(u\) is \(b\).
If \(a>2i-1\), this \(b\) enters row \(i+1\)
(Figure~\ref{fig:cancel-local-ordinary}).
If \(a=2i-1\), then \(u=a\) cancels \(b=2i\)
(Figure~\ref{fig:cancel-local-cancellation}).
Since \(x_{b,i+1}=0\), the hole stays in row \(i\) through \(b\).
Thus \(x_{a,i}\) is unchanged and \(x_{b,i}\) decreases by one.

At a negative unit the hole has reached an outer corner
\((i,c)\) through \(a\), where \(c=x_{a,i}>x_{a,i+1}\)
before the decrement. The \(g_+\) cells immediately to its right
through \(b\) all contain \(b\) (Table~\ref{tab:negative-unit-cut}).
\par\nobreak
\begin{table}[H]
	\centering
	\[
	\begin{array}{|c|c|c|}
		\hline
		g_- & \text{hole path through }b & \text{row losing a cell through }b\\ \hline
		\rule[-9pt]{0pt}{23pt}>0 &
		\RunTableau{*(pathshade)\hole & b^{g_+}}
		\xrightarrow{\mathrm E^{g_+}}
		\RunTableau{b^{g_+} & *(pathshade)\hole}
		& i\\ \hline
		\rule[-17pt]{0pt}{36pt}0 &
		\RunTableau{*(pathshade)\hole & b^{g_+}\\ b}
		\xrightarrow{\mathrm S}
		\RunTableau{*(entryshade)b & b^{g_+}\\ *(pathshade)\hole}
		& i+1\\ \hline
	\end{array}
	\]
	\caption{Hole paths from column \(c\) at the next cutoff.}
	\label{tab:negative-unit-cut}
\end{table}
For \(g_->0\), no south neighbor lies within the cutoff, since
\(x_{b,i+1}<c\). For \(g_-=0\),
\[
x_{b,i+1}=c,\qquad x_{b,i+2}\le x_{a,i+1}<c.
\]
Hence the south \(b\) moves up, even in a tie
(Figure~\ref{fig:cancel-local-slides}), and the new hole is
an outer corner through \(b\).

A unit of sign \(\sigma\), together with its descendants, sends
\(g_\sigma\) to \((g_\sigma-1)_+\).
Hence \(g_\sigma>0\) before the first \(c_\sigma\) units and
\(g_\sigma=0\) before the remaining \(e_\sigma\) units, by
\eqref{eq:grouped-positive} and \eqref{eq:grouped-negative}.
Each negative unit removes one cell through \(a\), so \(s\le x_{a,i}\)
for a negative run. Updating \(x_{a,i}\) first may temporarily break
interlacing. Descendants read and change only levels \(>a\), so in their
original order they see exactly the same coordinates as in the unit
calculation. Induction on \(h-a\) now groups the two blocks of children.

\begin{figure}[H]
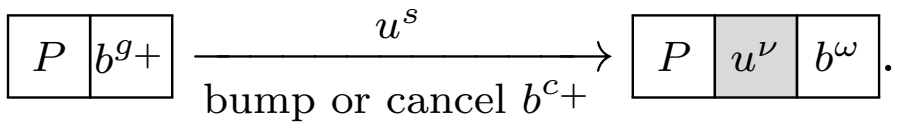

	\centering
	\[
	\RunTableau{P & b^{g_+}}
	\xrightarrow[\text{bump or cancel }b^{c_+}]{u^s}
	\RunTableau{P & *(entryshade)u^\nu & b^\omega}.
	\]
	\caption{A positive run at level \(a<h\) with incoming letter \(u\le a\).}
	\label{fig:positive-run-cut}
\end{figure}

All units of a positive run have the same incoming letter \(u\),
since continuation in the same row retains \(u\) and a bump passes \(b\)
to the next row.
In Figure~\ref{fig:positive-run-cut}, \(P\) is the initial prefix
of row \(i\) through \(a\), \(\nu=\Delta x_{a,i}\), and
\(\omega=g_+-c_+\).
\par\nobreak
There are at most \(h^2\) initial runs.
By Table~\ref{tab:grouped-updates}, each run has at most
two children at the next level. Hence
\begin{equation}\label{eq:run-bound}
	\#\{\text{runs in the evaluation of }F_q(x)\}
	\le h^2\sum_{j=0}^{h-1}2^j
	=h^2(2^h-1).
\end{equation}

\begin{lemma}[Paired restriction]\label{lem:paired-restriction}
	Let \(1\le s\le n\). For every rank-\(n\) King tableau \(T\)
	and all \(u,v,w\in[h]^*\), we have
	\[
	(T\xleftarrow{\mathrm B}w)_{\le 2s}
	=T_{\le 2s}\xleftarrow{\mathrm B}w_{\le 2s},
	\qquad
	u\sim_n v\ \Longrightarrow\
	u_{\le 2s}\sim_s v_{\le 2s}.
	\]
\end{lemma}

\begin{proof}
	By Table~\ref{tab:grouped-updates}, the unit rules in ranks
	\(n\) and \(s\) coincide at every level \(a<2s\).
	At level \(2s\), a unit of sign \(\sigma\) gives
	\(\Delta x_{2s,i}=\sigma\) in both ranks, since
	\(2s\ne 2i-1\).
	Each child is one level above its parent. Discarding all inputs and
	child runs above \(2s\) therefore gives the rank-\(s\) recursion,
	proving the first identity.
	
	Suppose \(u\sim_n v\). Viewing any rank-\(s\) King tableau
	\(S\) as a rank-\(n\) King tableau, we obtain
	\[
	S\xleftarrow{\mathrm B}u_{\le 2s}
	=(S\xleftarrow{\mathrm B}u)_{\le 2s}
	=(S\xleftarrow{\mathrm B}v)_{\le 2s}
	=S\xleftarrow{\mathrm B}v_{\le 2s}.
	\]
	Since \(S\) was arbitrary, \(u_{\le 2s}\sim_s v_{\le 2s}\).
\end{proof}

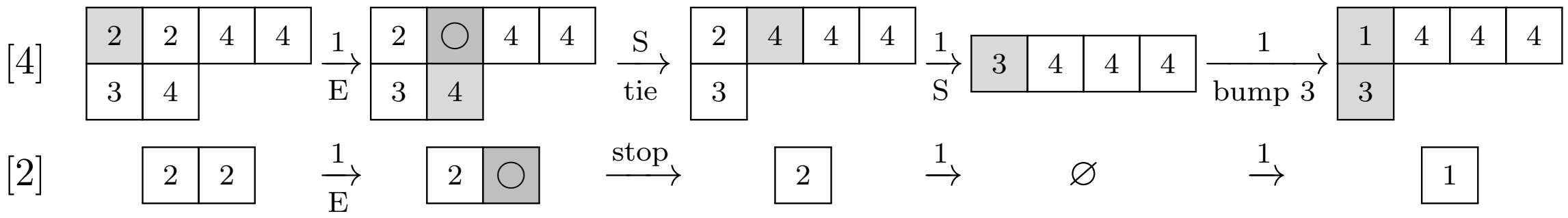
\begin{figure}[H]
\centering
\[
\begin{gathered}
\begin{array}{@{}r@{\quad}c@{\,}c@{\,}c@{\,}c@{\,}c@{\,}c@{\,}c@{\,}c@{\,}c@{}}
[4]&
\RunTableau{*(entryshade)2&2&4&4\\3&4}
&\xrightarrow[\mathrm E]{1}&
\RunTableau{2&*(pathshade)\hole&4&4\\3&*(entryshade)4}
&\xrightarrow[\text{tie}]{\mathrm S}&
\RunTableau{2&*(entryshade)4&4&4\\3}
&\xrightarrow[\mathrm S]{1}&
\RunTableau{*(entryshade)3&4&4&4}
&\xrightarrow[\text{bump }3]{1}&
\RunTableau{*(entryshade)1&4&4&4\\*(entryshade)3}
\\ \noalign{\vskip 5pt}
[2]&
\RunTableau{2&2}
&\xrightarrow[\mathrm E]{1}&
\RunTableau{2&*(pathshade)\hole}
&\xrightarrow{\text{stop}}&
\RunTableau{2}
&\xrightarrow{1}&
\varnothing
&\xrightarrow{1}&
\RunTableau{1}
\end{array}\\[4pt]
(+,1,1,3)\longmapsto
\begin{array}{|c|c|l|}
\hline
\text{runs at }2 & x_{2,1}&\text{discarded children at }3\\ \hline
(-,2,1,2) & 2\to0 & (-,3,1,1),\ (-,3,2,1)\\ \hline
(+,2,1,1) & 0\to1 & (+,3,2,1)\\ \hline
\end{array}
\end{gathered}
\]
\caption{Paired restriction from \([4]\) to \([2]\)
	and the discarded runs at level \(3\).}
\label{fig:paired-restriction-trace}
\end{figure}

Figure~\ref{fig:paired-restriction-trace} illustrates
Lemma~\ref{lem:paired-restriction} with
\[
n=2,\qquad s=1,\qquad T=(2244;34),\qquad w=1^3.
\]
\par\nobreak
Thus $(T\xleftarrow{\mathrm B}1^k)_{\le2}
=T_{\le2}\xleftarrow{\mathrm B}1^k
\quad(0\le k\le3)$.

\section{A sparse Laurent normal form}\label{sec:laurent}

\subsection{A complete invariant for Berele actions}

By \eqref{eq:run-bound}, the recursion in
Table~\ref{tab:grouped-updates} has finitely many branches
for fixed \(n\). Expand all branches, including zero-length
tests, before specializing \((x,q)\).
On each branch, all updates are integral affine in \((x,q)\).

Let \(\mathcal J_n\) be a finite ordered set indexing the comparison
hyperplanes with nonzero \(x\)-normal, the equality hyperplanes of the
interlacing inequalities for \(\mathcal K_n\), and the coordinate
hyperplanes. The comparison hyperplanes are indexed by occurrence
in the expanded recursion. Write
\[
a_\alpha\cdot x=b_\alpha(q)\qquad(\alpha\in\mathcal J_n),
\]
where \(a_\alpha\in\Z^d\setminus\{0\}\) is fixed and \(b_\alpha\)
is integral affine in \(q\). Comparisons with zero \(x\)-normal
depend only on \(q\).

For fixed \(q\), a sign cell is specified by the signs,
including zeros, of all \(a_\alpha\cdot x-b_\alpha(q)\).

For each choice of \(d-1\) linearly independent normals
\(a_\alpha\), take the primitive integral vector orthogonal
to them whose first nonzero coordinate is positive.
Let \(\mathcal Z_n\) be the set of these vectors.
Since the coordinate normals are included, every nonspanning
subfamily of the \(a_\alpha\) is orthogonal to some
\(z\in\mathcal Z_n\).

For indeterminates \(\mathbf X=(X_1,\ldots,X_d)\)
and \(x\in\Z^d\), set
\[
\mathbf X^x=\prod_{j=1}^d X_j^{x_j},
\qquad
\mathcal D_n(\mathbf X)
=\prod_{z\in\mathcal Z_n}(1-\mathbf X^z)^2,
\qquad
H_n=2\max_{\alpha\in\mathcal J_n}
\sum_{z\in\mathcal Z_n}|a_\alpha\cdot z|.
\]

Define \(f_q:\Z^d\to\Z^d\) and
\[
N_n:[h]^*\longrightarrow
\bigl(\Z[[X_1,\ldots,X_d]]
[X_1^{-1},\ldots,X_d^{-1}]\bigr)^d
\]
by
\begin{equation}\label{eq:laurent-form}
	\begin{aligned}
		f_q(x)&=
		\begin{cases}
			F_q(x)-x,&x\in\mathcal K_n,\\
			0,&x\notin\mathcal K_n,
		\end{cases}
		&
		N_n(w)&=\mathcal D_n(\mathbf X)
		\sum_{x\in\Z^d}f_{q(w)}(x)\mathbf X^x.
	\end{aligned}
\end{equation}
The signs determine membership in \(\mathcal K_n\) and,
on its integral points, the insertion branch.
Hence \(f_q\) is integral affine on the integral points
of each sign cell.
The sum in \eqref{eq:laurent-form} is a power series since
\(\mathcal K_n\subseteq\mathbb R_{\ge0}^d\).

For a vector series \(G\), let \([\mathbf X^x]G\) be its coefficient vector
and \(\operatorname{supp}G=\{x\in\Z^d:[\mathbf X^x]G\ne0\}\).
For finite support, the \emph{sparse representation} lists
\((x,[\mathbf X^x]G)\) for \(x\in\operatorname{supp}G\) in lexicographic order.
Constants in \(O_n\) depend only on \(n\).

\begin{theorem}\label{thm:main}
	The following hold for all \(u,v,w\in[h]^*\).
	\begin{enumerate}
		\item The vector \(N_n(w)\) belongs to
		\(\Z[X_1^{\pm1},\ldots,X_d^{\pm1}]^d\) and satisfies
		\begin{equation}\label{eq:laurent-support-bound}
			\#\operatorname{supp}N_n(w)
			\le \binom{|\mathcal J_n|}{d}(2H_n+1)^d.
		\end{equation}
		Moreover, the action congruence is characterized by
		\[
		u\sim_n v
		\quad\Longleftrightarrow\quad
		N_n(u)=N_n(v).
		\]
		
		\item After precomputation depending only on \(n\), the sparse
		representation of \(N_n(w)\) can be computed from \(q(w)\)
		using \(O_n(1)\) integer arithmetic operations, comparisons,
		and divisions with remainder by fixed positive integers.
		All input-dependent integers have bit length
		\(O_n(1+\log(|w|+1))\).
	\end{enumerate}
\end{theorem}

\begin{proof}
	\emph{(1)}
	Put \(q=q(w)\).
	For each \(d\)-element subset \(I\subseteq\mathcal J_n\),
	let \(A_I\) be the matrix with rows \(a_\alpha\) and
	\(b_I(q)\) the column vector with entries \(b_\alpha(q)\),
	both indexed by \(I\) in the induced order. Set
	\begin{equation}\label{eq:laurent-candidates}
		\mathcal C_n(q)=
		\Z^d\cap
		\left\{
		A_I^{-1}(b_I(q)+r):
		\substack{
			I\subseteq\mathcal J_n,\ |I|=d,\ \det A_I\ne0\\
			r\in\{-H_n,\ldots,H_n\}^d}
		\right\}.
	\end{equation}
	We claim that
	\(\operatorname{supp}N_n(w)\subseteq\mathcal C_n(q)\).
	
	Define \((\mathsf T_z f)(x)=f(x-z)\).
	It follows from \eqref{eq:laurent-form} that
	\begin{equation}\label{eq:laurent-coefficient}
		[\mathbf X^x]N_n(w)
		=
		\left(\prod_{z\in\mathcal Z_n}(1-\mathsf T_z)^2f_q\right)(x).
	\end{equation}
	Every offset \(s=\sum_{z\in\mathcal Z_n}\epsilon_z z\)
	in this product, with \(\epsilon_z\in\{0,1,2\}\), satisfies
	\[
	|a_\alpha\cdot s|
	\le 2\sum_{z\in\mathcal Z_n}|a_\alpha\cdot z|
	\le H_n
	\qquad(\alpha\in\mathcal J_n).
	\]
	
	Fix \(x\in\Z^d\) and let \(I_x\) consist of the indices
	\(\alpha\in\mathcal J_n\) satisfying
	\(|a_\alpha\cdot x-b_\alpha(q)|\le H_n\).
	Suppose that the normals indexed by \(I_x\) do not span
	\(\mathbb R^d\).
	By the construction of \(\mathcal Z_n\), there exists
	\(z\in\mathcal Z_n\) orthogonal to all these normals.
	
	For each offset \(s\) from the remaining factors in
	\eqref{eq:laurent-coefficient}, put \(y_k=x-s-kz\)
	for \(k=0,1,2\). Since \(s+kz\) is an offset of the full
	product, we have
	\[
	\begin{aligned}
		a_\alpha\cdot y_k
		&=a_\alpha\cdot(x-s)
		&&(\alpha\in I_x),\\
		|a_\alpha\cdot(s+kz)|
		&\le H_n<|a_\alpha\cdot x-b_\alpha(q)|
		&&(\alpha\notin I_x).
	\end{aligned}
	\]
	Hence \(y_0,y_1,y_2\) lie in the same sign cell.
	Since \(f_q\) is affine on its integral points,
	\[
	\bigl((1-\mathsf T_z)^2f_q\bigr)(x-s)
	=f_q(y_0)-2f_q(y_1)+f_q(y_2)=0.
	\]
	Thus \eqref{eq:laurent-coefficient} gives
	\([\mathbf X^x]N_n(w)=0\).
	
	Consequently, for every \(x\in\operatorname{supp}N_n(w)\),
	there exists \(I\subseteq I_x\) with \(|I|=d\) and
	\(\det A_I\ne0\). Then
	\[
	r=A_Ix-b_I(q)\in\{-H_n,\ldots,H_n\}^d,
	\qquad
	x=A_I^{-1}(b_I(q)+r)\in\mathcal C_n(q).
	\]
	This proves the claim. By \eqref{eq:laurent-candidates}, we have
	\[
	\#\operatorname{supp}N_n(w)
	\le\#\mathcal C_n(q)
	\le\binom{|\mathcal J_n|}{d}(2H_n+1)^d.
	\]
	Hence \(N_n(w)\) is a Laurent polynomial vector over \(\Z\)
	satisfying \eqref{eq:laurent-support-bound}.
	
	Multiplication by \(\mathcal D_n(\mathbf X)\ne0\) is injective
	over the localized power series domain.
	By \eqref{eq:determinant-free-representative},
	\(F_{q(w)}(x(T))=x(T\xleftarrow{\mathrm B}w)\)
	for every rank-\(n\) King tableau \(T\).
	Thus \eqref{eq:laurent-form} and the interlacing coordinate
	bijection give
	\[
	\begin{aligned}
		N_n(u)=N_n(v)
		\Longleftrightarrow f_{q(u)}=f_{q(v)}
		\Longleftrightarrow F_{q(u)}=F_{q(v)}
		\Longleftrightarrow u\sim_n v.
	\end{aligned}
	\]
	This proves (1).
	
	\emph{(2)}
	Precompute the determinants and adjugates of all nonsingular
	\(A_I\), together with the offsets and coefficients in
	\eqref{eq:laurent-coefficient}.
	For each pair \((I,r)\) in \eqref{eq:laurent-candidates},
	compute \(p=\operatorname{adj}(A_I)(b_I(q)+r)\).
	Retain \(p/\det A_I\) if every coordinate of \(p\) is
	divisible by \(|\det A_I|\).
	
	Remove duplicates and evaluate \eqref{eq:laurent-coefficient} at each candidate.
	List nonzero terms in lexicographic order of exponents.
	There are at most
	\(\binom{|\mathcal J_n|}{d}(2H_n+1)^d\) pairs \((I,r)\),
	and each candidate requires at most \(3^{|\mathcal Z_n|}\)
	evaluations of \(f_q\).
	Each update in Table~\ref{tab:grouped-updates} takes \(O(1)\) operations.
	By \eqref{eq:run-bound}, each evaluation of \(f_q\) and hence the entire
	computation takes \(O_n(1)\) operations.
	
	Since \(0\le q_{i,a}\le |w|\) and all multipliers and
	divisors depend only on \(n\), every intermediate integer
	has magnitude \(O_n(1+|w|)\) and thus bit length
	\(O_n(1+\log(|w|+1))\).
	This proves (2).
\end{proof}

\subsection{Tableau representatives and relation schemes}

The row-count arrays of determinant-free ordinary tableaux
are precisely
\begin{equation}\label{eq:ordinary-arrays}
	\mathcal Q_h=
	\left\{
	q\in\N^{h^2}:
	\begin{array}{l}
		\displaystyle
		\sum_{b=1}^{a}q_{i+1,b}
		\le\sum_{b=1}^{a-1}q_{i,b}
		\quad(1\le i<h,\ 1\le a\le h),\\[3pt]
		q_{h,h}=0
	\end{array}
	\right\}.
\end{equation}
Indeed, the inequalities express column strictness for the
weakly increasing rows determined by \(q\), and \(q_{h,h}\)
counts the full columns.

For \(q,q'\in\mathcal Q_h\), let \(E_n(q,q')\) mean \(F_q=F_{q'}\).
A semilinear set is a finite union of linear sets
\(b+\sum_{i=1}^r\N v_i\) with nonnegative integral vectors \(b,v_i\).

\begin{definition}
	An \emph{affine relation scheme} is a family of row-word
	relations specified by two integral affine maps
	\(\phi,\psi\colon\N^r\to\mathcal Q_h\) for some \(r\ge0\)
	such that \(E_n(\phi(t),\psi(t))\) holds for every \(t\in\N^r\).
\end{definition}

\begin{corollary}\label{cor:normal}
	For fixed \(n\), the following hold.
	\begin{enumerate}
		\item There exist effectively computable positive integers
		\(s,M,k_1,\ldots,k_s\), integral affine maps
		\(L_j\colon\Z^{2h^2}\to\Z^{k_j}\), and residue vectors
		\(r_j\in\{0,\ldots,M-1\}^{2h^2}\) such that
		\begin{equation}\label{eq:action-presburger}
			E_n(q,q')
			\quad\Longleftrightarrow\quad
			\bigvee_{j=1}^{s}
			\bigl(L_j(q,q')\le0
			\ \land\ (q,q')\equiv r_j\pmod M\bigr)
		\end{equation}
		for all \(q,q'\in\mathcal Q_h\), with componentwise
		inequalities.
		
		\item The lexicographically least row-count array of a
		determinant-free representative is given by the computable map
		\begin{equation}\label{eq:least-representative}
			w\longmapsto
			\min_{\mathrm{lex}}
			\{p\in\mathcal Q_h:E_n(q(w),p)\}.
		\end{equation}
		
		\item The Knuth relations, \(D_h=\varepsilon\), and an
		effectively constructible finite family of affine relation
		schemes generate \(\sim_n\).
	\end{enumerate}
\end{corollary}

\begin{proof}
\emph{(1)}
For \(q\in\mathcal Q_h\), let \(w_q\) be the corresponding
row word, so \(q(w_q)=q\).
By Theorem~\ref{thm:main}(1) and the support inclusion
immediately following \eqref{eq:laurent-candidates}, we have
\[
E_n(q,q')\iff
[\mathbf X^x]\bigl(N_n(w_q)-N_n(w_{q'})\bigr)=0
\quad\text{for all }x\in\mathcal C_n(q)\cup\mathcal C_n(q').
\]

The candidate exponents in \eqref{eq:laurent-candidates}
are rational affine with denominators dividing
\[
M=\operatorname{lcm}_{I:\,\det A_I\ne0}|\det A_I|.
\]
Hence their integrality depends only on
\((q,q')\bmod M\).
By Table~\ref{tab:grouped-updates},
\eqref{eq:run-bound}, \eqref{eq:laurent-form} and
\eqref{eq:laurent-coefficient}, the coefficient differences
are rational affine on each of finitely many computable
branches defined by affine inequalities.

After clearing denominators, the branch conditions and
coefficient equalities reduce over \(\Z\) to integral affine
inequalities.
Taking the disjunction over all branches and residue classes
gives \eqref{eq:action-presburger}.
	
	\emph{(2)}
	By \eqref{eq:ordinary-arrays}, \eqref{eq:action-presburger} and
	\cite[Theorem~1.3]{GS}, \(E_n\) and its fiber \(S_w\) at \(q(w)\)
	are effectively semilinear. Using \eqref{eq:determinant-free-representative},
	we have
	\[
	S_w=\{p\in\mathcal Q_h:w_p\sim_n w\}
	=\bigcup_{j=1}^{\ell}\Bigl(b_j+\sum_{i=1}^{d_j}\N v_{ji}\Bigr).
	\]
	Since \(q(w)\in S_w\) and \(v_{ji}\ge0\),
	\(\min_{\mathrm{lex}} S_w=\min_{\mathrm{lex}}\{b_1,\ldots,b_\ell\}\),
	proving \eqref{eq:least-representative}.
	
\emph{(3)}
Each linear component of \(E_n\) in (2) gives one
affine relation scheme
\[
(\phi(t),\psi(t))
=(b,b')+\sum_{i=1}^r t_i(v_i,v_i')
\qquad(t\in\N^r).
\]
This yields an effectively constructible finite family.
All generators preserve the action by the definition
of \(E_n\), \eqref{eq:knuth-action} and
\eqref{eq:full-column-neutrality}.

Conversely, if \(u\sim_n v\), then
\(E_n(q(u),q(v))\) by
\eqref{eq:determinant-free-representative}.
The column reading used there gives the outer steps in
\[
u \xrightarrow{\ \mathrm{Knuth},\,D_h=\varepsilon\ }
w_{q(u)}
\xrightarrow{\ \text{one scheme instance}\ }
w_{q(v)}
\xleftarrow{\ \mathrm{Knuth},\,D_h=\varepsilon\ }
v .
\]
Hence these relations generate \(\sim_n\).
\end{proof}

\section{Recovering ordinary tableau coordinates}
\label{sec:staircase}

For a King tableau \(S\) (a \emph{probe}) and a word \(w\) on its alphabet, set
\[
\Delta^S_{i,a}(w)
=q_{i,a}(S\xleftarrow{\mathrm B}w)-q_{i,a}(S).
\]
Throughout this section, \(M\) is a positive integer.

\subsection{Reservoir probes}

For \(a\in[h]\), set \(G_a=(1^M2^M\cdots a^M)\).
For \(w\in[h]^*\) and \(M\ge|w|\), we claim
\begin{equation}\label{eq:interval-count-probe}
	q_{1,t}\bigl(\PA(w|_{[a,h]})\bigr)
	=\Delta^{G_a}_{1,t}(w)+\mathbf1_{t=a}\ct_{a-1}(w)
	\qquad(2\le a\le t\le h).
\end{equation}

\begin{figure}[H]
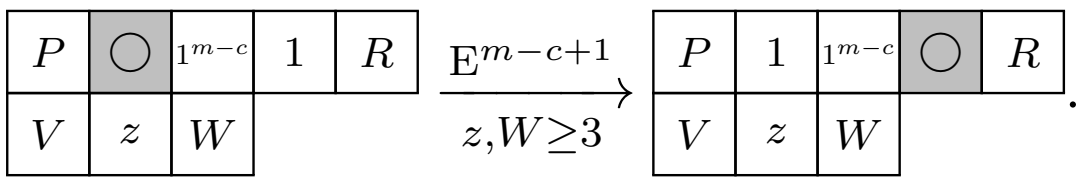

	\centering
	\[
	\begin{gathered}
		P=1^{c-1},\qquad T_2=VzW,\qquad
		|V|=c-1,\qquad |W|=m-c\\[3pt]
		\RunTableau{
			P & *(pathshade)\hole &
			\FitTableauCell{1^{m-c}} & 1 & R\\
			V & z & W}
		\xrightarrow[z,W\ge3]{\mathrm E^{m-c+1}}
		\RunTableau{
			P & 1 & \FitTableauCell{1^{m-c}} &
			*(pathshade)\hole & R\\
			V & z & W}.
	\end{gathered}
	\]
	\caption{East slides during a first-row cancellation.}
	\label{fig:reservoir-horizontal-slide}
\end{figure}

For each prefix \(v\) of \(w\), write
\(T=G_a\xleftarrow{\mathrm B}v\).
Each insertion decreases any first-row multiplicity by
at most one, and \(q_{1,1}\) never decreases.
If \(v\) is a proper prefix, then
\[
m=|T_2|\le |v|<M\le q_{1,1}(T),\qquad
q_{1,j}(T)\ge M-|v|>0
\quad(2\le j\le a).
\]
At a first-row cancellation, the hole has east neighbor
\(1\) whenever it has a south neighbor, whose entry is
at least \(3\). Hence the hole exits along row one.
Figure~\ref{fig:reservoir-horizontal-slide} shows the slides
from column \(c\le m\), with suffix \(R\) in row one.
\par\nobreak

\begin{figure}[H]
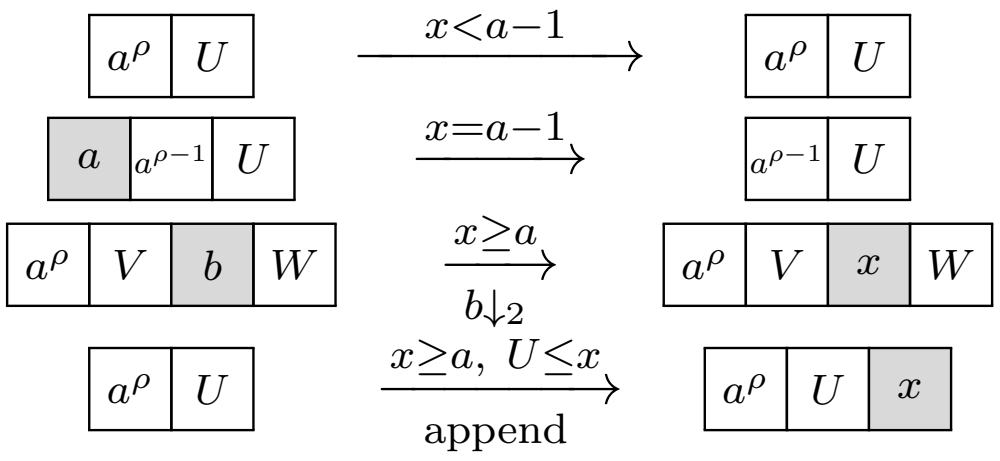

	\centering
	\[
	\begin{array}{@{}c@{\;}c@{\;}c@{}}
		\RunTableau{a^\rho & U}
		& \xrightarrow{\quad x<a-1\quad}
		& \RunTableau{a^\rho & U}
		\\[3pt]
		\RunTableau{*(entryshade)a &
			\FitTableauCell{a^{\rho-1}} & U}
		& \xrightarrow{x=a-1}
		& \RunTableau{\FitTableauCell{a^{\rho-1}} & U}
		\\[3pt]
		\RunTableau{a^\rho & V & *(entryshade)b & W}
		& \xrightarrow[b\downarrow_2]{x\ge a}
		& \RunTableau{a^\rho & V & *(entryshade)x & W}
		\\[3pt]
		\RunTableau{a^\rho & U}
		& \xrightarrow[\text{append}]{x\ge a,\ U\le x}
		& \RunTableau{a^\rho & U & *(entryshade)x}
	\end{array}
	\]
	\caption{First-row updates restricted to \([a,h]\).}
	\label{fig:reservoir-update}
\end{figure}

For \(a\ge2\), put
\(\rho=M-\ct_{a-1}(v)\) and
\(U=\PA(v|_{[a,h]})_1\).
We prove by induction on \(|v|\) that
\begin{equation}\label{eq:reservoir-prefix}
	T_1|_{[a,h]}=a^\rho U.
\end{equation}
Initially \((\rho,U)=(M,\varepsilon)\).
An input \(x<a\) meets \(x+1\).
For \(x\ge a\), write \(U=VbW\) at the first \(b>x\),
if present.
Figure~\ref{fig:reservoir-update} gives the four updates.
\par\nobreak

Thus \eqref{eq:reservoir-prefix} holds for every prefix \(v\).
Taking \(v=w\) and counting \(t\)'s gives
\eqref{eq:interval-count-probe}.

For \(G_1\), a first-row cancellation and an ordinary bump
of \(2\) by \(1\) have the same effect on entries above \(1\).
Hence \((T_1)_{>1}=(\PA(v)_1)_{>1}\) for every prefix \(v\).
Together with \eqref{eq:ordinary-restriction}, this gives
\begin{equation}\label{eq:reservoir-first-row}
	q_{1,1}(\PA(w))=\ct_1(w),\qquad
	q_{1,t}(\PA(w))=\Delta^{G_1}_{1,t}(w)
	\quad(1<t\le h).
\end{equation}

\subsection{Normalized content and diagonal coordinates}

For each rank \(s\ge1\), put \(A=2s-1\) and \(B=2s\).
An ordinary tableau \(R\) is \emph{capped at \(A\)} if every
column of \(R_{\le A}\) ends in \(A\).

\begin{lemma}\label{lem:cap}
	If \(R\) is an ordinary tableau on \([B]\) capped at \(A\), then
	\[
	x_{A,1}\bigl(\PB(\rw(R))\bigr)
	=|R_{1,\le A}|-q_{B,B}(R).
	\]
\end{lemma}

\begin{proof}
We induct on \(s\).
By \eqref{eq:determinant-free-representative}, deleting
full columns preserves the action, the cap and the
right-hand side. Thus assume \(q_{B,B}(R)=0\).
For \(s=1\) all inputs append.
For \(s\ge2\), the cap gives
\(|R_{i,<A}|=|R_{i+1,\le A}|\)
(Figure~\ref{fig:capped-columns}).
	\par\nobreak
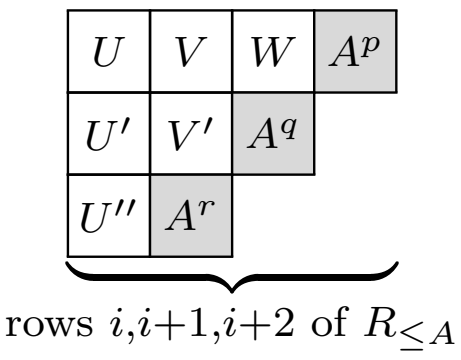
	\begin{figure}[H]
		\centering
		\[
		\underbrace{\RunTableau{
				U & V & W & *(entryshade)A^p\\
				U' & V' & *(entryshade)A^q\\
				U'' & *(entryshade)A^r
		}}_{\text{rows }i,i+1,i+2\text{ of }R_{\le A}}
		\qquad
		\begin{gathered}
			U,U',U'',V,V',W<A,\quad |U|=|U'|=|U''|,\\
			|V|=|V'|=r,\qquad |W|=q,\\
			|R_{i+1,\le A}|=|U|+r+q=|R_{i,<A}|.
		\end{gathered}
		\]
		\caption{The cap condition in three consecutive rows.}
		\label{fig:capped-columns}
	\end{figure}
	
	Put \(T=\PB(\rw(R_{>1}))\).
	For \(i\ge2\), \(R_i\ge2\) rules out first-row cancellation.
	Column strictness forces successive bumps in columns \(1,\ldots,|R_{i+1}|\)
	(Figure~\ref{fig:complete-row-bumping}).
	\par\nobreak
	\begin{figure}[H]
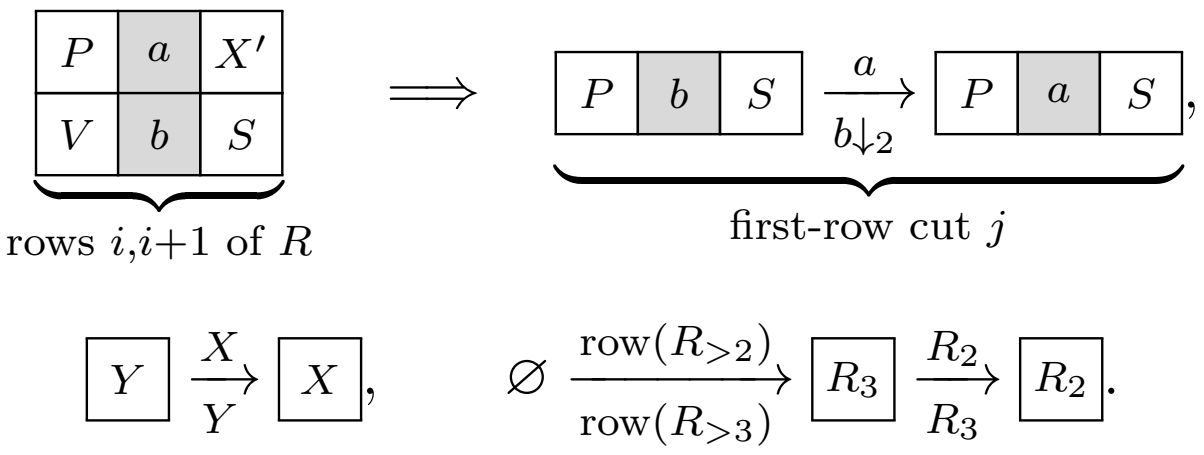

		\centering
		\[
		\begin{gathered}
			X=R_i=PaX',\quad Y=R_{i+1}=VbS,\quad
			|P|=|V|=j-1,\quad P\le a<b,\\[3pt]
			\underbrace{\RunTableau{P & *(entryshade)a & X'\\ V & *(entryshade)b & S}}
			_{\text{rows }i,i+1\text{ of }R}
			\quad\Longrightarrow\quad
			\underbrace{\RunTableau{P & *(entryshade)b & S}
				\xrightarrow[b\downarrow_2]{a}
				\RunTableau{P & *(entryshade)a & S}}_{\text{first-row cut }j},\\[5pt]
			\RunTableau{Y}\xrightarrow[Y]{X}\RunTableau{X},
			\qquad
			\varnothing
			\xrightarrow[\rw(R_{>3})]{\rw(R_{>2})}\RunTableau{R_3}
			\xrightarrow[R_3]{R_2}\RunTableau{R_2}.
		\end{gathered}
		\]
		\caption{First-row bumping with emitted words below the arrows.}
		\label{fig:complete-row-bumping}
	\end{figure}
	
	Subtracting two shifts the lower insertion to rank \(s-1\).
	As \(R_{>2}-2\) is capped at \(A-2\) with at most \(B-3\) rows,
	induction and Figure~\ref{fig:capped-columns} give
	\begin{equation}\label{eq:cap-initial-widths}
		\begin{gathered}
			T_1=R_2,\qquad T_{>1}-2=\PB(\rw(R_{>2}-2)),\\
			x_{A,2}(T)=|R_{3,\le A}|=|R_{2,<A}|=x_{A-1,1}(T),\\
			m:=x_{A,1}(T)=|R_{2,\le A}|=|R_{1,<A}|.
		\end{gathered}
	\end{equation}
	
	For any rank-\(s\) King tableau \(K\) with initial coordinates \(x\),
	let \(\ell_p\) be the loss in \(x_{p,1}\) under \(1^e\)
	(\(0\le e\le q_{1,2}(K)\)).
	In Table~\ref{tab:grouped-updates}, same-row deletions come first
	and no run moves up. Thus first-row deletions form a prefix
	at each level and split at the initial gap
	\(s_p=x_{p-1,1}-x_{p,2}\) for \(3\le p\le A\).
	By \eqref{eq:grouped-positive} and \eqref{eq:grouped-negative},
	\begin{equation}\label{eq:cap-cancellation-loss}
		\ell_2=e,\qquad
		\ell_p=\min(\ell_{p-1},s_p)\quad(3\le p\le A),\qquad
		\ell_A=\min(e,s_3,\ldots,s_A).
	\end{equation}
	Figure~\ref{fig:cap-loss-propagation} applies
	Table~\ref{tab:negative-unit-cut}, using \(x_{2,2}=0\) at \(p=3\).
	\par\nobreak
	\begin{figure}[H]
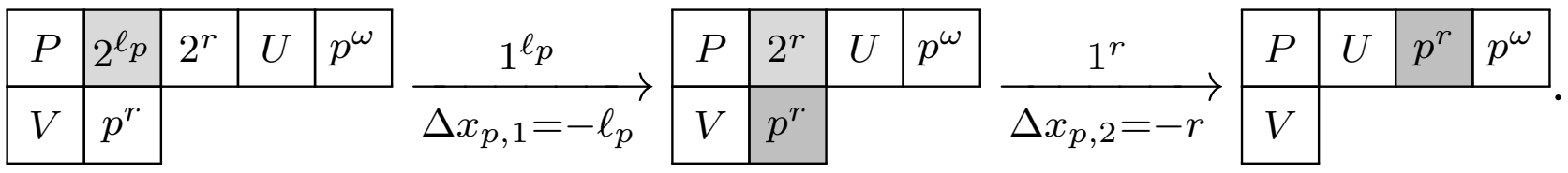

		\centering
		\[
		\begin{gathered}
			\ell_{p-1}\le x_{p-1,1}-x_{p-1,2}
			\quad\Longrightarrow\quad
			r:=\ell_{p-1}-\ell_p=(\ell_{p-1}-s_p)_+\le q_{2,p}(K),\\
			P=1^{x_{1,1}},\quad K_{1,<p}=P2^{\ell_{p-1}}U,\quad
			K_{2,\le p}=Vp^r,\quad \omega=q_{1,p}(K),\quad
			r>0\ \Longrightarrow\ |PU|=|V|,\\[4pt]
			\RunTableau{P & *(entryshade)2^{\ell_p} & 2^r & U & p^\omega\\ V & p^r}
			\xrightarrow[\Delta x_{p,1}=-\ell_p]{1^{\ell_p}}
			\RunTableau{P & *(entryshade)2^r & U & p^\omega\\ V & *(pathshade)p^r}
			\xrightarrow[\Delta x_{p,2}=-r]{1^r}
			\RunTableau{P & U & *(pathshade)p^r & p^\omega\\ V}.
		\end{gathered}
		\]
		\caption{The first \(\ell_{p-1}\) cancellations through \(p\).}
		\label{fig:cap-loss-propagation}
	\end{figure}
	
	Take \(K=T\) and \(e=q_{2,2}(R)\).
	Column strictness gives \(R_{1,<A}=1^eL\), and
	\eqref{eq:cap-initial-widths}--\eqref{eq:cap-cancellation-loss}
	give \(s_A=\ell_A=0\).
	All entries pulled up are \(\ge3\). Thus \(1^e\) cancels all \(2\)'s
	and preserves the other first-row entries in order
	(Figures~\ref{fig:cancel-local-cancellation} and~\ref{fig:cancel-local-slides}).
	Remaining \(1\)'s precede new \(2\)'s, precluding further
	first-row cancellations.
	
For \(j=e+1,\ldots,m\), suppose the original entries
\(R(2,j),\ldots,R(2,m)\) remain in row one in order.
	Let \(t\) be the current column of \(R(2,j)\). The cut for \(R(1,j)\)
	satisfies \(c\le t\) (Figure~\ref{fig:ordered-target-cuts}).
	The bump preserves \(x_{A,1}\) and all later matches.
	\par\nobreak
	\begin{figure}[H]
		\centering
		\[
		\begin{gathered}
			a=R(1,j)<R(2,j)=y\le A
			\quad\Longrightarrow\quad c\le t,\qquad P\le a<b\le y,\\[3pt]
			\begin{aligned}
				c<t:\quad &\RunTableau{P & *(entryshade)b & S & y & Z}
				\xrightarrow[b\downarrow_2]{a}
				\RunTableau{P & *(entryshade)a & S & y & Z},\\[3pt]
				c=t:\quad &\RunTableau{P & *(entryshade)y & Z}
				\xrightarrow[y\downarrow_2]{a}
				\RunTableau{P & *(entryshade)a & Z}
				\qquad(b=y).
			\end{aligned}
		\end{gathered}
		\]
		\caption{Cuts before and at the matched occurrence.}
		\label{fig:ordered-target-cuts}
	\end{figure}
Induction on \(j\) gives
\[
m\xrightarrow{L}m
\xrightarrow{A^{q_{1,A}(R)}}|R_{1,\le A}|
\xrightarrow{B^{q_{1,B}(R)}}|R_{1,\le A}|.
\]
Since \(q_{B,B}(R)=0\), this proves the lemma.
\end{proof}

\begin{theorem}\label{thm:content}
	\begin{enumerate}
		\item The rank-\(n\) action of \(w\in[2n]^*\) determines
		\[
		\ct(\PA(w)^{\rm red})
		\quad\text{and}\quad
		q_{j,j}(\PA(w)^{\rm red})\qquad(1\le j\le2n).
		\]
		\item For \(s\ge2\), \(w\in[2s]^*\) and \(M>|w|\), we have
		\begin{equation}\label{eq:diag}
			\Delta_{1,A}^{(A^M)}(w)-\Delta_{1,A}^{(A^M;B^M)}(w)
			=q_{2s-2,2s-2}(\PA(w))-q_{2s,2s}(\PA(w)).
		\end{equation}
	\end{enumerate}
\end{theorem}

\begin{proof}
	At each rank put \(P=\PA(w)\), \(Q=P^{\rm red}\)
	and \(u=\rw(Q)\), which acts as \(w\) by \eqref{eq:determinant-free-representative}.
	
	\emph{(2) Probe preparation.}
	In rank \(s\), set
	\[
	\Pi_k=(A^M;B^k)\quad(0\le k\le M),\qquad
	\alpha_i=|Q_{i,<A}|,\qquad d=\alpha_{B-2}=q_{A-1,A-1}(Q).
	\]
	By downward induction on \(i=B-1,\ldots,2\), all probes have first row
	\(YA^LB^\beta\) just before \(Q_i\), where \(Y=Q_{i+1,<A}\) and \(Q_B=\varepsilon\).
	Each input removes at most one \(A\). Since \(Q_i\ge2\), the bumps in
	Figure~\ref{fig:complete-row-bumping} produce the emission \(F_i\)
	shown in Figure~\ref{fig:diagonal-probe-preparation}.
	\par\nobreak
	\begin{figure}[H]
		\centering
		\[
		\begin{gathered}
			\text{(a) } Q_i=XA^qB^r,\quad X=Q_{i,<A},\quad
			X_j<Y_j\ (1\le j\le|Y|),\quad t_i=\min(q,\beta)\\
			0\le\mu_i=\alpha_i-\alpha_{i+1}\le |Q_i|
			<M-\sum_{j>i}|Q_j|\le L,\quad
			\ell=L-\mu_i,\quad \beta'=\beta-t_i+r\\[3pt]
			\RunTableau{Y & *(entryshade)A^L & B^\beta}
			\xrightarrow[YA^{\mu_i}]{X}
			\RunTableau{X & A^\ell & *(entryshade)B^\beta}
			\xrightarrow[B^{t_i}]{A^qB^r}
			\RunTableau{X & \FitTableauCell{A^{\ell+q}} & B^{\beta'}}
			\qquad F_i=YA^{\mu_i}B^{t_i}\\[7pt]
			\text{(b) } U=(F_i)_{<A},\quad V=(F_{i+1})_{\le A}
			\qquad(2\le i\le B-2)\\[3pt]
			\RunTableau{U & *(entryshade)A^{\mu_i} & B^{t_i}\\ V & *(entryshade)\FitTableauCell{B^{t_{i+1}}}}
			\qquad
			\begin{gathered}
				|U|=|V|=\alpha_{i+1},\\
				|F_{i+1}|=\alpha_{i+1}+t_{i+1}\le |Q_{i+1,\le A}|
				\le\alpha_i=|(F_i)_{\le A}|.
			\end{gathered}
		\end{gathered}
		\]
		\caption{First-row insertion and adjacent emission rows.}
		\label{fig:diagonal-probe-preparation}
		\VisualPanelLabel{fig:diagonal-probe-preparation}{a}{fig:probe-first-row-insertion}
		\VisualPanelLabel{fig:diagonal-probe-preparation}{b}{fig:probe-emission-rows}
	\end{figure}
	Initially \(\beta=\alpha_{B-1}=0\), so \(F_{B-1}=\varepsilon\)
	(Figure~\ref{fig:probe-first-row-insertion}).
	In Figure~\ref{fig:probe-emission-rows}, \(U<V\) entrywise by
	column strictness in \(Q\), and lower \(B\)'s lie under \(A\)'s.
	Thus \(R=(F_2;\ldots;F_{B-2})\) is ordinary on \([3,B]\), capped at \(A\), with
	\[
	|R_{1,\le A}|=\alpha_2,\qquad |R_{B-3,\le A}|=d.
	\]
	
	For an ordinary tableau \(S\) on \([a,b]\) with \(a<b\), set
	\[
	m=b-a+1,\qquad g=|S_m|,\qquad f=|S_{m-1,<b}|,\qquad
	S^{(N)}=\PA(b^N\rw(S))\quad(N\in\N).
	\]
	For a column \(C\) ending in \(b\), Knuth moves give
	\(b\cw(C)\equiv_{\rm K}\cw(C)b\).
	Thus prepending \(b\) extends the first column missing \(b\),
	possibly an empty column (Figure~\ref{fig:greene-column-capping}).
	Before the extension, its left neighbor, if present, ends in
	\(b\) and is strictly taller by row monotonicity.
	\par\nobreak
	\begin{figure}[H]
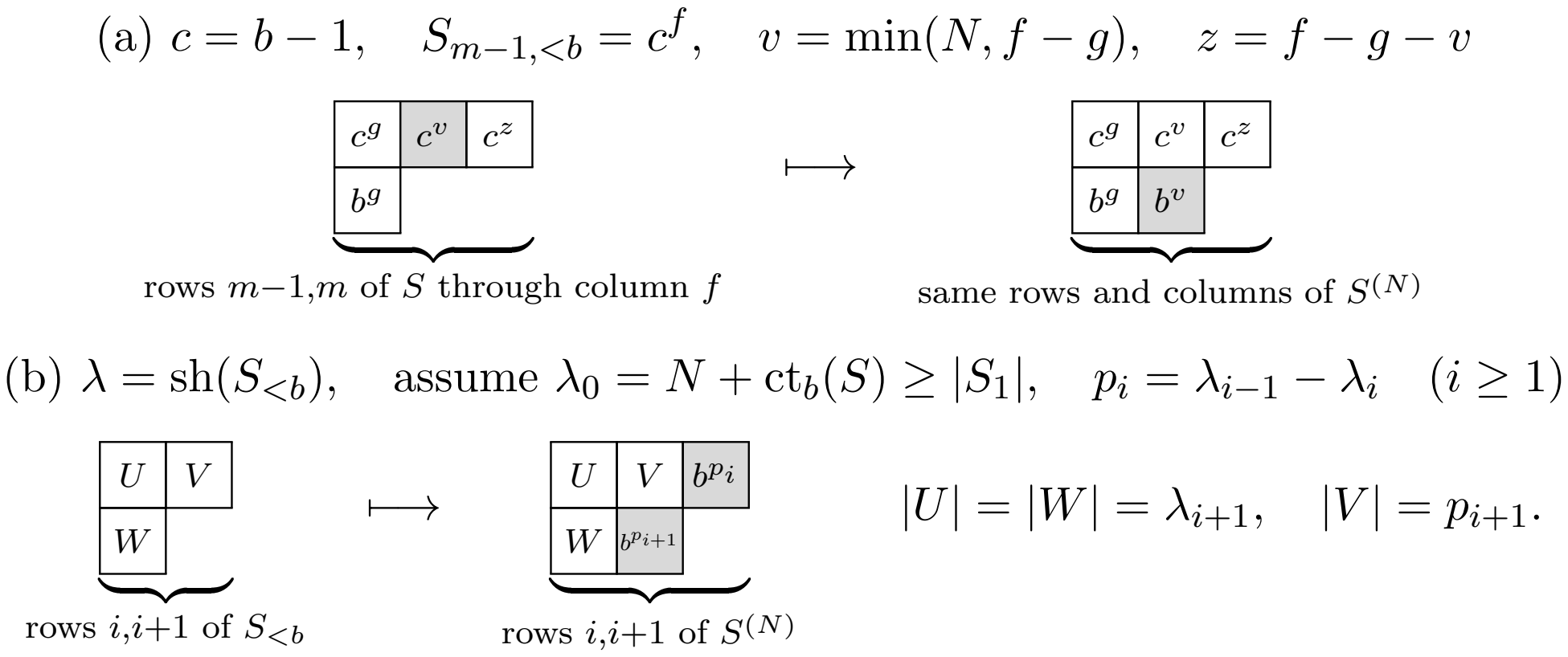

		\centering
		\[
		\begin{gathered}
			\text{(a) } c=b-1,\quad S_{m-1,<b}=c^f,\quad
			v=\min(N,f-g),\quad z=f-g-v\\[3pt]
			\underbrace{\RunTableau{c^g & *(entryshade)c^v & c^z\\ b^g}}
			_{\text{rows }m-1,m\text{ of }S\text{ through column }f}
			\quad\longmapsto\quad
			\underbrace{\RunTableau{c^g & c^v & c^z\\ b^g & *(entryshade)b^v}}
			_{\text{same rows and columns of }S^{(N)}}\\[7pt]
			\text{(b) } \lambda=\sh(S_{<b}),\quad
			\text{assume }\lambda_0=N+\ct_b(S)\ge |S_1|,\quad p_i=\lambda_{i-1}-\lambda_i\quad(i\ge1)\\[3pt]
			\underbrace{\RunTableau{U & V\\ W}}_{\text{rows }i,i+1\text{ of }S_{<b}}
			\quad\longmapsto\quad
			\underbrace{\RunTableau{U & V & *(entryshade)b^{p_i}\\ W & *(entryshade)\FitTableauCell{b^{p_{i+1}}}}}
			_{\text{rows }i,i+1\text{ of }S^{(N)}}
			\qquad |U|=|W|=\lambda_{i+1},\quad |V|=p_{i+1}.
		\end{gathered}
		\]
		\caption{Filling the last row and capping every column.}
		\label{fig:greene-column-capping}
		\VisualPanelLabel{fig:greene-column-capping}{a}{fig:probe-bottom-fill}
		\VisualPanelLabel{fig:greene-column-capping}{b}{fig:probe-all-capped}
	\end{figure}
	Columns \(g+1,\ldots,f\) fill first (Figure~\ref{fig:probe-bottom-fill}).
	After \(|S_1|-\ct_b(S)\) steps all columns end in \(b\)
	(Figure~\ref{fig:probe-all-capped}). By \eqref{eq:ordinary-restriction},
	\begin{equation}\label{eq:diag-max-cap}
		\begin{gathered}
			S^{(N)}_{<b}=S_{<b},\qquad |S^{(N)}_m|=\min(g+N,f),\\
			N+\ct_b(S)\ge |S_1|\quad\Longrightarrow\quad
			\sh(S^{(N)})=(N+\ct_b(S),\sh(S_{<b})).
		\end{gathered}
	\end{equation}
	
	Just before \(Q_1\), the first-row entries less than \(A\) form \(Q_{2,<A}\).
	Put \(H_k=\Pi_k\xleftarrow{\mathrm B}\rw(Q_{>1})\).
	Use \(x=x(H_k)\) and the gaps \(s_p\) defined before \eqref{eq:cap-cancellation-loss}.
	For \(S=R\), \((b,m,g,f)=(B,B-2,0,d)\).
	Shift the lower input \(B^k\rw(R)\) by \(-2\) and apply \eqref{eq:knuth-action},
	\eqref{eq:diag-max-cap} and Lemma~\ref{lem:cap} in rank \(s-1\)
	to obtain Table~\ref{tab:probe-prepared-coordinates}.
	\par\nobreak
	\begin{table}[H]
		\centering
		\[
		\begin{array}{|c|c|c|c|c|}
			\hline
			k& |R^{(k)}_{B-2}| & x_{A-1,1} & x_{A,2} & s_A\\ \hline
			0\le k<d&k&\alpha_2&\alpha_2-k&k\\ \hline
			d\le k\le M&d&\alpha_2&\alpha_2-d&d\\ \hline
		\end{array}
		\]
		\caption{Full columns and widths for \(\Pi_k\) before \(Q_1\).}
		\label{tab:probe-prepared-coordinates}
	\end{table}
	
	\emph{Cancellations.}
	For \(3\le p<A\) (so \(s>2\)), regard \(T=Q_{<A}\) as a tableau
	on \([2s-2]\). In rank \(s-1\), put \(U=T^{\rm red}\) and
	\(K=\PB(\rw(U_{>1}))\).
	Since \((T_{>2}-2)^{\rm red}=U_{>2}-2\) in rank \(s-2\),
	Figure~\ref{fig:complete-row-bumping} and
	\eqref{eq:determinant-free-representative} show that deleting the
	\(d\) full columns removes just \(2^d\) from the first output row
	(Figure~\ref{fig:probe-column-removal}).
	\par\nobreak
	\begin{figure}[H]
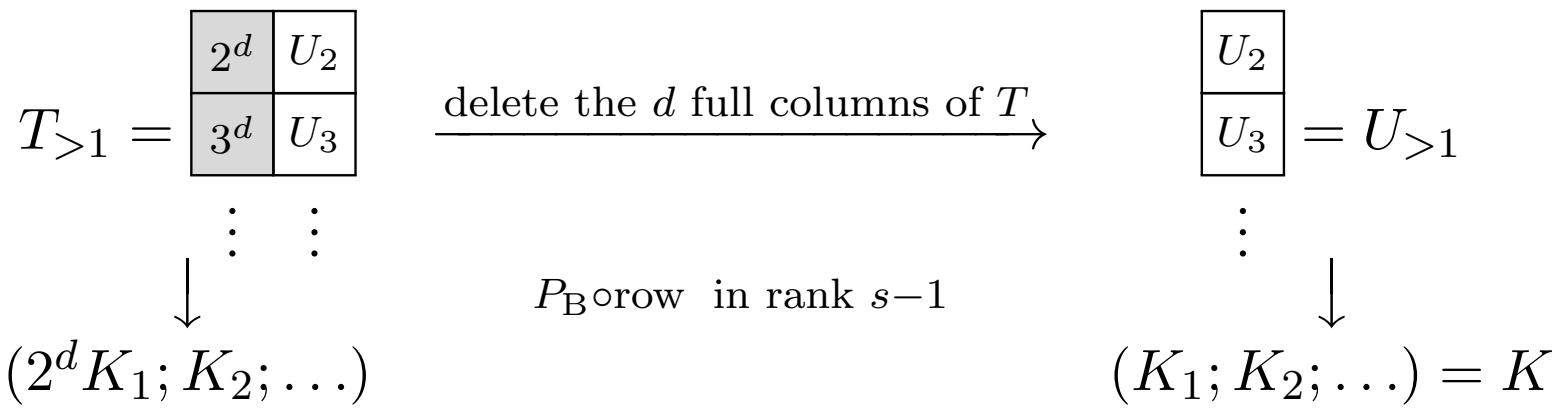

		\centering
		\[
		\begin{array}{c@{\quad}c@{\quad}c}
			T_{>1}=\RunTableau{*(entryshade)2^d & U_2\\*(entryshade)3^d & U_3\\
				\none[\vdots] & \none[\vdots]}
			&\xrightarrow{\text{delete the }d\text{ full columns of }T}&
			\RunTableau{U_2\\U_3\\\none[\vdots]}=U_{>1}\\[3pt]
			\big\downarrow & \scriptstyle\PB\circ\rw\ \text{in rank }s-1
			& \big\downarrow\\[2pt]
			(2^dK_1;K_2;\ldots) && (K_1;K_2;\ldots)=K
		\end{array}
		\]
		\caption{Deleting full columns leaves the lower output unchanged.}
		\label{fig:probe-column-removal}
	\end{figure}
	Since \((\Pi_k)_{\le A-1}=\varnothing\), Lemma~\ref{lem:paired-restriction}
	gives \((H_k)_{\le A-1}=\PB(\rw(T_{>1}))=(2^dK_1;K_2;\ldots)\).
	Hence \(s_p=d+x_{p-1,1}(K)-x_{p,2}(K)\ge d\) by interlacing.
	
	By column strictness, \(Q_1\) begins with \(1^e\), where \(e=q_{2,2}(Q)\ge d\).
	These \(e\) ones cancel all first-row \(2\)'s. As in Lemma~\ref{lem:cap},
	no further first-row cancellation occurs.
	Applying \eqref{eq:cap-cancellation-loss} to the rank-\(s\) tableau
	in Table~\ref{tab:probe-prepared-coordinates} just before inserting \(Q_1\)
	gives \(\ell_A=\min(e,s_3,\ldots,s_A)=\min(k,d)\).
	Each letter \(a\) of \(u\) outside this block of \(e\) ones adds
	\(\mathbf1_{\{a=A\}}\) to \(x_{A,1}\), since at least \(M-|Q|>0\)
	copies of \(A\) remain.
	The final \(x_{A-1,1}\) is independent of \(k\) by
	Lemma~\ref{lem:paired-restriction}. Thus
	\begin{equation}\label{eq:diag-family}
		\begin{aligned}
			x_{A,1}(\Pi_k\xleftarrow{\mathrm B}w)&=M+\ct_A(Q)-\min(k,d),\\
			\Delta_{1,A}^{\Pi_0}(w)-\Delta_{1,A}^{\Pi_k}(w)&=\min(k,d).
		\end{aligned}
	\end{equation}
	Since \(d=q_{B-2,B-2}(P)-q_{B,B}(P)<M\),
	\eqref{eq:diag-family} at \(k=M\) gives \eqref{eq:diag}.
	
	\emph{(1) Normalized content.}
	In rank \(n\), put \(d_j=q_{j,j}(P)\).
	Use a common \(M>2|w|\) for the words being compared.
	Lemma~\ref{lem:paired-restriction} gives the actions of \(w_{\le2s}\).
	By \eqref{eq:ordinary-restriction} and \eqref{eq:knuth-action},
	\(w_{\le2s}\sim_s\rw(P_{\le2s})\)
	(Figure~\ref{fig:rank-one-reservoir} for \(s=1\)).
	\par\nobreak
	\begin{figure}[H]
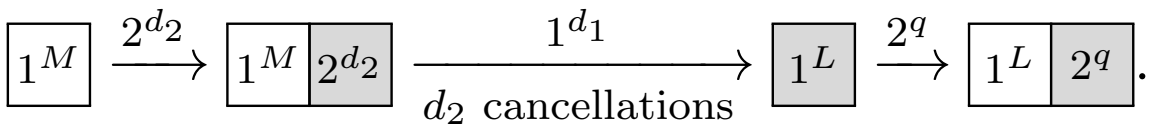

		\centering
		\[
		\begin{gathered}
			q=q_{1,2}(P),\qquad d_1\ge d_2,\qquad L=M+d_1-d_2\\[3pt]
			\RunTableau{1^M}
			\xrightarrow{2^{d_2}}\RunTableau{1^M & *(entryshade)2^{d_2}}
			\xrightarrow[d_2\text{ cancellations}]{1^{d_1}}
			\RunTableau{*(entryshade)1^L}
			\xrightarrow{2^q}\RunTableau{1^L & *(entryshade)2^q}.
		\end{gathered}
		\]
		\caption{The rank-one probe.}
		\label{fig:rank-one-reservoir}
	\end{figure}
	Apply \eqref{eq:diag} to \(w_{\le2s}\) for \(2\le s\le n\) and
	\eqref{eq:interval-count-probe} at \(a=t\) (all \(t\)'s then lie
	in row one). Deleting full columns gives
	\[
	\begin{aligned}
		\ct_1(Q)&=\Delta_{1,1}^{(1^M)}(w_{\le2})
		+\sum_{s=2}^n(d_{2s-2}-d_{2s})=d_1-d_{2n},\\
		\ct_t(Q)-\ct_{t-1}(Q)&=\ct_t(w)-\ct_{t-1}(w)
		=\Delta_{1,t}^{G_t}(w)\qquad(2\le t\le2n).
	\end{aligned}
	\]
	Thus the action determines \(\ct(Q)\) from its first coordinate
	and successive differences.
	
	\emph{Diagonal coordinates.}
	Set \(N=1+|Q|\), now determined by the action.
	For \(1\le r\le n\), Lemma~\ref{lem:paired-restriction}
	and prefix composition give the actions in Table~\ref{tab:diagonal-tests}.
	The shapes follow from \eqref{eq:ordinary-restriction} and \eqref{eq:diag-max-cap}.
	\par\nobreak
	\begin{table}[H]
		\centering
		\[
		\begin{array}{|c|c|c|}
			\hline
			j&\text{test word }v&\sh\PA(v)\\ \hline
			2r&u_{\le2r}&\sh(Q_{\le2r})\\ \hline
			2r-1&(2r)^N u_{\le2r}&(N+\ct_{2r}(Q),\sh(Q_{<2r}))\\ \hline
		\end{array}
		\]
		\caption{Rank-\(r\) tests for both diagonal coordinates.}
		\label{tab:diagonal-tests}
	\end{table}
	Both words satisfy \(\ct_1(v)=\ct_1(Q)\) and \(|v|\le2|Q|+1\).
	Using \(M'=4|Q|+3>2|v|\) in the rank-\(r\) content calculation,
	we recover each diagonal count from
	\[
	q_{j,j}(Q)=|Q_{j,\le j}|=(\sh\PA(v))_{2r}
	=\ct_1(Q)-\ct_1(\PA(v)^{\rm red}).\qedhere
	\]
\end{proof}

\begin{example}
	Take
	\[
	s=3,\qquad Q=(11;22;33;4),\qquad
	w=\rw(Q),\qquad M=8.
	\]
	Then \(d=q_{4,4}(Q)=1<e=q_{2,2}(Q)=2\).
By Figure~\ref{fig:probe-first-row-insertion} and
\eqref{eq:diag-max-cap},
\[
R=(33;45;5),\qquad
R^{(8)}=\PA(6^8\rw(R))=(336^6;45;56;6).
\]
	Deleting the full column \((3;4;5;6)\) of \(R^{(8)}\)
	on \([3,6]\) gives \((36^6;5;6)\).
	Figure~\ref{fig:probes-rank-three-example} traces the
	cancellations under \(Q_1=11\) and the losses in
	\eqref{eq:cap-cancellation-loss}.
\par\nobreak
\begin{figure}[H]
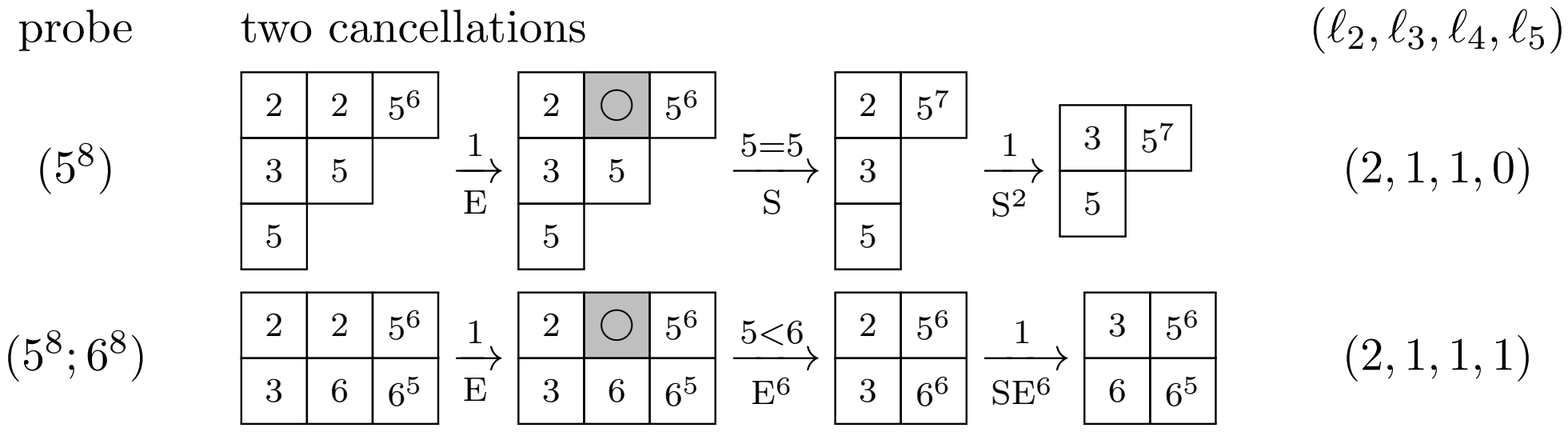

\centering
\[
\begin{array}{@{}c@{\qquad}l@{\qquad}c@{}}
\text{probe}&\text{two cancellations}&(\ell_2,\ell_3,\ell_4,\ell_5)\\[3pt]
(5^8)&
\RunTableau{2 & 2 & 5^6\\3 & 5\\5}
\xrightarrow[\mathrm E]{1}
\RunTableau{2 & *(pathshade)\hole & 5^6\\3 & 5\\5}
\xrightarrow[\mathrm S]{5=5}
\RunTableau{2 & 5^7\\3\\5}
\xrightarrow[\mathrm S^2]{1}
\RunTableau{3 & 5^7\\5}&(2,1,1,0)
\\ \noalign{\vskip 5pt}
(5^8;6^8)&
\RunTableau{2 & 2 & 5^6\\3 & 6 & 6^5}
\xrightarrow[\mathrm E]{1}
\RunTableau{2 & *(pathshade)\hole & 5^6\\3 & 6 & 6^5}
\xrightarrow[\mathrm E^6]{5<6}
\RunTableau{2 & 5^6\\3 & 6^6}
\xrightarrow[\mathrm S\mathrm E^6]{1}
\RunTableau{3 & 5^6\\6 & 6^5}&(2,1,1,1)
\end{array}
\]
\caption{Cancellations in the two rank-three probes.}
\label{fig:probes-rank-three-example}
\end{figure}
Thus \eqref{eq:diag-family} at \(k=8\) gives
\[
\Delta_{1,5}^{(5^8)}(w)
-\Delta_{1,5}^{(5^8;6^8)}(w)
=1=d.
\]
\end{example}

For \(w\in[2n]^*\) and \(1\le a\le b\le2n\), let
\(L_{a,b}(w)\) be the length of a longest weakly increasing
subsequence of \(w|_{[a,b]}\).
The \emph{grammic class} of \(w\) is determined by its action
\(R\mapsto\PA(Rw)_1\) on all rows \(R\), including the empty row.
These classes form the \emph{grammic monoid} under concatenation.
Equivalently, the class is determined by the \(L_{a,b}(w)\).
Indeed, by \eqref{eq:ordinary-restriction} and Schensted's theorem
\cite[Corollary to Lemma~1]{Knuth},
\[
 |(\PA(Rw)_1)_{\le b}|=\max_{1\le a\le b}
 \bigl(|R_{\le a}|+L_{a,b}(w)\bigr).
\]
Split a weakly increasing subsequence at its last letter \(a\) from \(R\),
taking \(a=1\) if there is none. Each candidate is attained by following
\(R_{\le a}\) with a longest such subsequence of \(w|_{[a,b]}\).
Conversely, for \(R=a^M\) with \(M>|w|\), the maximum is \(M+L_{a,b}(w)\).

Set \(f(w)=q_{2n,2n}(\PA(w))\), the number of full columns
of \(\PA(w)\).

\begin{corollary}\label{prop:interval-first-rows}
	If \(u\sim_n v\), then
	\[
	L_{a,b}(u)-L_{a,b}(v)=f(u)-f(v)
	\qquad(1\le a\le b\le2n).
	\]
	The action determines the grammic class of the reduced row word.
\end{corollary}

\begin{proof}
	Choose \(M>\max\{|u|,|v|\}\).
	For \(w\in\{u,v\}\), Schensted's theorem applied to \(w|_{[a,b]}\),
	\eqref{eq:ordinary-restriction},
	\eqref{eq:reservoir-first-row} and
	\eqref{eq:interval-count-probe} give
	\[
	L_{a,b}(w)-f(w)
	=\ct_{\max\{1,a-1\}}\bigl(\PA(w)^{\rm red}\bigr)
	+\sum_{t=\max\{2,a\}}^b\Delta_{1,t}^{G_a}(w).
	\]
	Both terms agree for \(u,v\) by Theorem~\ref{thm:content}(1)
	and \(u\sim_n v\), proving the first assertion.
	
	By \eqref{eq:determinant-free-representative}, the reduced
	row words are \(\sim_n\)-equivalent with \(f=0\).
	Hence their \(L_{a,b}\) agree on every interval,
	so they belong to the same grammic class.
\end{proof}

\subsection{A rectangular complement identity}

Work in rank \(r\) with \(m=2r\).
Let \(A\) be an ordinary tableau on \([m]\) of shape \(\mu\) and
width \(L=\mu_1\). For \(\eta\in\Z^m\), set
\(\eta^\vee_i=L-\eta_{m+1-i}\) for \(i\in[m]\).

An \emph{oscillating record} starts at \(\varnothing\) and adds or removes
one cell at each step, passing through partitions with at most \(r\) rows.

\begin{lemma}\label{lem:cap-weight}
	If \(1\le p\le r\) and \(\ct_a(A)=L\) for \(m-p+2\le a\le m\), then
	\(\sh(\PB(\rw(A)))_i=\mu^\vee_i\) for \(1\le i<p\).
\end{lemma}

\begin{proof}
Let \(\mathbf U^\imath\) be the \(\imath\)quantum group
of type AII generated by
\(E_i,F_i,K_i^{\pm1}\) for odd \(i\in[m-1]\) and
	\begin{equation}\label{eq:rectangular-even}
		B_{2j}=F_{2j}-q[E_{2j-1},[E_{2j+1},E_{2j}]_{q^{-1}}]_{q^{-1}}K_{2j}^{-1}
		\qquad(1\le j<r).
	\end{equation}
	Here \(K_i=\mathsf D_i\mathsf D_{i+1}^{-1}\).
	
	For partitions \(\lambda,\nu\) of lengths at most \(m,r\), respectively,
	use the canonical basis \(b_T\) of \(V(\lambda)\) and the King basis
	\(b_T^\imath\) of \(V^\imath(\nu)\). Take the lattices spanned by these bases
	over \(\mathcal A_\infty=\{f\in\mathbb Q(q):f\text{ is regular at }\infty\}\).
	Bars denote reduction modulo \(q^{-1}\), coefficientwise since the Gram matrices reduce to \(I\).
	
The \(\mathbf U^\imath\)-map \(p_\nu:V(\nu)\to V^\imath(\nu)\)
of \cite[Proposition~5.2.1]{W26} restricts to the following
\(\mathbb Q(q)\)-linear isomorphism
	\[
	\bigoplus_{T\in\operatorname{King}_r(\nu)} \mathbb Q(q)b_T
	\xrightarrow[\sim]{\ p_\nu\ } V^\imath(\nu),
	\qquad \overline{p_\nu(b_T)}=\bar b_T^\imath .
	\]
	The restriction commutes with the odd \(K_i\) and is invertible since its matrix reduces to \(I\).
	As \(\mathrm{wt}(b_T)=\ct(T)\) by \cite[Theorem~5.1.1(2)]{W26},
	the joint \(K_{2j-1}\)-character of \(V^\imath(\nu)\) is
	\[
	\sum_{T\in\operatorname{King}_r(\nu)}
	\prod_{j=1}^r y_j^{\ct_{2j-1}(T)-\ct_{2j}(T)}
	=s_\nu(y_1,\ldots,y_r)+\text{terms of total degree }<|\nu|.
	\]
	In top degree all entries are odd, so the King condition is automatic
	and \(2j-1\mapsto j\) gives the Schur polynomial. This determines \(\nu\).
	Since \([y^\nu]s_\nu=1\), every endomorphism acts by a scalar on this
	weight line, hence on the simple module \(V^\imath(\nu)\).
	
Let \(X_\lambda\) and \(Y_\nu\) be the multiplicity spaces
with bases indexed by standard Young tableaux of shape
\(\lambda\) (\(|\lambda|=N\)) and oscillating records of
length \(N\) ending at \(\nu\), respectively.
	
	By \cite[Theorems~5.1.1(1), 5.4.3 and~6.1.3]{W26},
	the two quantum Robinson--Schensted maps and
	their reductions for \(w\in[m]^N\) are
	\begin{equation}\label{eq:quantum-rs}
		\begin{array}{c@{\quad}c@{\quad}c@{\quad}c@{\quad}c}
			\displaystyle\bigoplus_\lambda V(\lambda)\otimes X_\lambda
			&\xleftarrow{\ \mathcal R_{\mathrm A}\ }&
			V(1)^{\otimes N}
			&\xrightarrow{\ \mathcal R_{\mathrm B}\ }&
			\displaystyle\bigoplus_\nu V^\imath(\nu)\otimes Y_\nu
			\\[5pt]
			\bar b_{\PA(w)}\otimes Q_{\mathrm A}(w)
			&\xleftarrow{\ \overline{\mathcal R}_{\mathrm A}\ }&
			\bigotimes_{i=1}^N\bar b_{w_i}
			&\xrightarrow{\ \overline{\mathcal R}_{\mathrm B}\ }&
			\bar b^\imath_{\PB(w)}\otimes Q_{\mathrm B}(w),
		\end{array}
	\end{equation}
	where \(Q_{\mathrm A}(w)\) and \(Q_{\mathrm B}(w)\)
	record the successive shapes under ordinary and Berele
	insertion from \(\varnothing\), respectively.
	
	Both reductions are permutations, so the \(\mathbf U^\imath\)-isomorphism
	\(C=\mathcal R_{\mathrm B}\mathcal R_{\mathrm A}^{-1}\) identifies the lattices.
	The right side is semisimple, hence so is each \(V(\lambda)\) on restriction.
	For the \(V^\imath(\nu)\)-isotypic projections \(e_\nu\) on the right and
	\(\pi_{\lambda,\nu}\) on \(V(\lambda)\),
	\[
	C^{-1}e_\nu C=\bigoplus_\lambda\pi_{\lambda,\nu}\otimes 1_{X_\lambda}.
	\]
For \(L_\lambda=\bigoplus_T\mathcal A_\infty b_T\),
the second line of \eqref{eq:quantum-rs}
with \(w=\rw(T)\) gives
	\begin{equation}\label{eq:rectangular-isotypic}
		\pi_{\lambda,\nu}L_\lambda\subseteq L_\lambda,\qquad
		\overline{\pi_{\lambda,\nu}b_T}
		=\mathbf1_{\{\sh(\PB(\rw(T)))=\nu\}}\,\bar b_T .
	\end{equation}
	The ordinary weight projection \(\mathrm{pr}_\eta\) is diagonal, whence
	\begin{equation}\label{eq:rectangular-trace}
		\left.\operatorname{tr}_{V(\lambda)}(\pi_{\lambda,\nu}\mathrm{pr}_\eta)
		\right|_{q=\infty}
		=\#\{T\mid\sh(T)=\lambda,\ \ct(T)=\eta,\ \sh(\PB(\rw(T)))=\nu\}.
	\end{equation}
	
	Consider the \(\mathbb Q(q)\)-algebra involution of \(U_q(\mathfrak{gl}_m)\)
	\begin{equation}\label{eq:rectangular-involution}
		\theta(\mathsf D_a)=q^L\mathsf D_{m+1-a}^{-1},\qquad
		\theta(E_i)=E_{m-i},\quad\theta(F_i)=F_{m-i},\quad\theta(K_i)=K_{m-i}.
	\end{equation}
	Since \(E_{2j-1}\) and \(E_{2j+1}\) commute, \eqref{eq:rectangular-even}
	gives \(\theta(B_{2j})=B_{m-2j}\).
	Pullback sends \(\eta\) to \(\eta^\vee\) and preserves highest weight lines.
	It also preserves the type of each simple constituent, since reversing
	the odd \(K_i\) leaves \(s_\nu\) unchanged. Hence
	\[
	D:V(\mu)^\theta\xrightarrow{\sim}V(\mu^\vee),\qquad
	D(\pi_{\mu,\nu}\mathrm{pr}_\eta)D^{-1}
	=\pi_{\mu^\vee,\nu}\mathrm{pr}_{\eta^\vee}.
	\]
	Taking traces, then specializing in \eqref{eq:rectangular-trace}, gives
	equal counts for \((\mu,\eta)\) and \((\mu^\vee,\eta^\vee)\).
	For \(\eta=\ct(A)\) and \(\nu=\sh(\PB(\rw(A)))\) this count is positive.
	Thus some \(T\) satisfies
	\begin{equation}\label{eq:rectangular-match}
		\sh(T)=\mu^\vee,\qquad \ct(T)=\ct(A)^\vee,\qquad
		\sh(\PB(\rw(T)))=\sh(\PB(\rw(A))).
	\end{equation}
	For \(i<p\), \(\ct_i(T)=L-\ct_{m+1-i}(A)=0\).
	Every letter entering row \(i<p\) is therefore at least \(p+i-1>2i-1\).
	No cancellation starts there and no hole moves up. Hence
	\[
	\sh(\PB(\rw(A)))_i=\sh(\PB(\rw(T)))_i
	=\sh(\PA(\rw(T)))_i=\mu^\vee_i \qquad(1\le i<p).\qedhere
	\]
\end{proof}

Let \(u,v\in[m]^N\) satisfy \(\PA(u)=\PA(v)\).
On the left-hand direct sum in \eqref{eq:quantum-rs},
let \(S\) interchange \(Q_{\mathrm A}(u)\) and
\(Q_{\mathrm A}(v)\), fixing all other records and
acting trivially on each \(V(\lambda)\).
Since \(S\) is \(U_q(\mathfrak{gl}_m)\)-linear, \(CSC^{-1}\) is
\(\mathbf U^\imath\)-linear.
The scalar endomorphism property above gives
\[
CSC^{-1}
=\bigoplus_\nu 1_{V^\imath(\nu)}\otimes M_\nu,
\qquad M_\nu\in\operatorname{GL}(Y_\nu).
\]
Modulo \(q^{-1}\), this map sends the Berele--RS pair
of \(u\) to that of \(v\) while preserving the King label.
Hence \(\PB(u)=\PB(v)\).

For odd \(b\in[m-1]\), put \(c=b+1\) and denote by
\(\mathrm{sig}_b(w)\) the \(cb\to\varepsilon\) normal form
of \(w|_{[b,c]}\).

\begin{lemma}\label{lem:black-pair}
	If every column of \(A\) contains both \(b\) and \(c\), then
	\(\mathrm{sig}_b(\rw(\PB(\rw(A))))=\varepsilon\).
\end{lemma}

\begin{proof}
	Knuth moves preserve \(\mathrm{sig}_b\).
	Their only nontrivial restrictions to \([b,c]\) are
	\(bcb\leftrightarrow cbb\) and \(cbc\leftrightarrow ccb\),
	reducing to \(b\) and \(c\), respectively.
	
	In the current row word, omit the hole and place any incoming
	letter immediately after the row it enters.
	Appending and east slides leave this word unchanged.
	An ordinary bump gives \(PyZx\equiv_{\mathrm K}yPxZ\)
	for \(P\le x<y\le Z\) (Figure~\ref{fig:cancel-local-ordinary}).
	Figure~\ref{fig:black-pair-local} treats the remaining steps.
	\par\nobreak
	\begin{figure}[H]
		\centering
		\[
		\begin{gathered}
			\text{(a) Cancellation in row }i,\qquad
			a=2i-1,\quad d=2i,\quad s\ge0,\quad t>0,\quad U,V>d\\[3pt]
			\RunTableau{a^s & *(entryshade)d^t & U\\V}
			\xrightarrow{a}
			\RunTableau{*(pathshade)\hole & a^s & \FitTableauCell{d^{t-1}} & U\\V}
			\qquad
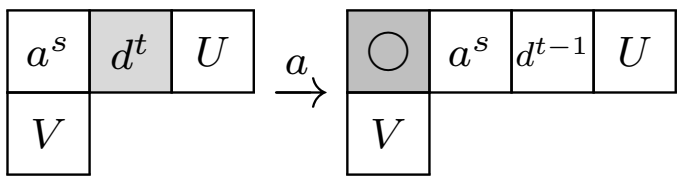
			\begin{aligned}
				a^s d^t U a&\longmapsto a^s d^{t-1}U,\\
				a=b\quad\Longrightarrow\quad b^s c^{t-1}\underbrace{cb}_{\to\varepsilon}
				&\longmapsto b^s c^{t-1}.
			\end{aligned}\\[6pt]
			\text{(b) South slide}\qquad
			|P|=|Q|,\quad |Y|\ge |Z|,\quad Q\le z\le Y\\
			P_j<Q_j\ (1\le j\le |Q|),\qquad Y_j<Z_j\ (1\le j\le |Z|)\\[3pt]
			\RunTableau{P & *(pathshade)\hole & Y\\ Q & *(entryshade)z & Z}
			\xrightarrow{\mathrm S}
			\RunTableau{P & *(entryshade)z & Y\\ Q & *(pathshade)\hole & Z}
			\qquad
			\PA(QzZPY)=\PA(QZPzY)=(PzY;QZ).
		\end{gathered}
		\]
		\caption{Cancellation and a south slide.}
		\label{fig:black-pair-local}
		\VisualPanelLabel{fig:black-pair-local}{a}{fig:black-pair-transfer}
		\VisualPanelLabel{fig:black-pair-local}{b}{fig:black-pair-order}
	\end{figure}
	Cancellation deletes an adjacent \(cb\) from the restricted word if
	\(a=b\) and leaves it unchanged otherwise (Figure~\ref{fig:black-pair-transfer}).
	Inserting either row word in Figure~\ref{fig:black-pair-order}, we find
	that \(P\) bumps \(Q\), and \(Y\) and \(zY\), respectively, bump all of \(Z\)
	by Figure~\ref{fig:complete-row-bumping}.

	Thus
\(\mathrm{sig}_b(\rw(T\xleftarrow{\mathrm B}x))
=\mathrm{sig}_b(\rw(T)x)\)
for every King tableau \(T\) and \(x\in[m]\).
Iteration from \(\varnothing\) gives
\begin{equation}\label{eq:black-pair-signature}
	\mathrm{sig}_b(\rw(\PB(w)))=\mathrm{sig}_b(w)
	\qquad(w\in[m]^*).
\end{equation}
By the column hypothesis, \(\cw(A)|_{[b,c]}=(cb)^L\).
Since \(\rw(A)\equiv_{\mathrm K}\cw(A)\),
\eqref{eq:black-pair-signature} and the Knuth invariance
of \(\mathrm{sig}_b\) give
\[
	\mathrm{sig}_b(\rw(\PB(\rw(A))))
	=\mathrm{sig}_b(\rw(A))
	=\mathrm{sig}_b(\cw(A))
	=\mathrm{sig}_b((cb)^L)
	=\varepsilon.
\]
This proves the lemma.
\end{proof}

\subsection{The staircase probe}

Fix \(j\ge3\) and work in rank \(r=j-1\) with \(B=2r\).
Define \(S_M\) by
\[
(S_M)_i=(j+i)^M(j+i+1)^M\cdots B^M,
\qquad |(S_M)_i|=(r-i)M
\qquad(1\le i<r).
\]
The columns increase by \(1\), and \(j+i\ge2i-1\).
Thus \(S_M\) is King by Definition~\ref{def:King-tableau}.

For \(w\in[B]^*\), suppress the parameters \(j,M\) and set
\[
Z_{a,i}(w)=x_{a,i}(S_M\xleftarrow{\mathrm B}w),
\qquad
\rho_i(w)=Z_{B,i}(w),
\qquad
\lambda(w)=\sh\PA(w_{\le j}).
\]

\begin{theorem}\label{thm:stairs}
	For \(N\in\Z_{\ge0}\), the identity
	\begin{equation}\label{eq:staircase-rows}
		\rho_i(w)=(j-i-1)M-\lambda_{j-i+1}(w)+\ct_{B-i+1}(w)
		\qquad(1\le i<r)
	\end{equation}
	holds for every \(w\in[B]^*\) of length \(N\) if and only if \(M\ge N\).
\end{theorem}

\begin{proof}
	For \(w=(B-1)^N\), the first \(\min(M,N)\)
	inputs bump \(B\) and the rest append. Since
	\(\lambda_j(w)=\ct_B(w)=0\) and \(\rho_1(w)=(j-2)M+(N-M)_+\),
	\eqref{eq:staircase-rows} requires \(M\ge N\).
	
	\emph{Low letters.}
	Let \(w\in[j]^*\) with \(|w|\le M\). For the empty word the formula
	follows from the row lengths of \(S_M\), so assume \(w\ne\varepsilon\).
	Form \(C\) by appending \(j+1,\ldots,B\) to the bottom of each of the
	\(L=\lambda_1(w)\) columns of \(\PA(w)\). Delete the first \(L\)
	columns of \(S_M\) to obtain \(S'\). Since the original column heights
	satisfy \(h_1\ge\cdots\ge h_L\), the added entries increase weakly along rows.
	In the rowwise concatenation \(C\,|\,S'\), each row increases weakly
	across the boundary (Figure~\ref{fig:staircase-seam}).
	\par\nobreak
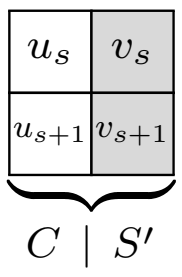
	\begin{figure}[H]
		\centering
		\[
		\underbrace{\RunTableau{u_s&*(entryshade)v_s\\
				\FitTableauCell{u_{s+1}}&*(entryshade)\FitTableauCell{v_{s+1}}}}_
		{C\ \mid\ S'}
		\qquad
		\begin{gathered}
			u_\nu\le j+(\nu-h_L)_+<j+\nu\le v_\nu\\
			(\nu=s,s+1,\ v_\nu\text{ present}).
		\end{gathered}
		\]
		\caption{The last column of \(C\) and the first of \(S'\), when present.}
		\label{fig:staircase-seam}
	\end{figure}
	
	Table~\ref{tab:staircase-cutoffs} lists the shapes at each cutoff
	\(a=j+d\) with \(0\le d\le B-j\).
	\par\nobreak
	\begin{table}[H]
		\centering
		\[
		\begin{array}{|c|c|c|}
			\hline
			\text{tableau} &\text{first }d\text{ rows}&\text{remaining rows}\\ \hline
			(S_M)_{\le a}&(dM,\ldots,M)&\varnothing\\ \hline
			C_{\le a}&(L,\ldots,L)&\lambda(w)\\ \hline
			S'_{\le a}&(dM-L,\ldots,M-L)&\varnothing\\ \hline
			(C\,|\,S')_{\le a}&(dM,\ldots,M)&\lambda(w)\\ \hline
		\end{array}
		\]
		\caption{Row lengths at \(a=j+d\), with an empty first block for \(d=0\).}
		\label{tab:staircase-cutoffs}
	\end{table}
	For \(H\in\{S_M,C\,|\,S'\}\) and \(j<a\le B\), each of the \(dM\)
	columns \(D\) of \(H_{\le a}\) ends in \(a\).
	Successive Knuth moves \(yzx\equiv_{\mathrm K}yxz\) give
	\(a\cw(D)\equiv_{\mathrm K}\cw(D)a\), so
	\(\cw(H_{\le a})\equiv_{\mathrm K}a^{dM}\cw(H_{<a})\).
	Iterating to \(j\), where the truncations are \(\varnothing\)
	and \(\PA(w)\), gives
	\begin{equation}\label{eq:staircase-cap-juxtaposition}
		\cw(C)\cw(S')\equiv_{\mathrm K}\rw(S_M)w,
		\qquad \PA(\rw(S_M)w)=C\,|\,S'.
	\end{equation}
	
	\emph{Complementary widths.}
	Put \(K=\PB(\cw(C))=\PB(\rw(C))\) by \eqref{eq:knuth-action}.
	For even \(a\in[j+1,B]\), Lemma~\ref{lem:paired-restriction}
	gives \(K_{\le a}=\PB(\rw(C_{\le a}))\) in rank \(a/2\).
	In Figure~\ref{fig:staircase-complement}, boxes are vertical blocks
	in columns \(c,c+1\) (\(1\le c<L\)).
	\par\nobreak
	\begin{figure}[H]
		\centering
		\[
		\begin{gathered}
			Q=(a+1,\ldots,B),\qquad |U|=|V|=h_{c+1}+a-j,\\
			|P|=|D|=h_c-h_{c+1},\quad |E|=|F|=j-h_c,\\[4pt]
			\underbrace{(UPQ,VQ)}_{\text{columns }c,c+1\text{ of }C}
			\xrightarrow{\le a}
			\RunTableau{U&V\\P}
			\xrightarrow{\text{complete}}
			\underbrace{\RunTableau{U&V\\P&*(pathshade)D\\*(entryshade)E&*(entryshade)F}}_
			{\text{height }a}
			\xrightarrow[\text{unused slots}]{180^\circ}
			\underbrace{\RunTableau{*(entryshade)F&*(entryshade)E\\*(pathshade)D}}_
			{\text{columns }L-c,L+1-c},\\[3pt]
			\#\{\text{unused cells in column }c\}=a-(h_c+a-j)=j-h_c
			\qquad(1\le c\le L).
		\end{gathered}
		\]
		\caption{Rotating the unused cells of the height-\(a\) rectangle.}
		\label{fig:staircase-complement}
	\end{figure}
	Every column of \(C_{\le a}\) contains \([j+1,a]\).
	Lemma~\ref{lem:cap-weight} with \(p=a-j+1\le a/2\)
	and Table~\ref{tab:staircase-cutoffs} give
	\begin{equation}\label{eq:staircase-cap-width}
		|K_{i,\le a}|=\#\{c\in[L]:j-h_c\ge i\}
		=L-\lambda_{j-i+1}(w)\qquad(1\le i\le a-j).
	\end{equation}
	For \(1\le i<r\), put \(b=j+i\).
	Comparing \(a=2\lceil b/2\rceil\) and \(B\) in
	\eqref{eq:staircase-cap-width} gives \(K_i\le 2\lceil b/2\rceil\).
	For odd \(b\), the same bound gives \(K_t<b\) for \(t<i\).
	If \(K_i\) contained \(b+1\), then \(\rw(K)|_{[b,b+1]}\)
	would end in \(b+1\),
	contradicting Lemma~\ref{lem:black-pair} for \(C\). Hence
	\begin{equation}\label{eq:staircase-cap-letter}
		K_i\le j+i\qquad(1\le i<r).
	\end{equation}
	
	\emph{Tail columns.}
	By \eqref{eq:staircase-cap-juxtaposition} and \eqref{eq:knuth-action},
	\(S_M\xleftarrow{\mathrm B}w=K\xleftarrow{\mathrm B}\cw(S')\).
	For a column of \(S'\) of height \(\ell\), let \(R_i\) be row \(i\) before
	we insert its column word (Figure~\ref{fig:staircase-tail-update}).
	Initially \(R_i=K_i\le j+i\le B-\ell+i\) by \eqref{eq:staircase-cap-letter}.
	\par\nobreak
	\begin{figure}[H]
		\centering
		\[
		\begin{gathered}
			1\le i\le s\le\ell<r,\qquad
			R_i\le B-\ell+i\le a=B-s+i,\qquad a>2i-1,\\[3pt]
			\begin{aligned}
				i<s:\quad&
				R_i\,\RunTableau{*(entryshade)b}
				\xrightarrow[b\downarrow]{a}
				R_i\,\RunTableau{*(entryshade)a}
				&&\qquad b=B-(s-1)+i=a+1,\\[3pt]
				i=s:\quad&
				R_s\xrightarrow{\ B\ } R_s\,\RunTableau{*(entryshade)B}
				&&\qquad a=B .
			\end{aligned}
		\end{gathered}
		\]
		\caption{Step \(s\) of the column word \(B(B-1)\cdots(B-\ell+1)\).}
		\label{fig:staircase-tail-update}
	\end{figure}
	Each row \(i\le\ell\) gains a final \(B-\ell+i\).
	Since the column heights decrease weakly, the bound persists.
	By \eqref{eq:staircase-cap-width},
	\begin{equation}\label{eq:staircase-low}
		\rho_i(w)=\underbrace{|K_i|}_{L-\lambda_{j-i+1}(w)}
		+\underbrace{|S'_i|}_{(r-i)M-L}
		=(r-i)M-\lambda_{j-i+1}(w)\qquad(1\le i<r).
	\end{equation}
	
	For \(j=5\) and \(\PA(w)=(12;23;3;4)\), we have
	\(\cw(C)=8764321\,87632\). Figure~\ref{fig:staircase-tail-example}
	shows how the next three letters \(876\) enter \(K\).
	\par\nobreak
	\begin{figure}[H]
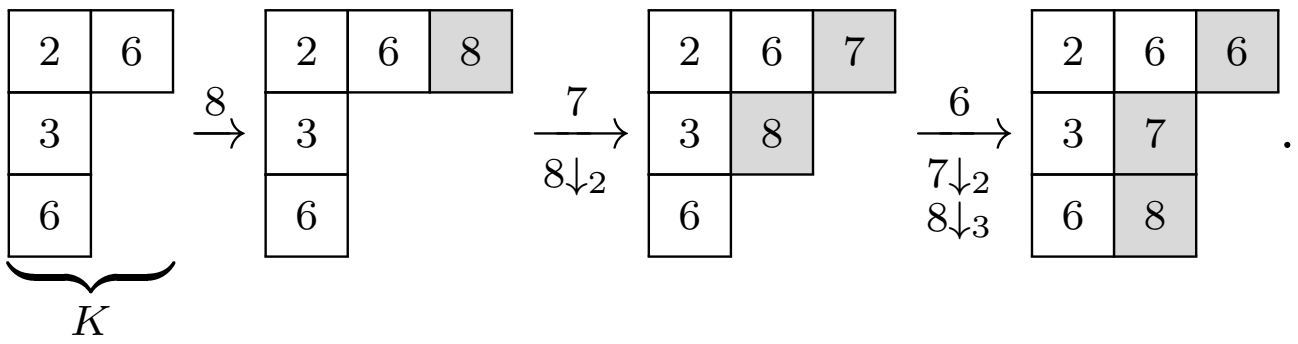

		\centering
		\[
		\underbrace{\RunTableau{2&6\\3\\6}}_K
		\xrightarrow{8}
		\RunTableau{2&6&*(entryshade)8\\3\\6}
		\xrightarrow[8\downarrow_2]{7}
		\RunTableau{2&6&*(entryshade)7\\3&*(entryshade)8\\6}
		\xrightarrow[\substack{7\downarrow_2\\8\downarrow_3}]{6}
		\RunTableau{2&6&*(entryshade)6\\3&*(entryshade)7\\6&*(entryshade)8}.
		\]
		\caption{Insertion of the first tail column for \(j=5\).}
		\label{fig:staircase-tail-example}
	\end{figure}
	
	\emph{Mixed words.}
	For \(w\in[B]^*\) with \(|w|\le M\), we prove
	\begin{equation}\label{eq:staircase-mixed}
		Z_{a,i}(w)-Z_{a,i}(w_{\le j})
		=\ct_{a-i+1}(w|_{[j+1,B]})
		\qquad(1\le i\le a\le B).
	\end{equation}
	Both sides vanish for inadmissible pairs since \(a-i+1\le r\).
	We induct on \(|w|\), starting with \(\varepsilon\).
	Write \(w=uy\) with \(y\in[B]\). Use primed quantities for \(u\)
	and unprimed quantities for \(u_{\le j}\).
	
	By Table~\ref{tab:grouped-updates}, a single-letter insertion visits
	any given level at most once. For \(a<B\), an increment
	\(\Delta x_{a,i}=1\) implies \(\Delta x_{a+1,i}\ge0\).
	It follows that \(\Delta g_+\ge-1\) and
	\begin{equation}\label{eq:staircase-gap}
		\min(g_+,g'_+)\ge q_{i,a+1}(S_M)-|u|=M-|u|>0\qquad(j+i-1\le a<B).
	\end{equation}
	For \(y>j\), \eqref{eq:grouped-positive} and \eqref{eq:staircase-gap}
	force a bump at each visited level below \(B\)
	(Figure~\ref{fig:staircase-high-letter}).
	\par\nobreak
	\begin{figure}[H]
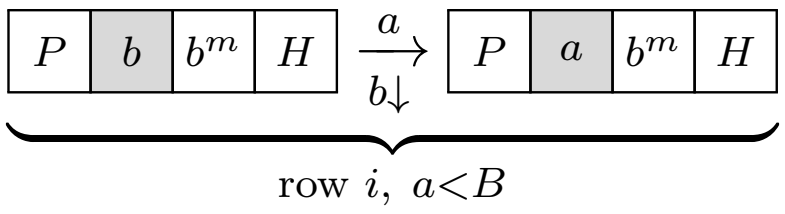

		\centering
		\[
		\begin{gathered}
			(y,1)\longrightarrow\cdots\longrightarrow(B,B-y+1),\qquad
			a=y+i-1>2i-1\quad(1\le i\le B-y+1),\\[3pt]
			\underbrace{\RunTableau{P&*(entryshade)b&b^m&H}
				\xrightarrow[b\downarrow]{a}
				\RunTableau{P&*(entryshade)a&b^m&H}}_{\text{row }i,\ a<B}
			\qquad b=a+1,\quad m=g'_+-1,\quad P\le a<b<H .
		\end{gathered}
		\]
		\caption{The path of \(y>j\), ending with an append at level \(B\).}
		\label{fig:staircase-high-letter}
	\end{figure}
	Exactly the coordinates with \(a-i+1=y\) increase by one.
	
	For \(y\le j\), both paths start at \((+,y,1,1)\).
	Suppose they reach level \(a<B\) in the same row \(i\) with the same
	sign. Neither level \(a\) nor level \(a+1\) has yet changed.
	Figure~\ref{fig:staircase-low-letter}
	compares the two splits using \eqref{eq:grouped-positive}--\eqref{eq:grouped-negative},
	the bound \eqref{eq:staircase-gap} and the shifts
	\(\delta_{a,i}=\ct_{a-i+1}(u|_{[j+1,B]})\) from the induction hypothesis.
	\par\nobreak
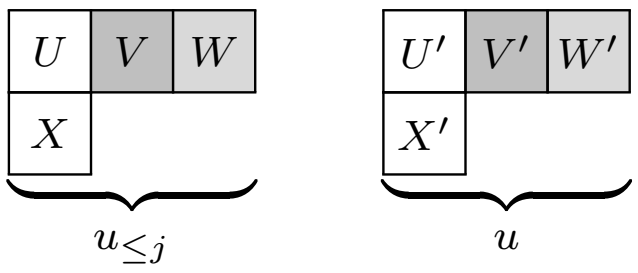
	\begin{figure}[H]
		\centering
		\[
		\begin{gathered}
			\underbrace{\RunTableau{U&*(pathshade)V&*(entryshade)W\\X}}_{u_{\le j}}
			\qquad
			\underbrace{\RunTableau{U'&*(pathshade)V'&*(entryshade)W'\\X'}}_{u}
			\qquad
			\begin{aligned}
				|U|=|X|&=Z_{a+1,i+1}(u_{\le j}),&
				|UV|&=Z_{a,i}(u_{\le j}),\\
				g_-&=|V|,& W&=(a+1)^{g_+}.
			\end{aligned}\\[5pt]
			\begin{aligned}
				g'_- -g_-&=\delta_{a,i}-\delta_{a+1,i+1}=0,
				&c'_- =c_-&=\min(1,g_-),\\
				g'_+ -g_+&=\delta_{a+1,i}-\delta_{a,i},
				&c'_+ =c_+&=
				\begin{cases}
					\min(1,g_+)&a+1<j+i,\\
					1&a+1\ge j+i .
				\end{cases}
			\end{aligned}
		\end{gathered}
		\]
		\caption{Rows \(i,i+1\) through \(a+1\) and the two unit splits.}
		\label{fig:staircase-low-letter}
	\end{figure}
	The splits agree. By Table~\ref{tab:grouped-updates}, the updates coincide
	and the paths enter level \(a+1\) in the same row with the same sign.
	The terminal updates at \(B\) also agree, proving \eqref{eq:staircase-mixed}.
	For \(i<r\), we have \(B-i+1>j\), so
	\(\rho_i(w)=\rho_i(w_{\le j})+\ct_{B-i+1}(w)\).
	Now \eqref{eq:staircase-low} gives \eqref{eq:staircase-rows}.
\end{proof}

\begin{corollary}\label{cor:frozen}
	For \(w\in[2n]^*\), the rank-\(n\) Berele action determines
	\((\PA(w)^{\rm red})_{\le n+1}\).
\end{corollary}

\begin{proof}
	Put \(Q=\PA(w)^{\rm red}\), \(u=\rw(Q)\), and
	\(\lambda^{[j]}=\sh(Q_{\le j})\) for \(0\le j\le n+1\).
	By \eqref{eq:determinant-free-representative}, \(u\sim_n w\).
	By Theorem~\ref{thm:content}(1), the action determines \(\ct(Q)\)
	and hence \(M=2|Q|+1\).

	For the first row, \eqref{eq:reservoir-first-row} gives
	\[
	\lambda^{[j]}_1
	=\ct_1(Q)+\sum_{a=2}^j\Delta_{1,a}^{G_1}(u)
	\qquad(1\le j\le n+1).
	\]
	For \(3\le j\le n+1\), Lemma~\ref{lem:paired-restriction} lets us
	recover the rank-\((j-1)\) action of \(u_{\le 2j-2}\).
	Using \eqref{eq:ordinary-restriction} and substituting \(i=j-k+1\)
	in \eqref{eq:staircase-rows}, we obtain
	\[
	\lambda_k^{[j]}
	=(k-2)M+\ct_{j+k-2}(Q)
	-\rho_{j-k+1}(u_{\le 2j-2})
	\qquad(3\le k\le j\le n+1).
	\]
	Subtracting the known parts from \(|Q_{\le j}|\) leaves
	\[
	\lambda^{[j]}_2
	=\sum_{a=1}^j\ct_a(Q)-\lambda^{[j]}_1
	-\sum_{k=3}^j\lambda^{[j]}_k
	\qquad(2\le j\le n+1).
	\]
	Since \(\lambda^{[0]}=\varnothing\), the differences
	\[
	q_{i,a}(Q)=\lambda_i^{[a]}-\lambda_i^{[a-1]}
	\qquad(1\le i\le a\le n+1)
	\]
	determine \(Q_{\le n+1}\).
\end{proof}

\subsection{The four-letter threshold}

In the grammic monoid, \(dbac=badc\) for \(a<b\le c<d\).
Indeed, restrictions to an interval omitting \(b\) or \(d\) coincide.
An interval containing both also contains \(c\), and both restrictions
have a longest weakly increasing subsequence of length two.
In particular, \(j21i=21ji\) for \(2\le i<j\le2n\).
We use the Knuth equivalences
\begin{equation}\label{eq:threshold-knuth}
	j21i\equiv_{\mathrm K}j2i1\equiv_{\mathrm K}2ji1,
	\qquad 2j1i\equiv_{\mathrm K}21ji .
\end{equation}

\begin{proposition}\label{prop:sharp}
	Let \(n\ge2\) and \(2\le i<j\le2n\). Then
	\[
	\begin{gathered}
		j21i\sim_n2j1i
		\quad\Longleftrightarrow\quad 21ji\sim_n2ji1
		\quad\Longleftrightarrow\quad j\ge n+2,\\
		\PA(21ji)=(1i;2j),\qquad \PA(2ji1)=(1i;2;j).
	\end{gathered}
	\]
	The cutoff \(n+1\) in Corollary~\ref{cor:frozen} is sharp.
\end{proposition}

\begin{proof}
	The first equivalence follows from \eqref{eq:threshold-knuth}
	and \eqref{eq:knuth-action}. Write
	\(S\cdot w=S\xleftarrow{\mathrm B}w\) for King tableaux \(S\).
	
	\emph{Northwest deletion.}
	For a nonempty ordinary tableau \(S\), remove the northwest entry
	to obtain \(S^\square\). Let \(D(S)\) be the rectification of
	\(S^\square\) (Figure~\ref{fig:threshold-northwest}).
	For \(m=S(1,1)\), let \(e_m\) erase the first occurrence of \(m\),
	if present, in a word on \([m,2n]\).
	If \(S\) is King with \(2\in S_1\), write \(S^\flat\) for \(S\)
	with the leftmost \(2\) changed to \(1\).
	\par\nobreak
	\begin{figure}[H]
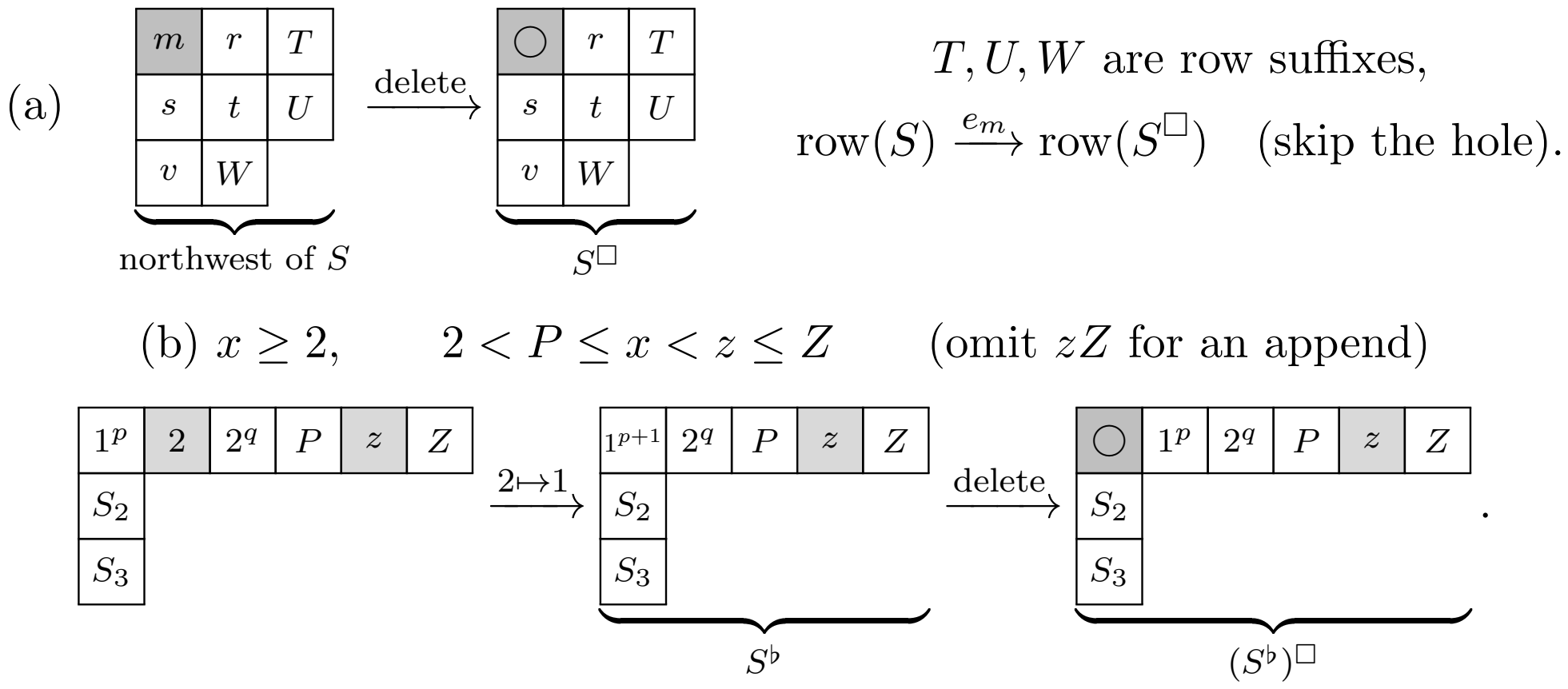

		\centering
		\[
		\begin{gathered}
			\text{(a)}\quad
			\underbrace{\RunTableau{*(pathshade)m&r&T\\s&t&U\\v&W}}_
			{\text{northwest of }S}
			\xrightarrow{\text{delete}}
			\underbrace{\RunTableau{*(pathshade)\hole&r&T\\s&t&U\\v&W}}_{S^\square}
			\qquad
			\begin{gathered}
				T,U,W\text{ are row suffixes},\\
				\rw(S)\xrightarrow{e_m}\rw(S^\square)\quad(\text{skip the hole}).
			\end{gathered}
			\\[6pt]
			\text{(b) } x\ge2,\qquad 2<P\le x<z\le Z
			\qquad(\text{omit }zZ\text{ for an append})\\[3pt]
			\RunTableau{1^p&*(entryshade)2&2^q&P&*(entryshade)z&Z\\S_2\\S_3}
			\xrightarrow{2\mapsto1}
			\underbrace{\RunTableau{\FitTableauCell{1^{p+1}}&2^q&P&*(entryshade)z&Z\\S_2\\S_3}}_{S^\flat}
			\xrightarrow{\text{delete}}
			\underbrace{\RunTableau{*(pathshade)\hole&1^p&2^q&P&*(entryshade)z&Z\\S_2\\S_3}}_{(S^\flat)^\square}.
		\end{gathered}
		\]
		\caption{Northwest deletion and first-row cancellation, omitting absent cells.}
		\label{fig:threshold-northwest}
		\VisualPanelLabel{fig:threshold-northwest}{a}{fig:threshold-puncture}
		\VisualPanelLabel{fig:threshold-northwest}{b}{fig:threshold-first-cut}
	\end{figure}
	
	All \(m\)'s lie in row one (Figure~\ref{fig:threshold-puncture}).
	Knuth moves involving the erased \(m\) give
	\[
	e_m(mzy)=e_m(zmy)=zy\quad(m\le y<z),\qquad
	e_m(ymz)=e_m(yzm)=yz\quad(m<y\le z).
	\]
	Thus \(e_m\) preserves Knuth equivalence. By rectification
	\cite[Propositions~3.2.4 and~3.4.10]{W26}, for \(x\in[m,2n]\),
	\begin{equation}\label{eq:northwest-deletion-commutes}
		D(S\leftarrow x)=\PA(e_m(\rw(S)x))
		=\PA(e_m(\rw(S))x)=D(S)\leftarrow x .
	\end{equation}
	For a King tableau \(S\) with \(2\in S_1\), the change from \(S\) to \(S^\flat\)
	lies strictly to the left of the insertion cut for every \(x\in[2,2n]\)
	(Figure~\ref{fig:threshold-first-cut}).
	If \(x\) inserts ordinarily into both \(S\) and \(S\cdot1\),
	Figure~\ref{fig:cancel-local-cancellation} and
	\eqref{eq:northwest-deletion-commutes} give
	\begin{equation}\label{eq:threshold-first-swap}
		S\cdot x1=D(S^\flat\leftarrow x)
		=D(S^\flat)\leftarrow x=S\cdot1x .
	\end{equation}
	
	\emph{Separated cuts.}
	Assume \(j\ge n+2\). Inserting \(j\) into any King tableau \(S\)
	is ordinary and leaves each prefix \(L_s=S_{s,\le n+s}\) unchanged
	(Figure~\ref{fig:threshold-prefixes}).
	Suppose that inserting \(i\) into \(S\) or \(S\cdot j\) causes
	a cancellation in row \(t\). In Figure~\ref{fig:threshold-separated-cuts},
	the pairs \((x_s,u_s)\) and \((y_s,v_s)\) record the incoming letter
	and its target in row \(s\) for this insertion of \(i\) and for the
	insertion of \(j\) into \(S\), respectively.
	\par\nobreak
	\begin{figure}[H]
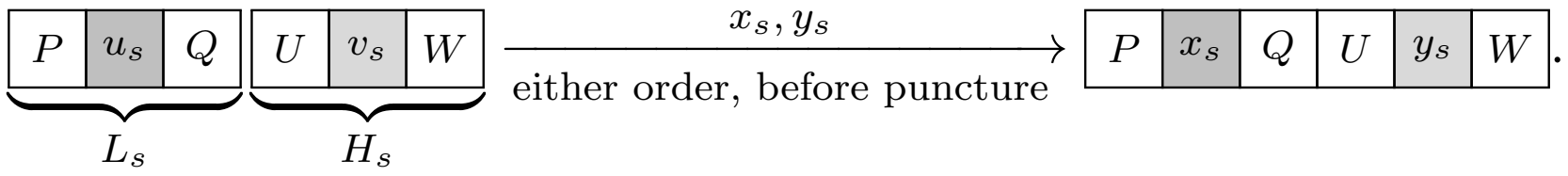

		\centering
		\[
		\begin{gathered}
			\text{(a) } S_s=L_sH_s,\qquad
			y_s\ge j+s-1>n+s\ge2s\quad(\text{when row }s\text{ is reached})\\[3pt]
			\underbrace{\RunTableau{
					*(pathshade)X & *(pathshade)Y & *(entryshade)H_s\\
					*(pathshade)X' & *(entryshade)\FitTableauCell{H_{s+1}}
			}}_{\text{rows }s,s+1\ (s<n)}
			\qquad
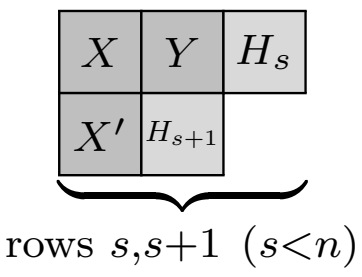
			\begin{gathered}
				L_s=XY,\quad L_{s+1}=X',\quad |X|=|X'|,\\
				S(s+1,c)\le n+s+1\ \Longrightarrow\ S(s,c)\le n+s,\\
				(S\cdot j)_{s,\le n+s}=L_s\quad(1\le s\le n).
			\end{gathered}
			\\[7pt]
			\text{(b) } x_1=i,\quad u_s=x_{s+1}\ (s<t),\quad
			(x_t,u_t)=(2t-1,2t),\quad y_1=j,\\
			x_s<u_s\le t+s\le n+s<j+s-1\le y_s<v_s
			\quad(\text{common rows }s\le t)\\[3pt]
			\underbrace{\RunTableau{P&*(pathshade)u_s&Q}}_{L_s}
			\underbrace{\RunTableau{U&*(entryshade)v_s&W}}_{H_s}
			\xrightarrow[\text{either order, before puncture}]{x_s,\,y_s}
			\RunTableau{P&*(pathshade)x_s&Q&U&*(entryshade)y_s&W}.
		\end{gathered}
		\]
		\caption{Separated cuts, with \(v_s=+\infty\) and its cell omitted for an append.}
		\label{fig:threshold-separated-cuts}
		\VisualPanelLabel{fig:threshold-separated-cuts}{a}{fig:threshold-prefixes}
		\VisualPanelLabel{fig:threshold-separated-cuts}{b}{fig:threshold-row-cuts}
	\end{figure}
	
	Since \(u_1<\cdots<u_t=2t\), we have \(u_s\le t+s\), so every
	target \(u_s\) lies in \(L_s\). Both insertions of \(i\) therefore
	cancel in row \(t\), and the cuts commute up to the creation of the hole
	(Figure~\ref{fig:threshold-row-cuts}).
	
	If the insertion of \(j\) stops before row \(t\), its path misses the slide.
	Otherwise, form \(V\) from the tail \(S_{>t-1}\) by changing the
	leftmost \(2t\) in its first row to \(2t-1\)
	(Figure~\ref{fig:threshold-commutation}).
	\par\nobreak
	\begin{figure}[H]
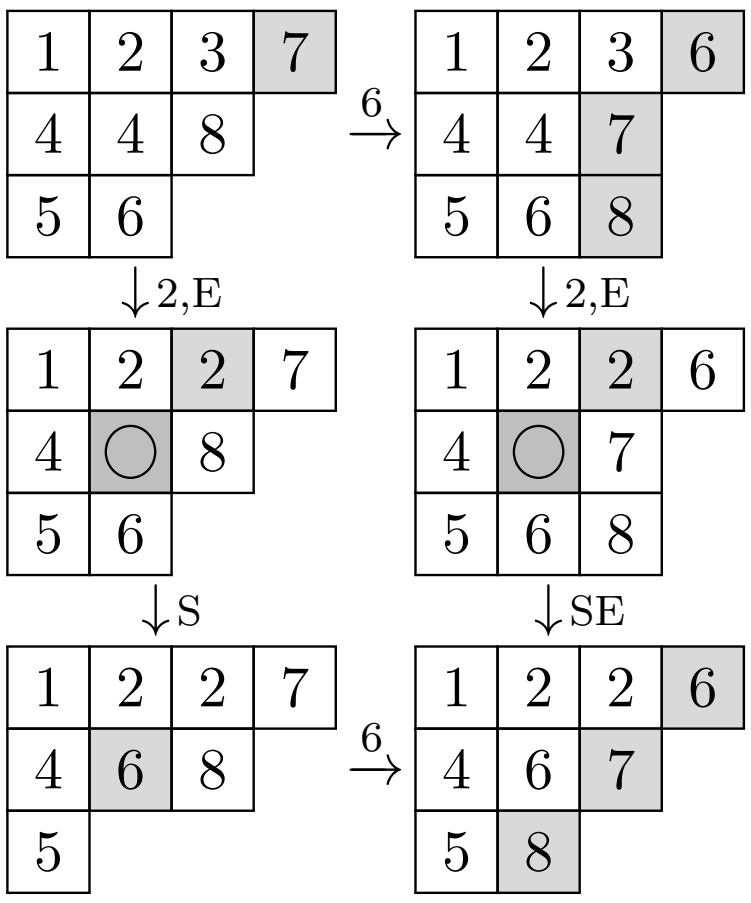

		\centering
		\[
		\begin{gathered}
			\text{(a) First rows of the tail}\qquad a=2t-1,\quad d=2t,\quad y=y_t>d,\quad P>d\\[3pt]
			\underbrace{\RunTableau{a^p&*(entryshade)d&d^q&P\\
					\FitTableauCell{S_{t+1}}\\\FitTableauCell{S_{t+2}}}}_{S_{>t-1}}
			\xrightarrow{d\mapsto a}
			\underbrace{\RunTableau{\FitTableauCell{a^{p+1}}&d^q&P\\
					\FitTableauCell{S_{t+1}}\\\FitTableauCell{S_{t+2}}}}_{V}
			\xrightarrow{\text{delete}}
			\underbrace{\RunTableau{*(pathshade)\hole&a^p&d^q&P\\
					\FitTableauCell{S_{t+1}}\\\FitTableauCell{S_{t+2}}}}_{V^\square}
			\qquad
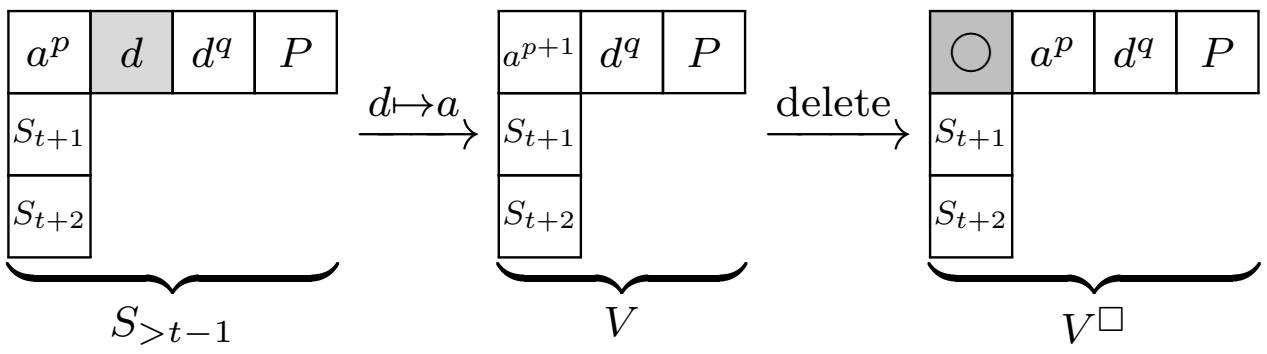
			\begin{array}{@{}c@{\quad}c@{\quad}c@{}}
				V &\xrightarrow{y}& V\leftarrow y\\
				\big\downarrow\!D && \big\downarrow\!D\\
				D(V)&\xrightarrow{y}&D(V)\leftarrow y
			\end{array}
			\\[7pt]
			\text{(b) }(n,i,j,t)=(4,2,6,2)\\[3pt]
			\begin{array}{@{}c@{\,}c@{\,}c@{}}
				\begin{ytableau}1&2&3&*(entryshade)7\\4&4&8\\5&6\end{ytableau}
				& \xrightarrow{6} &
				\begin{ytableau}1&2&3&*(entryshade)6\\4&4&*(entryshade)7\\5&6&*(entryshade)8\end{ytableau}\\
				\downarrow\!{\scriptstyle 2,\mathrm E} && \downarrow\!{\scriptstyle 2,\mathrm E}\\
				\begin{ytableau}1&2&*(entryshade)2&7\\4&*(pathshade)\hole&8\\5&6\end{ytableau}
				& &
				\begin{ytableau}1&2&*(entryshade)2&6\\4&*(pathshade)\hole&7\\5&6&8\end{ytableau}\\
				\downarrow\!{\scriptstyle \mathrm S} && \downarrow\!{\scriptstyle \mathrm S\mathrm E}\\
				\begin{ytableau}1&2&2&7\\4&*(entryshade)6&8\\5\end{ytableau}
				& \xrightarrow{6} &
				\begin{ytableau}1&2&2&*(entryshade)6\\4&6&*(entryshade)7\\5&*(entryshade)8\end{ytableau}
			\end{array}
		\end{gathered}
		\]
		\caption{Deletion in the tail and the two insertion orders in rank four.}
		\label{fig:threshold-commutation}
		\VisualPanelLabel{fig:threshold-commutation}{a}{fig:threshold-commutation-general}
		\VisualPanelLabel{fig:threshold-commutation}{b}{fig:threshold-commutation-example}
	\end{figure}
	
	If the \(j\)-path reaches row \(t\), the separated cuts give the same
	first \(t-1\) rows and the same incoming \(y_t\) in both orders.
	Since \(y_t>2t\), changing the first \(2t\) to \(2t-1\) does not affect
	its cut. Applying \eqref{eq:northwest-deletion-commutes} to \(V\)
	as in Figure~\ref{fig:threshold-commutation-general} gives
\[
(S\cdot ij)_{>t-1}
=D(V)\leftarrow y_t
=D(V\leftarrow y_t)
=(S\cdot ji)_{>t-1}.
\]
	Figure~\ref{fig:threshold-commutation-example} illustrates the case \(t=2\).
	If neither insertion of \(i\) cancels, both add a cell.
	Writing \(\delta(S)=|S\cdot i|-|S|\in\{-1,1\}\), we conclude that
	for every King tableau \(S\),
	\begin{equation}\label{eq:threshold-cancel-swap}
		\delta(S\cdot j)=\delta(S),\qquad
		\delta(S)=-1\ \Longrightarrow\ S\cdot ij=S\cdot ji .
	\end{equation}
	
	\emph{The two orders.}
	For any King tableau \(T\), put \(R=T\cdot2\).
	By \eqref{eq:knuth-action} and comparison of sizes,
	\[
	\left.
	\begin{gathered}
		R\cdot1i=R\cdot i1\quad(21i\equiv_{\mathrm K}2i1)\\
		2\in R_1,\quad 2\in(R\cdot i)_1
	\end{gathered}
	\right\}
	\Longrightarrow\quad\delta(R)=\delta(R\cdot1).
	\]
	By \eqref{eq:threshold-first-swap} and \eqref{eq:threshold-cancel-swap},
	\[
	\begin{gathered}
		\delta(R\cdot j)=\delta(R)=\delta(R\cdot1)
		=\delta(R\cdot1j)=\delta(R\cdot j1),\\[3pt]
		\begin{aligned}
			\delta(R)=1\quad &R\cdot1ji=R\cdot j1i=R\cdot ji1,\\
			\delta(R)=-1\quad &R\cdot1ji=R\cdot1ij=R\cdot i1j
			=R\cdot ij1=R\cdot ji1 .
		\end{aligned}
	\end{gathered}
	\]
Since \(T\) was arbitrary, this proves
\(21ji\sim_n2ji1\) for \(j\ge n+2\).
	
	\emph{Sharpness.}
	Figure~\ref{fig:threshold-witnesses} traces the ordinary insertions
	of \(21ji\) and \(2ji1\).
	\par\nobreak
	\begin{figure}[H]
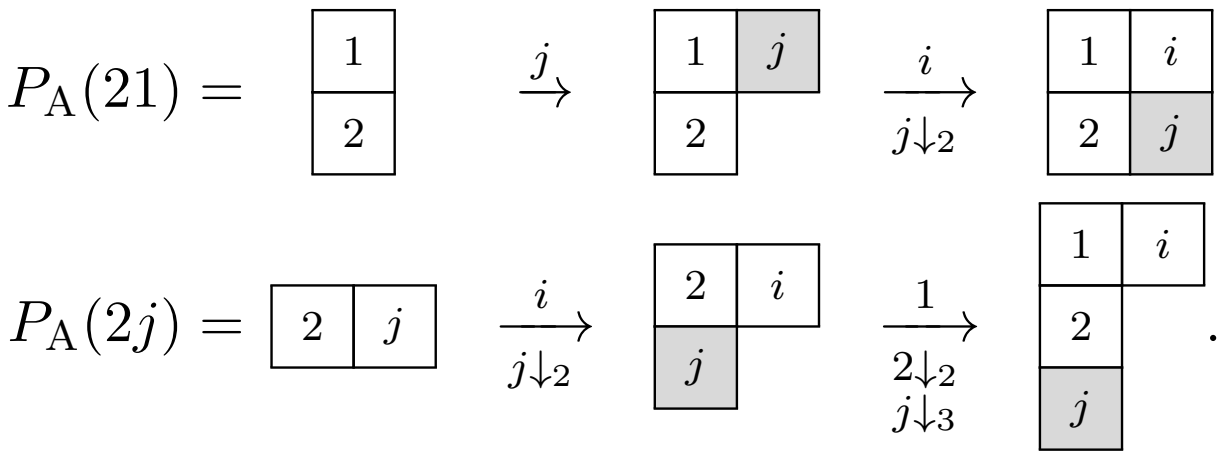

		\centering
		\[
		\begin{array}{@{}r@{\,}c@{\quad}c@{\quad}c@{\quad}c@{\quad}c@{}}
			\PA(21)={}&\RunTableau{1\\2}
			&\xrightarrow{j}&\RunTableau{1&*(entryshade)j\\2}
			&\xrightarrow[j\downarrow_2]{i}&\RunTableau{1&i\\2&*(entryshade)j}\\
			\noalign{\vskip 5pt}
			\PA(2j)={}&\RunTableau{2&j}
			&\xrightarrow[j\downarrow_2]{i}&\RunTableau{2&i\\*(entryshade)j}
			&\xrightarrow[\substack{2\downarrow_2\\ j\downarrow_3}]{1}&\RunTableau{1&i\\2\\*(entryshade)j}.
		\end{array}
		\]
		\caption{Ordinary insertions of \(21ji\) and \(2ji1\).}
		\label{fig:threshold-witnesses}
	\end{figure}
Both tableaux are determinant-free, with \(j\) in rows
\(2\) and \(3\), respectively.
For \(j\le n+1\), Corollary~\ref{cor:frozen} gives
\(21ji\not\sim_n2ji1\).
This proves the second equivalence.

Taking \(i=2\) and \(j=n+2\) gives equal actions with
distinct reduced truncations through \(n+2\).
Thus the cutoff \(n+1\) in Corollary~\ref{cor:frozen} is sharp.
\end{proof}

\subsection{Stabilization on a bounded alphabet}

Fix \(H\in\Z_{>0}\). Identify \([H]\) across all ranks
\(n\ge\lceil H/2\rceil\) by numerical indices and set
\[
n_{\mathrm{stab}}(H)
=\max\{H-1,\lfloor H/2\rfloor+1\}.
\]

\begin{corollary}[Sharp stabilization]\label{cor:bounded-alphabet-stability}
	Let \(n\ge\lceil H/2\rceil\). The equivalence
	\[
	u\sim_n v\quad\Longleftrightarrow\quad\PA(u)=\PA(v)
	\]
	holds for all \(u,v\in[H]^*\) if and only if
	\(n\ge n_{\mathrm{stab}}(H)\).
\end{corollary}

\begin{proof}
By \eqref{eq:knuth-action}, \(\PA(u)=\PA(v)\) implies
\(u\sim_n v\).
For \(n\ge n_{\mathrm{stab}}(H)\), we have
\(H\le n+1\) and \(H<2n\). Thus
\[
(\PA(w)^{\rm red})_{\le n+1}=\PA(w)
\qquad(w\in[H]^*),
\]
so Corollary~\ref{cor:frozen} gives the converse.
	
	For \(n<n_{\mathrm{stab}}(H)\), the pairs
	\[
	(u,v)=
	\begin{cases}
		(21,\varepsilon), &(n,H)=(1,2),\\
		(21H2,2H21), &n+2\le H\le2n
	\end{cases}
	\]
	satisfy \(u\sim_n v\) and \(\PA(u)\ne\PA(v)\) by
	\eqref{eq:full-column-neutrality} and
	Proposition~\ref{prop:sharp}, respectively.
	This proves sharpness.
\end{proof}

\section{Finite presentability and relator length}
\label{sec:finite-presentation}

A relator \(u=v\) has length \(\max\{|u|,|v|\}\) and is
\emph{sound} if \(u\sim_n v\).
A \emph{derivation} is a finite sequence of replacements
\(xuy\leftrightarrow xvy\), each using a relator \(u=v\)
with arbitrary \(x,y\in[2n]^*\).
The \emph{free full-column moves}
\(xD_{2n}y\leftrightarrow xy\) for \(x,y\in[2n]^*\)
are sound by \eqref{eq:full-column-neutrality}
and exempt from relator-length bounds.

\subsection{Finite presentations in ranks one and two}

For a normalized ordinary tableau \(Q\) on \([4]\), write
\[
Q=(1^a2^b3^c4^d;\,2^e3^f4^g;\,3^h4^i),
\]
where \(h=q_{3,3}(Q)\) and the alphabet size in \eqref{eq:ordinary-arrays} is \(4\).
Set \(w=\rw(Q)\), \(J=g+i\), and
\begin{equation}\label{eq:rank-two-clipping}
	\tau=f+\min\{e-h,(J-c-\max\{b,f\})_+\}.
\end{equation}

\begin{lemma}\label{lem:rank-two-necessary}
	The rank-two Berele action of \(w\) determines
	\(\bigl(a,b,c,d,e,f,h,J,\min\{i,\tau\}\bigr)\).
\end{lemma}

\begin{proof}
	By Theorem~\ref{thm:content}(1) and Corollary~\ref{cor:frozen},
	the action determines \(\ct(Q)\) and \(Q_{\le3}\).
	With \(M=2|Q|+1\), we recover \(d=\Delta^{G_1}_{1,4}(w)\)
	from \eqref{eq:reservoir-first-row} and then \(J=\ct_4(Q)-d\).
	
	Put \(r=\min(b,f)\), \(p=f-r\), and \(C=c+b-r\).
	By \eqref{eq:ordinary-arrays}, \(h\le e\le a-p\) and \(h+i\le e+f\).
	The action therefore determines the probe \(S=(1^M2^{a-e-p})\).
	To follow the insertion into \(S\) in Figure~\ref{fig:rank-two-probes},
	factor \(Q_1\) as
	\[
	Q_1=1^{a-p}\,
	\underbrace{1^p2^r}_{f\text{ letters}}\,
	\underbrace{2^{b-r}3^c}_{C\text{ letters}}\,4^d .
	\]
	\par\nobreak
	\begin{figure}[H]
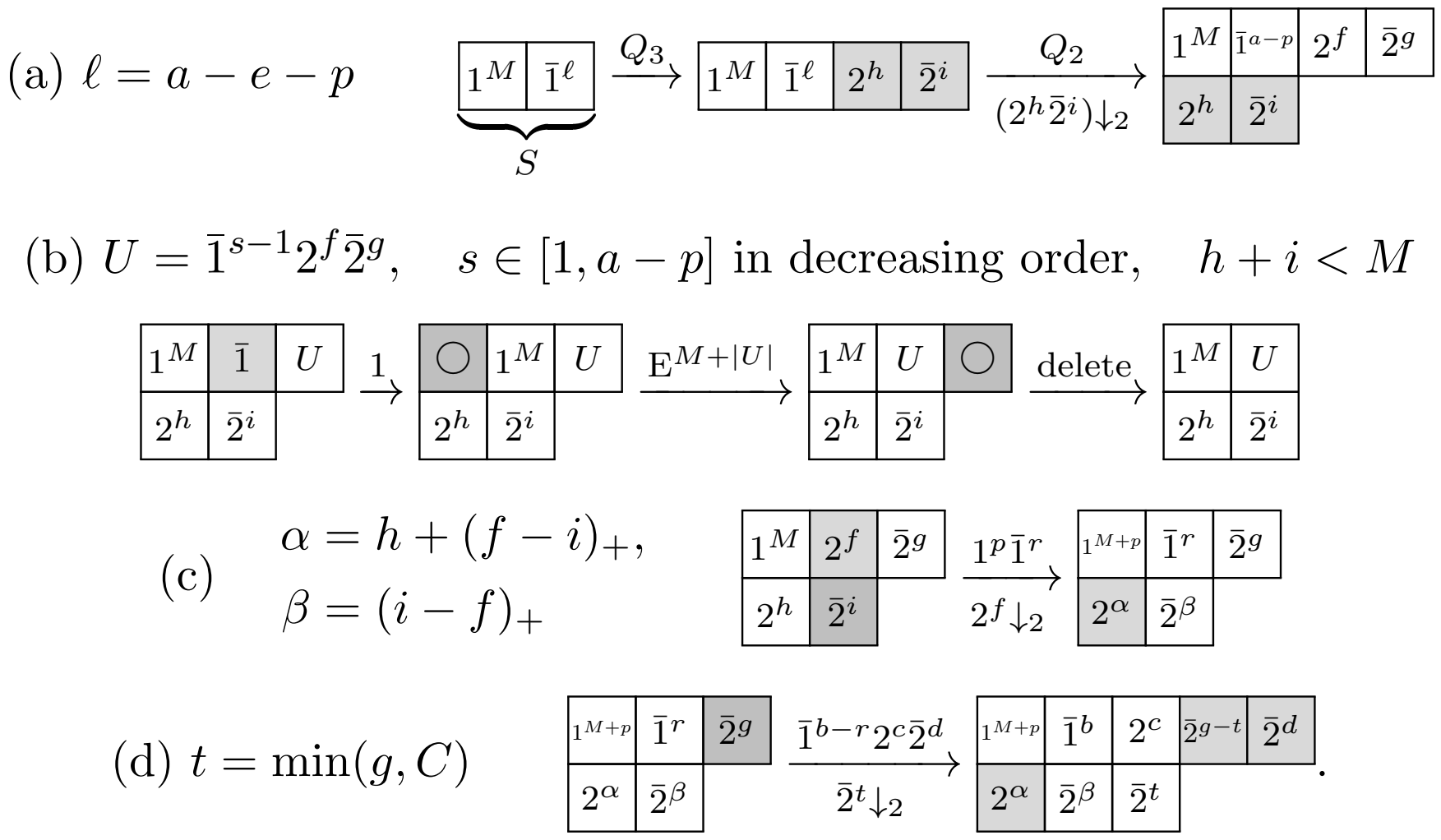

		\centering
		\[
		\begin{gathered}
			\text{(a) }\ell=a-e-p\qquad
			\underbrace{\RunTableau{1^M&\bar1^\ell}}_{S}
			\xrightarrow{Q_3}
			\RunTableau{1^M&\bar1^\ell&*(entryshade)2^h&*(entryshade)\bar2^i}
			\xrightarrow[(2^h\bar2^i)\downarrow_2]{Q_2}
			\RunTableau{1^M&\FitTableauCell{\bar1^{a-p}}&2^f&\bar2^g\\
				*(entryshade)2^h&*(entryshade)\bar2^i}
			\\[7pt]
			\text{(b) } U=\bar1^{s-1}2^f\bar2^g,\quad
			s\in[1,a-p]\ \text{in decreasing order},\quad h+i<M\\[3pt]
			\RunTableau{1^M&*(entryshade)\bar1&U\\2^h&\bar2^i}
			\xrightarrow{1}
			\RunTableau{*(pathshade)\hole&1^M&U\\2^h&\bar2^i}
			\xrightarrow{\mathrm E^{M+|U|}}
			\RunTableau{1^M&U&*(pathshade)\hole\\2^h&\bar2^i}
			\xrightarrow{\text{delete}}
			\RunTableau{1^M&U\\2^h&\bar2^i}
			\\[7pt]
			\text{(c) }\quad
			\begin{aligned}
				\alpha&=h+(f-i)_+,\\
				\beta&=(i-f)_+
			\end{aligned}
			\qquad
			\RunTableau{1^M&*(entryshade)2^f&\bar2^g\\2^h&*(pathshade)\bar2^i}
			\xrightarrow[2^f\downarrow_2]{1^p\bar1^r}
			\RunTableau{\FitTableauCell{1^{M+p}}&\bar1^r&\bar2^g\\
				*(entryshade)2^\alpha&\bar2^\beta}
			\\[7pt]
			\text{(d) } t=\min(g,C)\qquad
			\RunTableau{\FitTableauCell{1^{M+p}}&\bar1^r&*(pathshade)\bar2^g\\
				2^\alpha&\bar2^\beta}
			\xrightarrow[\bar2^t\downarrow_2]{\bar1^{b-r}2^c\bar2^d}
			\RunTableau{\FitTableauCell{1^{M+p}}&\bar1^b&2^c&
				*(entryshade)\FitTableauCell{\bar2^{g-t}}&*(entryshade)\bar2^d\\
				*(entryshade)2^\alpha&\bar2^\beta&\bar2^t}.
		\end{gathered}
		\]
		\caption{A rank-two probe in King letters. The final tableau in (d)
		highlights the \(\bar2\)'s in row one and the \(2\)'s in row two.}
		\label{fig:rank-two-probes}
		\VisualPanelLabel{fig:rank-two-probes}{a}{fig:rank-two-probes-preparation}
		\VisualPanelLabel{fig:rank-two-probes}{b}{fig:rank-two-probes-prefix-lower}
		\VisualPanelLabel{fig:rank-two-probes}{c}{fig:rank-two-probes-suffix-lower}
		\VisualPanelLabel{fig:rank-two-probes}{d}{fig:rank-two-probes-second-suffix}
	\end{figure}
	The row bumping rule in Figure~\ref{fig:complete-row-bumping}
	shows that \(Q_2\) bumps all of \(Q_3\) in order
	(Figure~\ref{fig:rank-two-probes-preparation}).
	Since \(h+i<M\), each of the \(a-p\) holes exits along row one,
	restoring \(1^M\) and leaving row two unchanged
	(Figures~\ref{fig:rank-two-probes-prefix-lower}
	and~\ref{fig:reservoir-horizontal-slide}).
	As we insert the remaining letters, the first row emits \(3^f4^t\)
	(Figures~\ref{fig:rank-two-probes-suffix-lower}
	and~\ref{fig:rank-two-probes-second-suffix}).
	Of these letters, the first \(\min(f,i)\) cancel in row two,
	and the rest append.
	
	By \eqref{eq:rank-two-clipping},
	\(\tau=\min\{e+f-h,\max\{f,J-C\}\}\).
	Since \(i\le e+f-h\),
	\[
	\begin{aligned}
		\min(i,\tau)
		=\max\{\min(i,f),\min(i,J-C)\}
		=\max\Bigl\{h+f-\underbrace{\Delta^S_{2,3}(w)}_{h+(f-i)_+},\,
		J-C+d-\underbrace{\Delta^S_{1,4}(w)}_{d+(g-C)_+}\Bigr\}.
	\end{aligned}
	\]
	This proves the lemma.
\end{proof}

\begin{samepage}
	\begin{theorem}\label{thm:rank-two-finite}
		The Berele action monoids have the following defining relations.
		\begin{enumerate}
			\item In rank one, \(21=\varepsilon\).
			\item In rank two, the ordinary Knuth relations on \([4]\) together with
			\[
			4321=\varepsilon,\qquad 4212=2412,\qquad 4213=2413.
			\]
		\end{enumerate}
	\end{theorem}
\end{samepage}

\begin{proof}
	In rank one, \(21\sim_1\varepsilon\) by \eqref{eq:full-column-neutrality}.
	Repeated deletion of \(21\) leaves a word \(1^p2^q\).
	Inserting it into \(\varnothing\) gives the row \(1^p2^q\).
	Thus words with equal actions reduce to the same word, proving (1).
	
	In rank two, let \(\equiv_{2}\) be the congruence generated by the
	relations in (2). By \eqref{eq:knuth-action}, \eqref{eq:full-column-neutrality}
	and Proposition~\ref{prop:sharp} with \(j=4\), we have
	\({\equiv_{2}}\subseteq{\sim_2}\).
	For any \(z\in[4]^*\), put \(P=\PA(z)\). Reading by columns gives
	\[
	z\equiv_{\mathrm K}\cw(P)
	=(4321)^{q_{4,4}(P)}\cw(P^{\rm red})
	\equiv_{2}\rw(P^{\rm red}).
	\]
	
	By Lemma~\ref{lem:rank-two-necessary}, two reduced row words with
	equal actions agree in \(a,b,c,d,e,f,h,J\) and \(\min\{i,\tau\}\).
	For fixed \(a,b,c,d,e,f,h,J\), the inequalities in
	\eqref{eq:ordinary-arrays} allow precisely the integers \(i\) in the interval
	\[
	\max\{0,J+e+f-a-b-c\}\le i\le\min\{J,e+f-h\}.
	\]
	Each fiber of \(i\mapsto\min\{i,\tau\}\) is an interval.
	It suffices to connect adjacent indices \(i,i-1\) in the same fiber.
	Put \(g=J-i\), \(r=\min\{b,f\}\) and \(p=f-r\).
	By \eqref{eq:rank-two-clipping} and \(i\le e+f-h\),
	\begin{equation}\label{eq:rank-two-peeling}
		\min\{i,\tau\}=\min\{i-1,\tau\}
		\quad\Longleftrightarrow\quad i>\tau\quad\Longleftrightarrow\quad
		i>f\ \text{ and }\ g+1\le b-r+c .
	\end{equation}
	
	For such a pair, let \(Q^{(\epsilon)}\) be the tableau with
	\((g,i)\) replaced by \((g+\epsilon,i-\epsilon)\), \(\epsilon=0,1\).
	Write \(2^{b-r}3^c=xV\) with first letter
	\(x\in\{2,3\}\). By \eqref{eq:rank-two-peeling}
	and \eqref{eq:ordinary-arrays},
	\[
	|V|\ge g,\qquad (p>0\ \Longrightarrow\ x=3),\qquad
	a-p\ge e\ge h+i-f\ge1.
	\]
	Thus \(A=(U;Y;Z)=(1^{a-p-1};2^{e-1};3^h4^{i-f-1})\)
	is an ordinary tableau.
	Table~\ref{tab:rank-two-base-relations} traces ordinary insertion
	of \(\omega_0=421x\) and \(\omega_1=241x\) into \(A\).
	\par\nobreak
	\begin{table}[H]
		\centering
		\[
		\begin{array}{|c|c|c|c|}
			\hline
			\omega_\epsilon & \text{after the first two letters}
			& \text{after }1 & \text{after }x\\ \hline
			\rule[-23pt]{0pt}{51pt}421x
			&\RunTableau{U&2\\Y&*(entryshade)4\\Z}
			&\RunTableau{U&1\\Y&2\\Z&*(entryshade)4}
			&\RunTableau{U&1&x\\Y&2\\Z&*(entryshade)4}\\ \hline
			\rule[-23pt]{0pt}{51pt}241x
			&\RunTableau{U&2&*(entryshade)4\\Y\\Z}
			&\RunTableau{U&1&*(entryshade)4\\Y&2\\Z}
			&\RunTableau{U&1&x\\Y&2&*(entryshade)4\\Z}\\ \hline
		\end{array}
		\]
		\caption{The two four-letter words place the shaded \(4\) in different rows.}
		\label{tab:rank-two-base-relations}
	\end{table}
	
	We now insert the same suffix into both tableaux
	(Figure~\ref{fig:rank-two-base-restoration}).
	Since \(p=0\) or \(x=3\), the \(f\) letters of \(1^p2^r\)
	bump \(3^f\), which in turn bumps \(4^f\) from row two.
	As \(x\le V<4\) and \(|V|\ge g\), \(V\) bumps all \(g\) first-row \(4\)'s.
	\par\nobreak
	\begin{figure}[H]
		\centering
		\[
		\begin{gathered}
			\underbrace{\RunTableau{U&1&x\\Y&2&4^\epsilon\\
					Z&\FitTableauCell{4^{1-\epsilon}}}}_{\PA(\rw(A)\omega_\epsilon)}
			\xrightarrow[4^f\downarrow_2]{4^{f+g}3^f}
			\RunTableau{
				U&1&x&3^f&4^g\\
				2^e&*(entryshade)4^f&4^\epsilon\\
				Z&\FitTableauCell{4^{1-\epsilon}}}
			\xrightarrow[3^f\downarrow_2,\,4^f\downarrow_3]{1^p2^r}
			\RunTableau{1^a&2^r&x&*(pathshade)4^g\\
				2^e&3^f&4^\epsilon\\
				Z&\FitTableauCell{4^{1-\epsilon}}&*(entryshade)4^f}
			\xrightarrow[4^g\downarrow_2]{V4^d}
			\underbrace{\RunTableau{1^a&2^b&3^c&4^d\\
					2^e&3^f&4^\epsilon&*(pathshade)4^g\\
					3^h&\FitTableauCell{4^{i-\epsilon}}}}_{Q^{(\epsilon)}}.
		\end{gathered}
		\]
		\caption{A common suffix produces the adjacent ordinary tableaux.}
		\label{fig:rank-two-base-restoration}
	\end{figure}
	
	By Knuth's theorem,
	\begin{equation}\label{eq:rank-two-context}
		\rw(Q^{(\epsilon)})\equiv_{\mathrm K}
		\rw(A)\,\omega_\epsilon\,4^{f+g}3^f1^p2^rV4^d
		\qquad(\epsilon=0,1).
	\end{equation}
	Since \(\omega_0\equiv_{2} \omega_1\), \eqref{eq:rank-two-context} gives
	\(\rw(Q^{(0)})\equiv_{2}\rw(Q^{(1)})\). Chaining adjacent pairs
	proves \({\sim_2}\subseteq{\equiv_{2}}\), completing (2).
\end{proof}

\begin{samepage}
	\paragraph{An adjacent pair.}
	Take
	\[
	(a,b,c,d,e,f,g,h,i)=(6,1,3,1,4,2,1,1,4).
	\]
	Then \(r=p=1\), \(xV=333\) and \(A=(1^4;2^3;34)\).
	Figure~\ref{fig:rank-two-adjacent-example} specializes
	\eqref{eq:rank-two-context} to \(\omega_0=4213\) and \(\omega_1=2413\).
	\par\nobreak
	\begin{figure}[H]
		\centering
		\[
		\begin{gathered}
			\epsilon\in\{0,1\},\qquad
			\RunTableau{1^4\\2^3\\3&4}
			\xrightarrow{\omega_\epsilon}
			\RunTableau{1^5&3\\2^4&*(entryshade)4^\epsilon\\
				3&*(entryshade)\FitTableauCell{4^{2-\epsilon}}}
			\xrightarrow[44\downarrow_2]{44433}
			\RunTableau{1^5&3^3&4\\2^4&\FitTableauCell{4^{2+\epsilon}}\\
				3&\FitTableauCell{4^{2-\epsilon}}}
			\xrightarrow[33\downarrow_2,\,44\downarrow_3]{12}
			\RunTableau{1^6&2&3&4\\2^4&3^2&4^\epsilon\\
				3&\FitTableauCell{4^{4-\epsilon}}}
			\xrightarrow[4\downarrow_2]{334}
			\underbrace{\RunTableau{1^6&2&3^3&4\\
					2^4&3^2&*(entryshade)\FitTableauCell{4^{1+\epsilon}}\\
					3&*(entryshade)\FitTableauCell{4^{4-\epsilon}}}}_{Q^{(\epsilon)}}.
		\end{gathered}
		\]
		\caption{The two ordinary insertions with common suffix \(44433\,12\,334\).}
		\label{fig:rank-two-adjacent-example}
	\end{figure}
	Thus \(\rw(Q^{(\epsilon)})\equiv_{\mathrm K}
	342221111\,\omega_\epsilon\,44433\,12\,334\), so
	\(\rw(Q^{(0)})\sim_2\rw(Q^{(1)})\).
\end{samepage}

\subsection{The rank-three obstruction}

\paragraph{Reduction and the two representatives.}
For a King tableau \(T\) of any rank \(n\) and \(N\in\N\),
let \(T^{+N}\) be obtained by increasing \(q_{1,2}(T)\) by \(N\).
For \(w\in[2n]^*\), set \(w^\circ=w|_{[2,2n]}\).

This padding preserves column strictness and commutes with insertion of letters \(>1\).
Inserting \(1\) into \(T^{+1}\) leaves the punctured row
\(\hole\,T_1\). Since \(T(1,c)<T(2,c)\) for \(c\le|T_2|\),
the hole exits row one, restoring \(T\)
(Figures~\ref{fig:cancel-local-cancellation}
and~\ref{fig:cancel-local-slides}). Hence
\begin{equation}\label{eq:padding-erasure}
	T^{+N}\xleftarrow{\mathrm B}w
	=\bigl(T\xleftarrow{\mathrm B}w^\circ\bigr)^{+(N-\ct_1(w))}
	\qquad(N\ge\ct_1(w)).
\end{equation}

In rank three, identify King tableaux if their row counts agree
except possibly at \((1,2)\). Denote the quotient by \(\mathcal X\).
By \eqref{eq:padding-erasure}, \([2,6]^*\) acts on \(\mathcal X\).
Set \(D_5=D_6^\circ=65432\).

\begin{lemma}\label{lem:contract}
	If \(u,v\in[6]^*\) satisfy \(u\sim_3 v\), then the words
	\(u^\circ\) and \(v^\circ\) induce the same action on \(\mathcal X\).
	Every rank-three King tableau \(T\) satisfies $T\xleftarrow{\mathrm B}D_5=T^{+1}$.
\end{lemma}

\begin{proof}
	Take \(N=\max\{\ct_1(u),\ct_1(v)\}\).
	By \eqref{eq:padding-erasure}, equal outputs on every \(T^{+N}\)
	imply that \(u^\circ\) and \(v^\circ\) act identically on \(\mathcal X\).
	By \eqref{eq:padding-erasure} with \(N=1\) and
	\eqref{eq:full-column-neutrality}, we have $T\xleftarrow{\mathrm B}D_5
	=T^{+1}\xleftarrow{\mathrm B}D_6
	=T^{+1}$.
\end{proof}

In word expressions on \([2,6]\), an ordinary tableau always denotes
its row word, even for a single column. Normalization on this alphabet
deletes all columns of height five. This preserves the action on
\(\mathcal X\) by \eqref{eq:knuth-action} and Lemma~\ref{lem:contract}.
The argument for \eqref{eq:full-column-centrality} gives
\(aD_5\equiv_{\mathrm K}D_5a\) for \(a\in[2,6]\).
For rank-two actions, replace each lower tableau \(V\)
on \([3,6]\) by \(V-2\).

\begin{lemma}\label{lem:contracted-invariants}
	Normalized ordinary tableaux \(P,Q\) on \([2,6]\) acting
	identically on \(\mathcal X\) satisfy
	\[
	\ct(P)=\ct(Q),\qquad
	q_{i,a}(P)=q_{i,a}(Q)
	\quad\bigl((i,a)\notin\{(3,6),(4,6)\}\bigr).
	\]
	For every weakly increasing word \(C\in[2,6]^*\), we have
	\[
	\PA(CP)_1=\PA(CQ)_1,\qquad
	\rw(\PA(CP)_{>1}-2)\sim_2\rw(\PA(CQ)_{>1}-2).
	\]
\end{lemma}

\begin{proof}
	For \(V\in\{P,Q\}\), let \(E_V\in[3,6]^*\) be the first-row
	emission when we insert \(\rw(V)\) into the row \(C\).
	For any rank-two King tableau \(T\), put \(m=|T_1|\).
	Since all inputs are \(\ge2\), prefixing \(C\) with \(2^m\) shifts
	each first-row cut by \(m\) without changing the emission
	(Figure~\ref{fig:cancel-local-ordinary}).
	Subtracting two from each entry in rows two and three gives the
	rank-two rules (Figure~\ref{fig:contracted-emission}).
	\par\nobreak
	\begin{figure}[H]
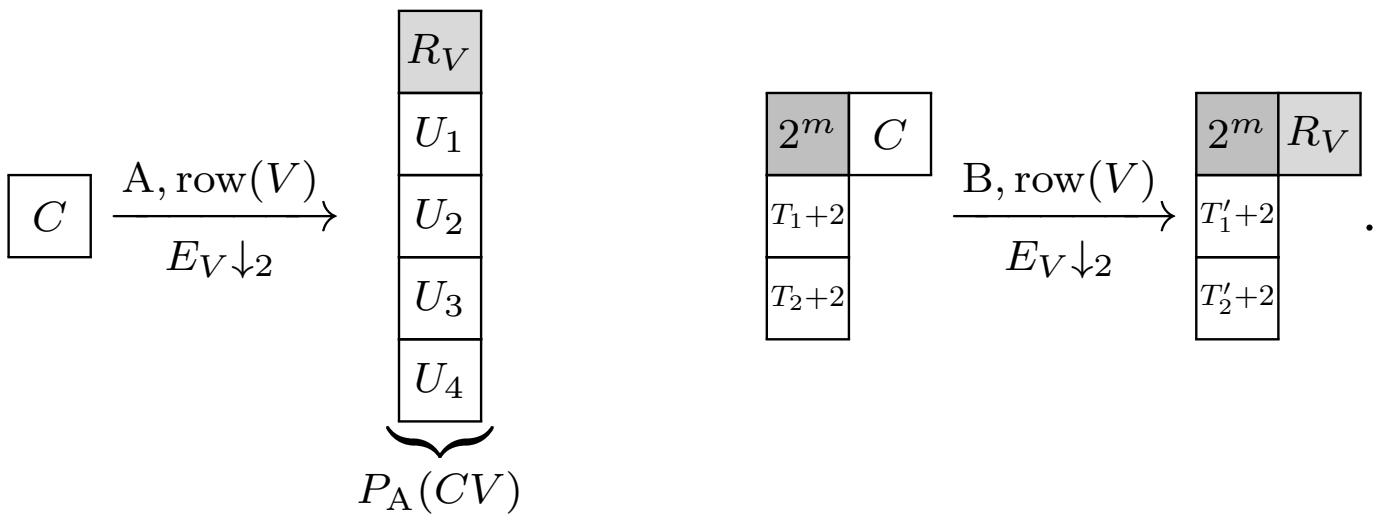

		\centering
		\[
		\begin{gathered}
			R_V=\PA(CV)_1,\qquad U=\PA(E_V),\qquad
			T'=T\xleftarrow{\mathrm B}(E_V-2),\\[4pt]
			\RunTableau{C}
			\xrightarrow[E_V\downarrow_2]{\mathrm A,\,\rw(V)}
			\underbrace{\RunTableau{*(entryshade)R_V\\U_1\\U_2\\U_3\\U_4}}_{\PA(CV)}
			\qquad\qquad
			\RunTableau{*(pathshade)2^m&C\\
				\FitTableauCell{T_1+2}\\\FitTableauCell{T_2+2}}
			\xrightarrow[E_V\downarrow_2]{\mathrm B,\,\rw(V)}
			\RunTableau{*(pathshade)2^m&*(entryshade)R_V\\
				\FitTableauCell{T'_1+2}\\\FitTableauCell{T'_2+2}} .
		\end{gathered}
		\]
		\caption{Ordinary and Berele insertion give the same first-row emission.}
		\label{fig:contracted-emission}
	\end{figure}
	As \(T\) varies, equality of the actions on \(\mathcal X\) gives
	\begin{equation}\label{eq:contracted-output}
		(R_P)_{>2}=(R_Q)_{>2},\qquad
		(E_P-2)\sim_2(E_Q-2).
	\end{equation}
	Since \(\PA(E_V-2)=\PA(CV)_{>1}-2\),
	\eqref{eq:knuth-action} gives the asserted rank-two equivalence.
	
	For \(C=\varepsilon\), both shifted lower tableaux have at most
	three rows, hence are normalized. Thus \eqref{eq:contracted-output}
	and Lemma~\ref{lem:rank-two-necessary} give the claims on \([3,6]\).
	Since \(q_{1,3}\) is constant on each class in \(\mathcal X\),
	\eqref{eq:interval-count-probe} with \(a=t=3\) and
	\(M>2\max\{|P|,|Q|\}\) gives
	\[
	\ct_2(P)=\ct_3(P)-\Delta^{G_3}_{1,3}(\rw(P))
	=\ct_3(Q)-\Delta^{G_3}_{1,3}(\rw(Q))=\ct_2(Q).
	\]
	All \(2\)'s lie in row one, so \eqref{eq:contracted-output} gives for every \(C\)
	\[
	\ct_2(R_P)=\ct_2(C)+\ct_2(P)=\ct_2(R_Q)
	\quad\Longrightarrow\quad R_P=R_Q.\qedhere
	\]
\end{proof}

For \(k\in\Z_{>0}\), set
\begin{equation}\label{eq:rank-three-pair}
	\begin{aligned}
		u_k&=463\,5^k2^k3,& U_k&=(2^k3;35^k;46),\\
		v_k&=643\,5^k2^k3,& V_k&=(2^k3;35^k;4;6).
	\end{aligned}
\end{equation}

\begin{figure}[H]
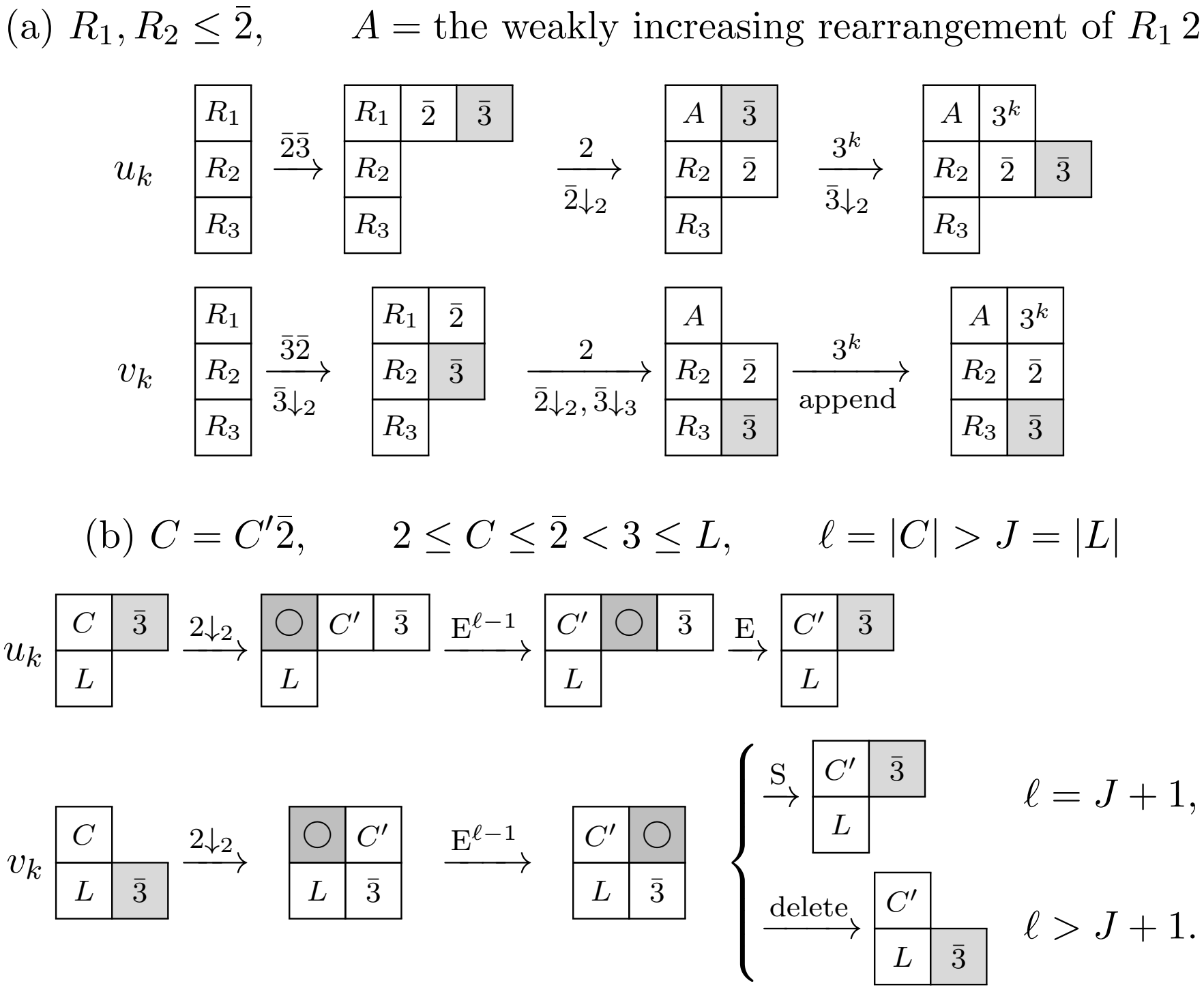

	\centering
	\[
	\begin{gathered}
		\text{(a) }R_1,R_2\le\bar2,\qquad
		A=\text{the weakly increasing rearrangement of }R_1\,2\\[4pt]
		\begin{array}{@{}r@{\quad}c@{\;}c@{\;}c@{\;}c@{\;}c@{\;}c@{\;}c@{}}
			u_k&
			\RunTableau{R_1\\R_2\\R_3}
			&\xrightarrow{\bar2\bar3}
			&\RunTableau{R_1 & \bar2 & *(entryshade)\bar3\\R_2\\R_3}
			&\xrightarrow[\bar2\downarrow_2]{2}
			&\RunTableau{A & *(entryshade)\bar3\\R_2 & \bar2\\R_3}
			&\xrightarrow[\bar3\downarrow_2]{3^k}
			&\RunTableau{A & 3^k\\R_2 & \bar2 & *(entryshade)\bar3\\R_3}\\ \noalign{\vskip 9pt}
			v_k&
			\RunTableau{R_1\\R_2\\R_3}
			&\xrightarrow[\bar3\downarrow_2]{\bar3\bar2}
			&\RunTableau{R_1 & \bar2\\R_2 & *(entryshade)\bar3\\R_3}
			&\xrightarrow[\bar2\downarrow_2,\,\bar3\downarrow_3]{2}
			&\RunTableau{A\\R_2 & \bar2\\R_3 & *(entryshade)\bar3}
			&\xrightarrow[\text{append}]{3^k}
			&\RunTableau{A & 3^k\\R_2 & \bar2\\R_3 & *(entryshade)\bar3}
		\end{array}
		\\[12pt]
		\text{(b) } C=C'\bar2,\qquad 2\le C\le\bar2<3\le L,\qquad
		\ell=|C|>J=|L|\\[4pt]
		\begin{array}{@{}r@{\;}c@{\;}c@{\;}c@{\;}c@{\;}c@{\;}l@{}}
			u_k&
			\RunTableau{C & *(entryshade)\bar3\\L}
			&\xrightarrow{2\downarrow_2}
			&\RunTableau{*(pathshade)\hole & C' & \bar3\\L}
			&\xrightarrow{\mathrm E^{\ell-1}}
			&\RunTableau{C' & *(pathshade)\hole & \bar3\\L}
			&\xrightarrow{\mathrm E}
			\RunTableau{C' & *(entryshade)\bar3\\L}\\ \noalign{\vskip 9pt}
			v_k&
			\RunTableau{C\\L & *(entryshade)\bar3}
			&\xrightarrow{2\downarrow_2}
			&\RunTableau{*(pathshade)\hole & C'\\L & \bar3}
			&\xrightarrow{\mathrm E^{\ell-1}}
			&\RunTableau{C' & *(pathshade)\hole\\L & \bar3}
			&\left\{\begin{array}{@{}ll@{}}
				\xrightarrow{\mathrm S}\RunTableau{C' & *(entryshade)\bar3\\L}
				&\ell=J+1,\\ \noalign{\vskip 5pt}
				\xrightarrow{\text{delete}}\RunTableau{C'\\L & *(entryshade)\bar3}
				&\ell>J+1.
			\end{array}\right.
		\end{array}
	\end{gathered}
	\]
	\caption{Prefix insertion and row-two cancellation in King letters.}
	\label{fig:merge-slide}
	\VisualPanelLabel{fig:merge-slide}{a}{fig:merge-slide-prefix}
	\VisualPanelLabel{fig:merge-slide}{b}{fig:merge-slide-cancellation}
\end{figure}

In Figure~\ref{fig:merge-slide}, \(R\) is the initial rank-three King tableau.
The pair \((C,L)\) in Figure~\ref{fig:merge-slide-cancellation} consists of rows two
and three without the extra \(\bar3\), initially \((R_2\bar2,R_3)\).
\par\nobreak

\begin{figure}[H]
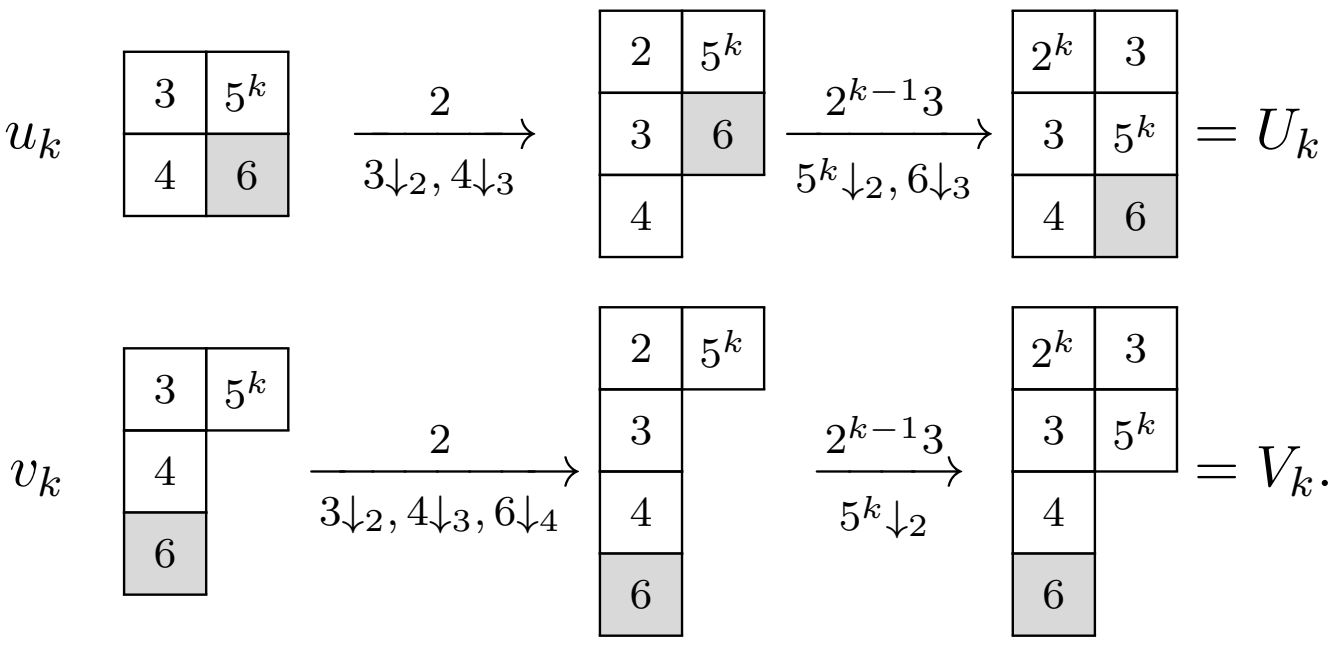

	\centering
	\[
	\begin{array}{@{}r@{\quad}c@{\;}c@{\;}c@{\;}c@{\;}l@{}}
		u_k&
		\RunTableau{3 & 5^k\\4 & *(entryshade)6}
		&\xrightarrow[3\downarrow_2,\,4\downarrow_3]{2}
		&\RunTableau{2 & 5^k\\3 & *(entryshade)6\\4}
		&\xrightarrow[5^k\downarrow_2,\,6\downarrow_3]{2^{k-1}3}
		&\RunTableau{2^k & 3\\3 & 5^k\\4 & *(entryshade)6}=U_k\\ \noalign{\vskip 9pt}
		v_k&
		\RunTableau{3 & 5^k\\4\\*(entryshade)6}
		&\xrightarrow[3\downarrow_2,\,4\downarrow_3,\,6\downarrow_4]{2}
		&\RunTableau{2 & 5^k\\3\\4\\*(entryshade)6}
		&\xrightarrow[5^k\downarrow_2]{2^{k-1}3}
		&\RunTableau{2^k & 3\\3 & 5^k\\4\\*(entryshade)6}=V_k.
	\end{array}
	\]
	\caption{Ordinary insertion of \(2^k3\).}
	\label{fig:rank-three-seed-suffix}
\end{figure}

For \(R=\varnothing\), the prefix in Figure~\ref{fig:merge-slide-prefix}
causes no cancellation. Inserting the suffix as in Figure~\ref{fig:rank-three-seed-suffix}
gives \(\PA(u_k)=U_k\) and \(\PA(v_k)=V_k\).
\par\nobreak

\begin{lemma}\label{lem:contract-family}
	For \(k\ge1\) we have \(u_k\sim_3 v_k\).
	Each normalized tableau \(P\) on \([2,6]\) satisfies
	\[
	P\text{ acts as }u_k\text{ on }\mathcal X
	\quad\Longleftrightarrow\quad P\in\{U_k,V_k\}.
	\]
\end{lemma}

\begin{proof}
	Fix a rank-three King tableau \(R\).
	If \(\rw(R)=wy\) with \(y>4\), then \(wy46\equiv_{\mathrm K}wy64\)
	gives equal outputs by \eqref{eq:knuth-action}.
	
	Suppose \(R_1\le4\). The first-row cuts in
	Figure~\ref{fig:merge-slide-prefix} are independent of \(R_2,R_3\).
	In Figure~\ref{fig:rank-three-ordinary-merge}, \(A\) is the weakly
	increasing rearrangement of \(R_1\,3\) and \(F\) the final first row.
	The first \(2\) bumps a~\(3\), so \(2^k\) leaves at least one \(5\)
	and the final \(3\) bumps a \(4\) or \(5\).
	Write the word bumped from \(A5^k\) by \(2^k3\) as \(3^p bW\),
	where \(b\) is its first letter greater than \(3\)
	(Figure~\ref{fig:rank-three-emissions}).
	\par\nobreak
	\begin{figure}[H]
		\centering
		\[
		\begin{gathered}
			\text{(a) }\quad p=\min\{k,1+\ct_3(R_1)\},\qquad
			b\in\{4,5\},\qquad W\in\{4,5\}^*\\[3pt]
			\RunTableau{R_1}
			\xrightarrow[46\downarrow_2]{463\,5^k}
			\RunTableau{A & *(entryshade)5^k}
			\xleftarrow[64\downarrow_2]{643\,5^k}
			\RunTableau{R_1}
			\qquad
			\RunTableau{A & *(entryshade)5^k}
			\xrightarrow[3^p bW\downarrow_2]{2^k3}
			\RunTableau{F}\\[9pt]
			\text{(b) }\quad x=b-2\in\{2,3\}\\[3pt]
			\begin{array}{@{}r@{\;}c@{\;}c@{\;}c@{\;}l@{}}
				\underbrace{\RunTableau{1&*(entryshade)4\\2}}_{\PA(241)}
				&\xrightarrow[4\downarrow_2]{1^{p-1}x}
				&\RunTableau{1^p & x\\2 & *(entryshade)4}
				&\xleftarrow[4\downarrow_2]{x}
				&\underbrace{\RunTableau{1^p&*(entryshade)4\\2}}_{\PA(1^{p-1}241)}
				\\ \noalign{\vskip 9pt}
				\underbrace{\RunTableau{1\\2\\*(entryshade)4}}_{\PA(421)}
				&\xrightarrow[\text{append}]{1^{p-1}x}
				&\RunTableau{1^p & x\\2\\*(entryshade)4}
				&\xleftarrow[\text{append}]{x}
				&\underbrace{\RunTableau{1^p\\2\\*(entryshade)4}}_{\PA(1^{p-1}421)}
			\end{array}
		\end{gathered}
		\]
		\caption{First-row emissions and ordinary tableaux of the shifted prefixes.}
		\label{fig:rank-three-ordinary-merge}
		\VisualPanelLabel{fig:rank-three-ordinary-merge}{a}{fig:rank-three-emissions}
		\VisualPanelLabel{fig:rank-three-ordinary-merge}{b}{fig:rank-three-quartics}
	\end{figure}
	Figure~\ref{fig:rank-three-quartics}, \eqref{eq:knuth-action}
	and Proposition~\ref{prop:sharp} with \((n,i,j)=(2,x,4)\) give
	\begin{equation}\label{eq:rank-three-shifted-pair}
		24\,1^p x\equiv_{\mathrm K}1^{p-1}241x
		\sim_2 1^{p-1}421x\equiv_{\mathrm K}42\,1^p x.
	\end{equation}
	Subtracting two from the emissions in Figure~\ref{fig:rank-three-emissions},
	as in Figure~\ref{fig:contracted-emission}, gives the two outer words
	in \eqref{eq:rank-three-shifted-pair} followed by \(W-2\).
	This common suffix preserves their rank-two equivalence
	(Figure~\ref{fig:rank-three-common-output}).
	\par\nobreak
	\begin{figure}[H]
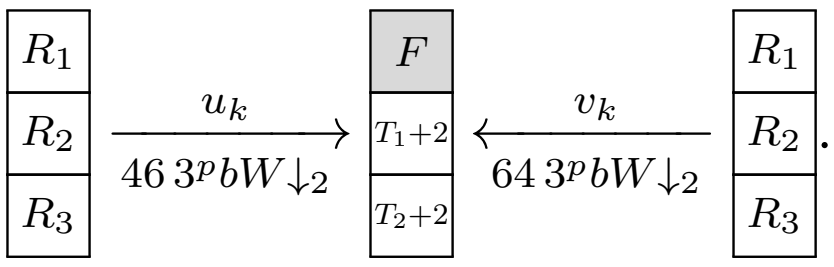

		\centering
		\[
		\begin{gathered}
			T=(R_{>1}-2)\xleftarrow{\mathrm B}\bigl(24\,1^p x\,(W-2)\bigr)
			=(R_{>1}-2)\xleftarrow{\mathrm B}\bigl(42\,1^p x\,(W-2)\bigr),\\[5pt]
			\RunTableau{R_1\\R_2\\R_3}
			\xrightarrow[46\,3^p bW\downarrow_2]{u_k}
			\RunTableau{*(entryshade)F\\
				\FitTableauCell{T_1+2}\\\FitTableauCell{T_2+2}}
			\xleftarrow[64\,3^p bW\downarrow_2]{v_k}
			\RunTableau{R_1\\R_2\\R_3}.
		\end{gathered}
		\]
		\caption{The two rank-three insertions for \(R_1\le4\).}
		\label{fig:rank-three-common-output}
	\end{figure}
	In both cases \(R\xleftarrow{\mathrm B}u_k=R\xleftarrow{\mathrm B}v_k\).
	Since \(R\) was arbitrary, \(u_k\sim_3 v_k\).

	Both \(U_k\) and \(V_k\) have fewer than five rows.
	Figure~\ref{fig:rank-three-seed-suffix} and \eqref{eq:knuth-action} give
	\[
	\rw(U_k)\sim_3 u_k\sim_3 v_k\sim_3\rw(V_k).
	\]
	All four words lie in \([2,6]^*\), so Lemma~\ref{lem:contract}
	gives the same action on \(\mathcal X\), proving \((\Leftarrow)\).
	
	Conversely, suppose \(P\) is normalized and acts as \(u_k\) on \(\mathcal X\).
	Lemma~\ref{lem:contracted-invariants} and \eqref{eq:rank-three-pair} give
	\[
	q_{3,6}(P)+q_{4,6}(P)=\ct_6(P)=1,\qquad
	q_{i,a}(P)=q_{i,a}(U_k)\quad
	((i,a)\notin\{(3,6),(4,6)\}).
	\]
	Thus \(P=U_k\) if \(q_{3,6}(P)=1\) and \(P=V_k\) otherwise.
	This proves \((\Rightarrow)\).
\end{proof}

\subsubsection{Synchronized reverse insertion}

We now work with ordinary tableaux on \([2,6]\).
Write \(X*Y=\PA(\rw(X)\rw(Y))\) and let \(D_5^pX\)
denote \(X\) with \(p\in\N\) full columns adjoined on the left.
Column insertion starts in the first column. Each incoming letter \(a\)
replaces the topmost entry \(y\ge a\) and sends \(y\) to the next column.
If there is no such entry, append \(a\) at the bottom and stop.
If \(a\) bumps \(y\) from a column \(C\), leaving \(C'\), then
\(a\,\cw(C)\equiv_{\mathrm K}\cw(C')y\).
Indeed, row insertion of either word gives \(C'\) with \(y\) to the
right of its top cell. An append gives \(a\,\cw(C)=\cw(C')\).
Thus column-inserting \(u\) from right to left into \(X\)
gives \(\PA(u\,\rw(X))\).

To reverse row or column insertion, delete a removable corner and carry
its entry \(z\) through successive rows or columns as in
Figure~\ref{fig:reverse-cuts}
\cite[DELETE and DELETE*, steps D1--D5]{Knuth}.
Take \(y=+\infty\) if absent. Eject the carry at the boundary.
\par\nobreak
\begin{figure}[H]
	\centering
	\[
	\begin{array}{|c|c|}
		\hline
		\text{Undo right multiplication} & \text{Undo left multiplication}\\ \hline
		\text{Rightmost }x<z\text{ in the preceding row}
		&\text{Bottommost }x\le z\text{ in the preceding column}\\ \hline
		\rule[-18pt]{0pt}{40pt}
		\RunTableau{*(pathshade)x & y}
		\xrightarrow[\text{carry }x]{z}
		\RunTableau{*(entryshade)z & y}
		&
		\RunTableau{*(pathshade)x\\y}
		\xrightarrow[\text{carry }x]{z}
		\RunTableau{*(entryshade)z\\y}\\ \hline
		x<z\le y & x\le z<y\\ \hline
	\end{array}
	\]
	\caption{Reverse row and column insertion.}
	\label{fig:reverse-cuts}
\end{figure}

Suppose \(P,Q\) act identically on \(\mathcal X\) and
\(\ct(P)=\ct(Q)\). By Lemma~\ref{lem:contracted-invariants},
their normalizations have equal content, so \(q_{5,6}(P)=q_{5,6}(Q)\).
Restoring these full columns gives
\begin{equation}\label{eq:raw-predecessor-agreement}
	q_{i,a}(P)=q_{i,a}(Q)
	\qquad\bigl((i,a)\notin\{(3,6),(4,6)\}\bigr).
\end{equation}
A reverse right step undoes row insertion, and a reverse left step
undoes column insertion. A reverse step is \emph{common} to two tableaux
if it has the same type and ejects the same letter in both.
Write \(P',Q'\) for the predecessors and \(r_P,r_Q\) for the
deleted corner rows. Equal contents remain equal.
If both pairs satisfy \eqref{eq:raw-predecessor-agreement}, then
\[
\underbrace{\mathbf1_{\{r_P=i\}}=|P_i|-|P'_i|
	=|Q_i|-|Q'_i|=\mathbf1_{\{r_Q=i\}}}_{\text{for all }i\notin\{3,4\}}
\quad\Longrightarrow\quad
r_P=r_Q\ \text{ or }\ \{r_P,r_Q\}=\{3,4\}.
\]

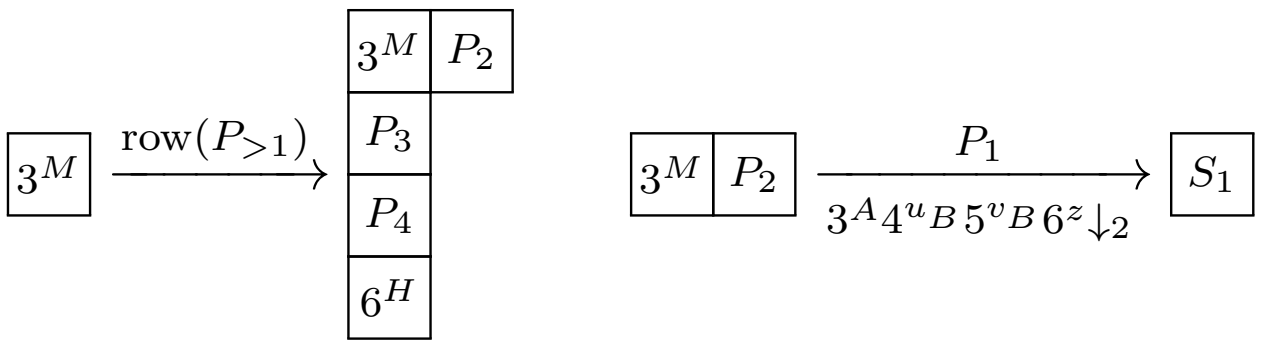
\begin{figure}[H]
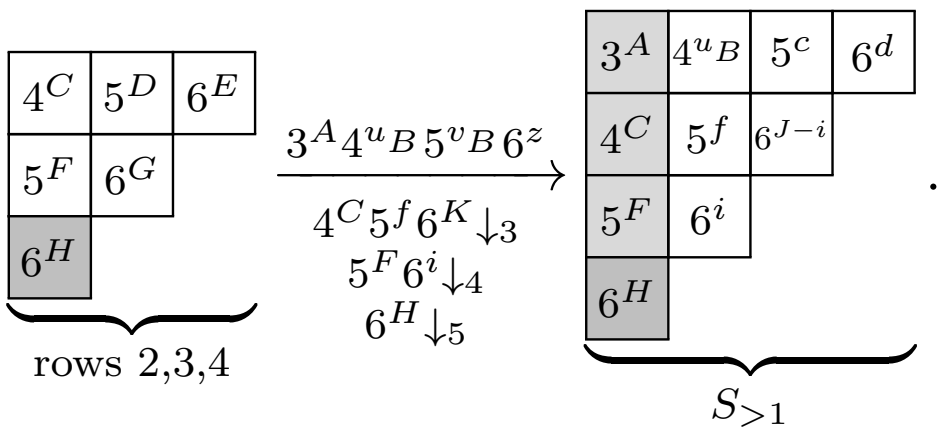

	\centering
	\[
	\begin{gathered}
		\RunTableau{3^M}
		\xrightarrow{\rw(P_{>1})}
		\RunTableau{3^M & P_2\\ P_3\\ P_4\\ 6^H}
		\qquad
		\RunTableau{3^M & P_2}
		\xrightarrow[3^A4^{u_B}5^{v_B}6^z\downarrow_2]{P_1}
		\RunTableau{S_1}\\[7pt]
		c=D-f+v_B,\qquad d=E-K+z,\qquad
		i=\min\{G,C-F+f\},\qquad J=G+K\\[5pt]
		\underbrace{\RunTableau{4^C & 5^D & 6^E\\5^F & 6^G\\ *(pathshade)6^H}}
		_{\text{rows }2,3,4}
		\xrightarrow[\substack{4^C5^f6^K\downarrow_3\\
			5^F6^i\downarrow_4\\6^H\downarrow_5}]
		{3^A4^{u_B}5^{v_B}6^z}
		\underbrace{\RunTableau{
				*(entryshade)3^A & \FitTableauCell{4^{u_B}} & 5^c & 6^d\\
				*(entryshade)4^C & 5^f & \FitTableauCell{6^{J-i}}\\
				*(entryshade)5^F & 6^i\\ *(pathshade)6^H}}_{S_{>1}} .
	\end{gathered}
	\]
	\caption{Ordinary insertion into \(3^M\) and the successive emissions.}
	\label{fig:rank-three-carrier}
\end{figure}

\paragraph{The invariant \(B(P)\).}
For an ordinary tableau \(P\), write \(q_{i,a}=q_{i,a}(P)\) and
\[
P_3=4^C5^D6^E,\qquad P_4=5^F6^G,\qquad P_5=6^H,\qquad
A=q_{1,2}\ge C\ge F\ge H .
\]
For \(M\ge A\), put \(S=\PA(3^M\rw(P))\).
Let \(B(P)\) be the value of \(\min\{i,\tau\}\) in
Lemma~\ref{lem:rank-two-necessary} for \((S_{>1}-2)^{\rm red}\)
at rank two. Set
\[
\begin{aligned}
	u_B&=\min\{q_{2,4},q_{1,3}\},&
	v_B&=\min\{q_{2,5},q_{1,3}-u_B+q_{1,4}\},\\
	f&=\min\{D,A-C+u_B\},&
	\eta&=A-C+u_B-f+v_B,\\
	K&=\min\{E,\eta\},&
	W&=D-f+v_B+\max\{u_B,f\}.
\end{aligned}
\]
Just before we insert \(P_1\), the first row is \(3^M P_2\)
(Figure~\ref{fig:complete-row-bumping}), so \(2^A\) bumps \(3^A\).
Let \(z\) count the \(6\)'s bumped from the first row during insertion
of \(P_1\). Figure~\ref{fig:rank-three-carrier} shows the successive
emissions obtained by iterating the cut in Figure~\ref{fig:cancel-local-ordinary}.
\par\nobreak
In the rank-two notation, deleting the \(H\) full columns of \(S_{>1}-2\) gives
\[
(b,e,h)=(u_B,C-H,F-H),\qquad
c+\max\{b,f\}=W,\qquad \tau\le C-F+f.
\]
Thus \eqref{eq:rank-two-clipping} yields
\begin{gather}
	B(P)=\min\{i,\tau\}
	=\min\{G,\,f+\min\{C-F,(G+K-W)_+\}\},
	\label{eq:sole-carrier-clip}\\
	E+G\le W\quad\Longrightarrow\quad B(P)=\min\{G,f\}.
	\label{eq:carrier-saturation}
\end{gather}
Formula~\eqref{eq:sole-carrier-clip} is independent of \(M\).
Adjoining a full column increases \(A,C,F,H\) by one and leaves
\(B(P)\) unchanged. Thus by Lemma~\ref{lem:contract} we may
normalize \(P,Q\). Apply Lemma~\ref{lem:contracted-invariants} with
prefix \(3^M\) for \(M\ge\max\{q_{1,2}(P),q_{1,2}(Q)\}\).
Rank-two reduction by \eqref{eq:determinant-free-representative}
and Lemma~\ref{lem:rank-two-necessary} give
\begin{equation}\label{eq:carrier-action-invariance}
	P,Q\text{ act identically on }\mathcal X
	\quad\Longrightarrow\quad B(P)=B(Q).
\end{equation}

\paragraph{The two reverse families.}
Fix \(k\in\Z_{>0}\) and \(a,b,c,d,e,s,t,u,v,w,\delta\in\N\).
By the column inequalities in \eqref{eq:ordinary-arrays},
Table~\ref{tab:left-reverse-family} defines a pair of tableaux
exactly when
\begin{equation}\label{eq:seed-left-gaps}
	\Delta:=a+1-b-k\ge w,\qquad
	b\ge c\ge d+\delta+1,\qquad d\ge e,\qquad w\le v,\qquad \delta\le t.
\end{equation}
\par\nobreak
\begin{table}[H]
	\centering
	\[
	\begin{array}{|c|c|c|}
		\hline
		i&P_i&Q_i\\ \hline
		1&\multicolumn{2}{c|}{2^a3^{s+1}4^t5^u6^{v-w}}\\ \hline
		2&\multicolumn{2}{c|}{3^b4^s5^{k+t}6^{u+w}}\\ \hline
		3&4^c5^s6^{t+1}&4^c5^s6^{t-\delta}\\ \hline
		4&5^d6^s&5^d6^{s+\delta+1}\\ \hline
		5&\multicolumn{2}{c|}{6^e}\\ \hline
	\end{array}
	\]
	\caption{The reverse left family.}
	\label{tab:left-reverse-family}
\end{table}
Adjoining a common full column increases \(a,b,c,d,e\) by one.
The terminal family for reverse right steps is the specialization
\begin{equation}\label{eq:seed-right-family}
	w=\delta=0,\qquad (a,b,c,d,e)=(k+p,1+p,1+p,p,p),\qquad p\in\N.
\end{equation}
An interval \(I\) contributes the row counts of the increasing column
with entry set \(I\), empty if \(I=\varnothing\).
In \eqref{eq:seed-right-family}, the row counts of \(U_k,V_k\)
in \eqref{eq:rank-three-pair} gain the contributions of \(p,s,t,u,v\)
copies of the columns with entry sets \([2,6],\ldots,[6,6]\), respectively.

\subsubsection{Peeling from the right}

\begin{lemma}\label{lem:seed-right-closure}
Suppose that a common reverse right step from \eqref{eq:seed-right-family}
gives predecessors with the same action on \(\mathcal X\). Then the
corner row \(r\) is common and the predecessor pair belongs to the
terminal family. In each tableau, the step replaces the row-count
contribution of \([7-r,6]\) by that of \([8-r,6]\).
\end{lemma}

\begin{proof}
By Table~\ref{tab:left-reverse-family} and
\eqref{eq:raw-predecessor-agreement}, unequal corner rows would
give \(\{r_P,r_Q\}=\{3,4\}\). The row-three corner is a \(6\)
on either side, since \(Q\) has such a corner only when \(t>0\).
Thus one side deletes a \(6\) in row three while the other bumps
an entry \(<6\), contradicting \eqref{eq:raw-predecessor-agreement}.

In each row \(j\), a carry \(z\) replaces the rightmost entry \(<z\)
(Figure~\ref{fig:reverse-cuts}). Let \(a_0\) be the last entry \(<5\)
in the common first row. Substituting \eqref{eq:seed-right-family}
into Table~\ref{tab:left-reverse-family} gives the lists in
Table~\ref{tab:reverse-right-carries}, ordered from ejection to deletion.
\par\nobreak
\begin{table}[H]
\centering
\[
\begin{array}{|c|c|c|}
\hline
 \text{corner row}&\text{condition}&\text{carry list}\\ \hline
 1&v>0&(6)\\ \hline
 2&u>0&(5,6)\\ \hline
 2&u=0,\ k\ge2&(a_0,5)\\ \hline
 3&t>0&(4,5,6)\\ \hline
 4&s>0&(3,4,5,6)\\ \hline
 5&p>0&(2,3,4,5,6)\\ \hline
\end{array}
\]
\caption{Synchronized carries for reverse right steps.}
\label{tab:reverse-right-carries}
\end{table}
Figure~\ref{fig:reverse-right-exception} traces the exceptional cut.
\par\nobreak
\begin{figure}[H]
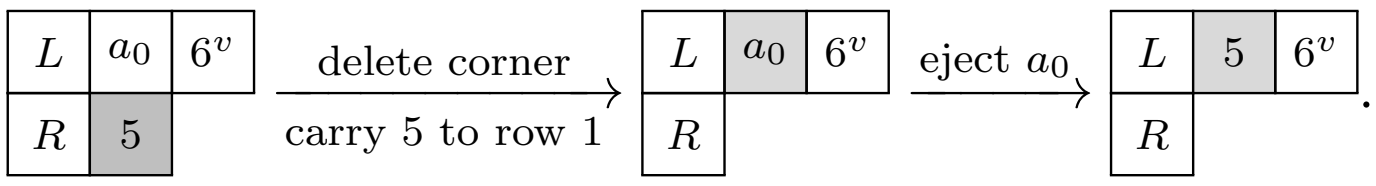

\centering
\[
\begin{gathered}
 u=0,\quad k\ge2,\qquad
La_0=2^{k+p}3^{s+1}4^t,\quad R5=3^{1+p}4^s5^{k+t},
\quad |L|=|R|\\[3pt]
 \RunTableau{L & a_0 & 6^v\\ R & *(pathshade)5}
 \xrightarrow[\text{carry }5\text{ to row }1]{\text{delete corner}}
 \RunTableau{L & *(entryshade)a_0 & 6^v\\R}
 \xrightarrow{\text{eject }a_0}
 \RunTableau{L & *(entryshade)5 & 6^v\\R}.
\end{gathered}
\]
\caption{Exceptional reverse right cut in rows one and two.}
\label{fig:reverse-right-exception}
\end{figure}
For the list \((a_0,5)\), the predecessors satisfy
\[
\begin{gathered}
 A-C=k-1,\quad C-F=1,\quad D=u_B=f=s,\quad v_B=t,\\
 \eta=k-1+t\ge t+1,\quad W=s+t,\qquad
 (E,G)=\begin{cases}
   (t+1,s), & P',\\
   (t,s+1), & Q'.
 \end{cases}
\end{gathered}
\]
Thus \(G+\min(E,\eta)=W+1\) on both sides.
By \eqref{eq:sole-carrier-clip}, \(B(P')=s\ne s+1=B(Q')\),
contrary to \eqref{eq:carrier-action-invariance}.

Each remaining list in Table~\ref{tab:reverse-right-carries}
replaces the contribution of \([7-r,6]\) by that of \([8-r,6]\)
in both tableaux. The positive \(r\)-th entry of \((v,u,t,s,p)\)
decreases by one and, for \(r>1\), the preceding entry increases by one.
Thus the predecessors remain in the terminal family
\eqref{eq:seed-right-family} with \(k\) unchanged.
\end{proof}

\subsubsection{Peeling from the left}

\begin{lemma}\label{lem:seed-left-closure}
	A common reverse left step on a pair in Table~\ref{tab:left-reverse-family}
	preserves the family and \(k\) if the predecessors act identically
	on \(\mathcal X\).
\end{lemma}

\begin{proof}
	Since \(\ct(P)=\ct(Q)\), the common ejection gives \(\ct(P')=\ct(Q')\).
	Thus \eqref{eq:raw-predecessor-agreement} holds for both pairs,
	so \(r_P=r_Q\) or \(\{r_P,r_Q\}=\{3,4\}\).
	
	For \(T\in\{P,Q\}\), set \(W_i^T(x)=|T_{i,\le x}|\) and \(W_6^T(x)=0\).
	When the carry is \(x=T(i,j+1)\), column \(j>0\) is still unchanged.
	Let \(L_\ell^T\) be the part of row \(\ell\) strictly to the left of
	column \(j\). We omit \(T\) for common values or a single tableau.
	Figures~\ref{fig:reverse-cuts} and~\ref{fig:reverse-left-descent}
	show how to select row \(i'\), taking \(z=+\infty\) if absent.
	\par\nobreak
	\begin{figure}[H]
		\centering
		\[
		\begin{gathered}
			i'=\max\{\ell\in[i,5]:W_\ell^T(x)\ge j\},\qquad
			y=T(i',j)\le x<z\quad(z=T(i'+1,j)\text{ if present})\\[3pt]
			\underbrace{\RunTableau{L_{i'} & *(pathshade)y\\\FitTableauCell{L_{i'+1}} & z}}_
			{\text{rows }i',i'+1\text{ through column }j}
			\xrightarrow[\text{carry }y]{x}
			\RunTableau{L_{i'} & *(entryshade)x\\\FitTableauCell{L_{i'+1}} & z}
			\qquad
			\begin{gathered}
				W_{i+1}^T(x)\le W_i^T(x-1)\le j,\\
				i'>i\iff j=W_i^T(x-1)=W_{i+1}^T(x).
			\end{gathered}
		\end{gathered}
		\]
		\caption{The bottommost eligible cell in column \(j\).}
		\label{fig:reverse-left-descent}
	\end{figure}
	The inequalities follow from column strictness and \(T(i,j+1)=x\).
	A \emph{descent} occurs when \(i'>i\). If the path has no descent,
	the step removes the first letter of the corner row.
	Table~\ref{tab:reverse-left-gaps} lists the gaps.
	\par\nobreak
	\begin{table}[H]
		\centering
		\[
		\begin{array}{|c|c|c|c|c|}
			\hline
			i\to i+1 & x=6 & x=5 & x=4 & x=3\\ \hline
			1\to2 & \Delta-w & \Delta & a+1-b & a-b\\ \hline
			2\to3 & (b-c+k-1,\,b-c+k+\delta) & b-c & b-c & -\\ \hline
			3\to4 & (c-d,\,c-d-\delta-1) & c-d & - & -\\ \hline
			4\to5 & d-e & - & - & -\\ \hline
		\end{array}
		\]
		\caption{Gaps \(W_i^T(x-1)-W_{i+1}^T(x)\), in \(P,Q\) order
			when distinct. A dash means that both widths vanish, so no descent
			is possible at a positive column.}
		\label{tab:reverse-left-gaps}
	\end{table}
	
	Set \(B_5=W_2(5)=b+s+k+t\) and \(B_4=W_2(4)=b+s\).
	Figure~\ref{fig:left-branch-windows} compares the two paths.
	\par\nobreak
	\begin{figure}[H]
		\centering
		\[
		\begin{gathered}
			\text{(a) }i=3,\quad j=c+s,\quad c=d+\delta+1,\quad t>\delta,\quad
			\chi=4+\mathbf1_{\{s>0\}}\\[3pt]
			\underbrace{\RunTableau{L_3 & *(pathshade)\chi\\ L_4^P}}_{P}
			\xrightarrow[\text{carry }\chi]{6}
			\RunTableau{L_3 & *(entryshade)6\\ L_4^P}
			\qquad\qquad
			\underbrace{\RunTableau{L_3 & \chi\\ L_4^Q & *(pathshade)6}}_{Q}
			\xrightarrow[\text{carry }6]{6}
			\RunTableau{L_3 & \chi\\ L_4^Q & *(entryshade)6}\\[8pt]
			\text{(b) }j=B_5,\quad b=c,\quad k=1,\quad \xi=P(1,j)=Q(1,j)\\[3pt]
			\underbrace{\RunTableau{L_1 & \xi\\ L_2 & 5\\ L_3^P & *(pathshade)6}}_{P}
			\xrightarrow[\text{carry }6]{6}
			\RunTableau{L_1 & \xi\\ L_2 & 5\\ L_3^P & *(entryshade)6}
			\qquad\qquad
			\underbrace{\RunTableau{L_1 & \xi\\ L_2 & *(pathshade)5\\ L_3^Q}}_{Q}
			\xrightarrow[\text{carry }5]{6}
			\RunTableau{L_1 & \xi\\ L_2 & *(entryshade)6\\ L_3^Q}\\[6pt]
			\text{(c) Row transitions in (b)}\qquad
			\begin{array}{|c|c|c|}
				\hline
				& P & Q\\ \hline
				u+w>0 & 2\to3 & 2\to2\\ \hline
				u+w=0,\ \Delta=w<v & 1\to3 & 1\to2\\ \hline
			\end{array}
		\end{gathered}
		\]
		\caption{Different choices for a carry \(6\) at the same column.}
		\label{fig:left-branch-windows}
		\VisualPanelLabel{fig:left-branch-windows}{a}{fig:left-branch-third-row}
		\VisualPanelLabel{fig:left-branch-windows}{b}{fig:left-branch-b5}
		\VisualPanelLabel{fig:left-branch-windows}{c}{fig:left-branch-b5-direct}
	\end{figure}
	
	\emph{Rows \(3,4,5\).}
	Row five ejects \(6\). A row-three corner ejects \(4\) except
	for \(Q\) in Figure~\ref{fig:left-branch-third-row}, where
	\(c+s=|Q_4|>e\) and \(Q_3\) loses a \(6\).
	For \(c=d+\delta+1\) and \(t=\delta\), row three of \(Q\)
	has no corner since \(|Q_3|=|Q_4|\).
	Row four ejects \(5\) for \(d>e\) and \(6\) for \(d=e\),
	descending to row five exactly when \(d=e>0\).
	Hence unequal corners require \((r_P,r_Q)=(4,3)\) in
	Figure~\ref{fig:left-branch-third-row}.
	For \(r_P=4\), put \(\epsilon=4-r_Q\). Then
	\[
	(P'_4,Q'_4)=
	\begin{cases}
		(5^{d-1}6^s,\,5^{d-1}6^{s+\delta+1+\epsilon}),&d>e,\\
		(5^d6^{s-1},\,5^d6^{s+\delta+\epsilon}),&d=e.
	\end{cases}
	\]
	When \(d=e\), the first two rows are unchanged, so
	\(u_B=s\) and \(v_B=\min\{k+t,t+1\}=t+1\).
	Since \(D=s\), this gives \(f=s\) and \(W=s+t+1\).
	
	\emph{Rows \(1,2\).}
	A first-row corner ejects \(2\) if \(\Delta>w\).
	For \(\Delta=w\), a first-row corner sends \(6\) down at \(W_1(5)\), since
	\[
	\Delta=w,\qquad |P_1|-|P_2|=v-w>0,\qquad
	W_1(5)=W_2(6)=B_5+u+w.
	\]
	The remaining paths from rows one and two reach \(B_5\) with carry \(6\)
	unless they start by deleting the \(5\) at \(B_5\).
	By Table~\ref{tab:reverse-left-gaps}, a carry \(6\) at \(B_5\)
	selects row two on both sides unless \(b=c,\ k=1\).
	In this exceptional case (Figures~\ref{fig:left-branch-b5}
	and~\ref{fig:left-branch-b5-direct}), the path in \(P\) stays in
	rows \(\ge3\) from \(B_5\) onwards, while the carry in \(Q\) stays \(\le5\).
	Thus \(q_{2,6}(Q')-q_{2,6}(P')=1\), contradicting
	\eqref{eq:raw-predecessor-agreement}.
	
	Both paths therefore carry \(5\) from \(B_5\), transferring one \(6\)
	from row one to row two precisely for a row-one start.
	If \(b>c\), both gaps for \(x=5,4\) are positive, so \(3\) is ejected.
	If \(b=c\), the paths descend at \(B_4=c+s\).
	Figure~\ref{fig:reverse-left-b4} uses \(E,G\) of the starting tableau.
	\par\nobreak
	\begin{figure}[H]
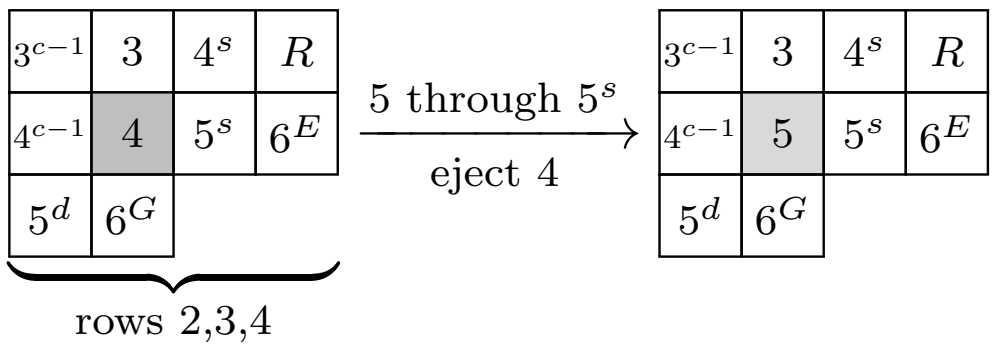

		\centering
		\[
		\begin{gathered}
			R=5^{k+t-1}6^{u+w+\mathbf1_{\{r_P=1\}}},\qquad
			B_4=W_3(5)=c+s,\quad W_4(5)=d<c,\quad W_4(4)=0\\[3pt]
			\underbrace{\RunTableau{
					\FitTableauCell{3^{c-1}} & 3 & 4^s & R\\
					\FitTableauCell{4^{c-1}} & *(pathshade)4 & 5^s & 6^E\\5^d&6^G}}
			_{\text{rows }2,3,4}
			\xrightarrow[\text{eject }4]{5\text{ through }5^s}
			\RunTableau{\FitTableauCell{3^{c-1}} & 3 & 4^s & R\\
				\FitTableauCell{4^{c-1}} & *(entryshade)5 & 5^s & 6^E\\5^d&6^G}
		\end{gathered}
		\]
		\caption{Descent at \(B_4\), including \(s=0\).}
		\label{fig:reverse-left-b4}
	\end{figure}
	
	For a descent at \(B_4\), both predecessors therefore satisfy
	\[
	C=c-1,\quad A-C=\Delta+k,\quad D=s+1,\quad u_B=s,\quad
	v_B=\min\{k+t-1,t+1\}\ge t.
	\]
	In both cases of Table~\ref{tab:reverse-left-exclusions},
	\eqref{eq:carrier-saturation} gives \(B(P')\ne B(Q')\),
	contrary to \eqref{eq:carrier-action-invariance}.
	\par\nobreak
	\begin{table}[H]
		\centering
		\[
		\begin{array}{|c|c|c|c|c|c|}
			\hline
			\text{case}& f&W&E+G&(q_{4,6}(P'),q_{4,6}(Q'))&(B(P'),B(Q'))\\ \hline
			r_P=4,\ d=e &s&s+t+1&s+t&(s-1,s+\delta+\epsilon)&(s-1,s)\\ \hline
			\text{descent at }B_4&s+1&s+1+v_B&s+t+1&(s,s+\delta+1)&(s,s+1)\\ \hline
		\end{array}
		\]
		\caption{Values of \(B\) on the predecessors. A row-four corner
			of \(P\) requires \(s>0\) when \(d=e\).}
		\label{tab:reverse-left-exclusions}
	\end{table}
	
	Table~\ref{tab:reverse-left-updates} records the remaining steps.
	\par\nobreak
	\begin{table}[H]
		\centering
		\[
		\begin{array}{|c|l|c|l|}
			\hline
			(r_P,r_Q)&\text{condition}&\text{ejection}&\text{parameter change}\\ \hline
			(1,1)&\Delta>w&2&a\gets a-1\\ \hline
			(1,1)&\Delta=w<v,\ b>c&3&(b,w)\gets(b-1,w+1)\\ \hline
			(2,2)&b>c&3&b\gets b-1\\ \hline
			(3,3)&c>d+\delta+1&4&c\gets c-1\\ \hline
			(4,4)&d>e&5&d\gets d-1\\ \hline
			(4,3)&d>e,\ t>\delta,\ c=d+\delta+1&5&(d,\delta)\gets(d-1,\delta+1)\\ \hline
			(5,5)&e>0&6&e\gets e-1\\ \hline
		\end{array}
		\]
		\caption{Common reverse left steps remaining after the exclusions.}
		\label{tab:reverse-left-updates}
	\end{table}
	The coupled updates fix \(\Delta-w\) and \(d+\delta\), respectively.
	Thus every update preserves \eqref{eq:seed-left-gaps}, so
	\((P',Q')\) belongs to the same family with \(k\) unchanged.
\end{proof}

\begin{example}[Reverse column insertion]
	Each panel of Figure~\ref{fig:reverse-left-asymmetric} starts with
	its own pair \(P,Q\) from Table~\ref{tab:left-reverse-family} at \(k=1\).
	\par\nobreak
	\begin{figure}[H]
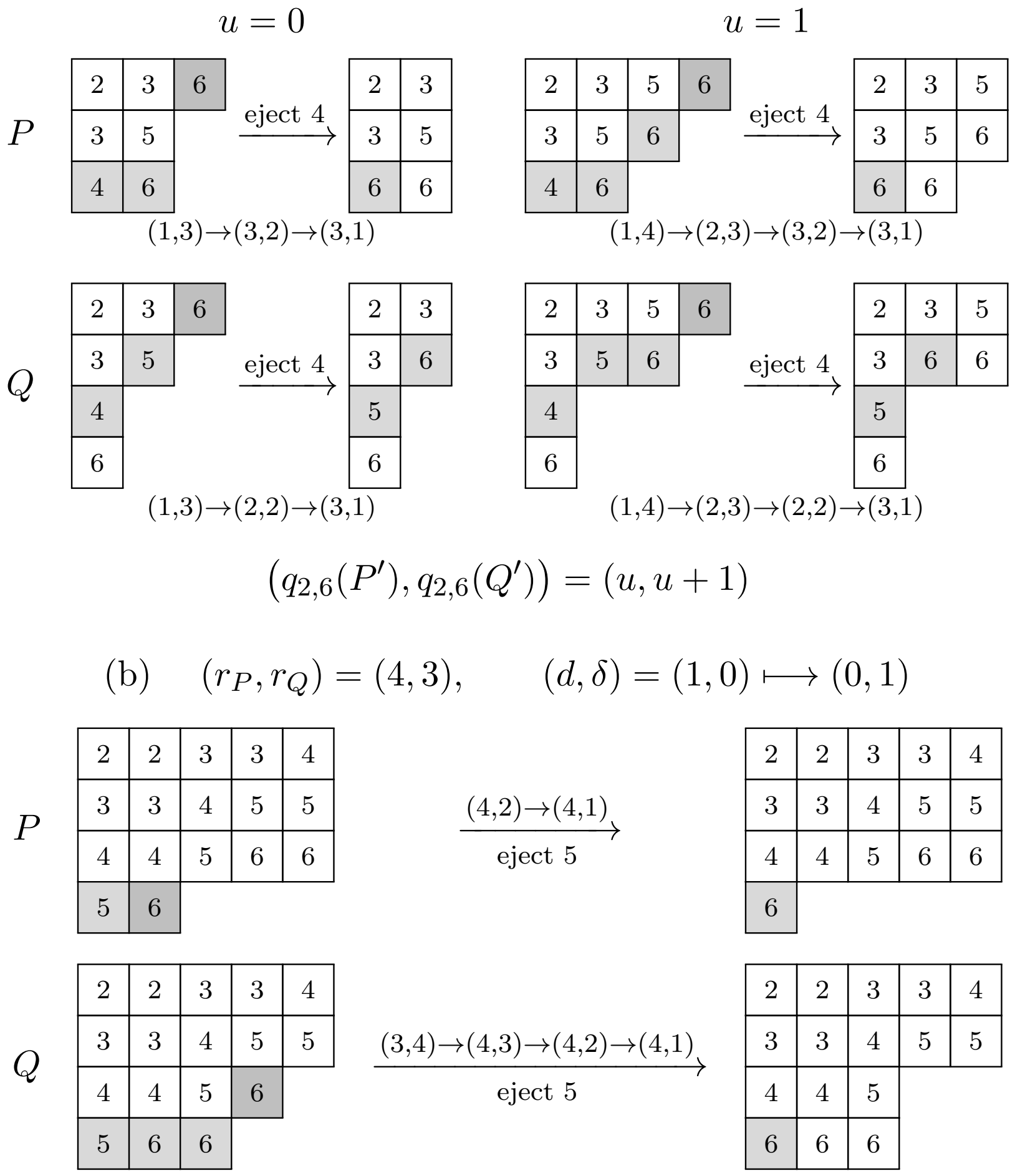

		\centering
		\[
		\begin{gathered}
			\text{(a) }\quad
			P=\PA(\rw(U_1)(65)^u6),\quad Q=\PA(\rw(V_1)(65)^u6),
			\qquad \Delta=w=0,\quad B_5=|P_{2,\le5}|=2\\[3pt]
			\begin{array}{@{}r@{\quad}c@{\qquad}c@{}}
				&u=0&u=1\\[4pt]
				P&
				\underset{(1,3)\to(3,2)\to(3,1)}
				{\RunTableau{2&3&*(pathshade)6\\3&5\\*(entryshade)4&*(entryshade)6}
					\xrightarrow{\text{eject }4}
					\RunTableau{2&3\\3&5\\*(entryshade)6&6}}
				&
				\underset{(1,4)\to(2,3)\to(3,2)\to(3,1)}
				{\RunTableau{2&3&5&*(pathshade)6\\3&5&*(entryshade)6\\*(entryshade)4&*(entryshade)6}
					\xrightarrow{\text{eject }4}
					\RunTableau{2&3&5\\3&5&6\\*(entryshade)6&6}}
				\\ \noalign{\vskip 10pt}
				Q&
				\underset{(1,3)\to(2,2)\to(3,1)}
				{\RunTableau{2&3&*(pathshade)6\\3&*(entryshade)5\\*(entryshade)4\\6}
					\xrightarrow{\text{eject }4}
					\RunTableau{2&3\\3&*(entryshade)6\\*(entryshade)5\\6}}
				&
				\underset{(1,4)\to(2,3)\to(2,2)\to(3,1)}
				{\RunTableau{2&3&5&*(pathshade)6\\3&*(entryshade)5&*(entryshade)6\\*(entryshade)4\\6}
					\xrightarrow{\text{eject }4}
					\RunTableau{2&3&5\\3&*(entryshade)6&6\\*(entryshade)5\\6}}
			\end{array}\\[6pt]
			\bigl(q_{2,6}(P'),q_{2,6}(Q')\bigr)=(u,u+1)\\[12pt]
			\text{(b) }\quad (r_P,r_Q)=(4,3),\qquad
			(d,\delta)=(1,0)\longmapsto(0,1)\\[4pt]
			\begin{array}{@{}r@{\quad}c@{\quad}c@{\quad}c@{}}
				P&
				\RunTableau{2&2&3&3&4\\3&3&4&5&5\\4&4&5&6&6\\*(entryshade)5&*(pathshade)6}
				&\xrightarrow[\text{eject }5]{(4,2)\to(4,1)}
				&\RunTableau{2&2&3&3&4\\3&3&4&5&5\\4&4&5&6&6\\*(entryshade)6}
				\\ \noalign{\vskip 9pt}
				Q&
				\RunTableau{2&2&3&3&4\\3&3&4&5&5\\4&4&5&*(pathshade)6\\*(entryshade)5&*(entryshade)6&*(entryshade)6}
				&\xrightarrow[\text{eject }5]{(3,4)\to(4,3)\to(4,2)\to(4,1)}
				&\RunTableau{2&2&3&3&4\\3&3&4&5&5\\4&4&5\\*(entryshade)6&6&6}
			\end{array}
		\end{gathered}
		\]
		\caption{Dark shading marks the deleted corner. Light shading marks
			the remaining path on the left and changed entries on the right.}
		\label{fig:reverse-left-asymmetric}
		\VisualPanelLabel{fig:reverse-left-asymmetric}{a}{fig:reverse-left-b5-example}
		\VisualPanelLabel{fig:reverse-left-asymmetric}{b}{fig:reverse-left-asymmetric-branch}
	\end{figure}
	
	In Figure~\ref{fig:reverse-left-b5-example}, the paths diverge at \(B_5\).
	Since \(\ct(P')=\ct(Q')\) and \(q_{2,6}(P')\ne q_{2,6}(Q')\),
	\eqref{eq:raw-predecessor-agreement} rules out equal actions on \(\mathcal X\).
	
	For the \((4,3)\) update of Table~\ref{tab:reverse-left-updates}
	in Figure~\ref{fig:reverse-left-asymmetric-branch},
	put \(R=(22334;33455;4456;66)\). Ordinary insertion gives
	\[
	\begin{pmatrix}
		\PA(432\,u_1(654)^2\,3) & \PA(432\,v_1(654)^2\,3)\\
		\PA(43\,u_1(654)^2\,23) & \PA(43\,v_1(654)^2\,23)
	\end{pmatrix}
	=\begin{pmatrix}P'&R\\R&Q'\end{pmatrix}.
	\]
	By Lemma~\ref{lem:contract-family} and \eqref{eq:knuth-action},
	\(\rw(P')\sim_3\rw(R)\sim_3\rw(Q')\).
	Thus \(P',Q'\) act identically on \(\mathcal X\) by Lemma~\ref{lem:contract}.
\end{example}

\paragraph{The length bound.}
\begin{lemma}[Short-relator obstruction]\label{lem:contract-degree}
	Let \(L,P,Q,R\) be ordinary tableaux on \([2,6]\) such that
	\(P,Q\) act identically on \(\mathcal X\).
	If \(k\ge1\) and \(m\in\N\) satisfy
	\[
	L*P*R=D_5^mU_k,\qquad L*Q*R=D_5^mV_k,
	\]
	then \(|P|=|Q|\ge2k+4\), with equality precisely when
	\((P,Q)=(U_k,V_k)\).
\end{lemma}

\begin{proof}
	By additivity of content and \eqref{eq:rank-three-pair},
	\(\ct(P)-\ct(Q)=\ct(U_k)-\ct(V_k)=0\).
	
	For each \(X\in\{P,Q\}\), column-insert \(\rw(L)\) into \(X\) from right
	to left, then row-insert \(\rw(R)\) from left to right.
	Reversing these insertions (Figure~\ref{fig:reverse-undo-contexts})
	gives intermediate tableaux
	\(\PA(\alpha\,\rw(X)\,\beta)\),
	where \(\alpha\) is a common suffix of \(\rw(L)\) and
	\(\beta\) a common prefix of \(\rw(R)\).
	Hence each pair has equal contents and, by
	\eqref{eq:knuth-action} and the hypothesis on \(P,Q\),
	equal actions on \(\mathcal X\).
	
	The pair at the start of the reversal satisfies \eqref{eq:seed-right-family} with
	\(p=m\) and \(s=t=u=v=0\).
	Lemmas~\ref{lem:seed-right-closure}
	and~\ref{lem:seed-left-closure} therefore place
	\((P,Q)\) in Table~\ref{tab:left-reverse-family}
	with \(k\) unchanged.
	By \eqref{eq:seed-left-gaps},
	\(b\ge c\ge1\) and \(a\ge b+k-1\ge k\).
	\par\nobreak
	\begin{figure}[H]
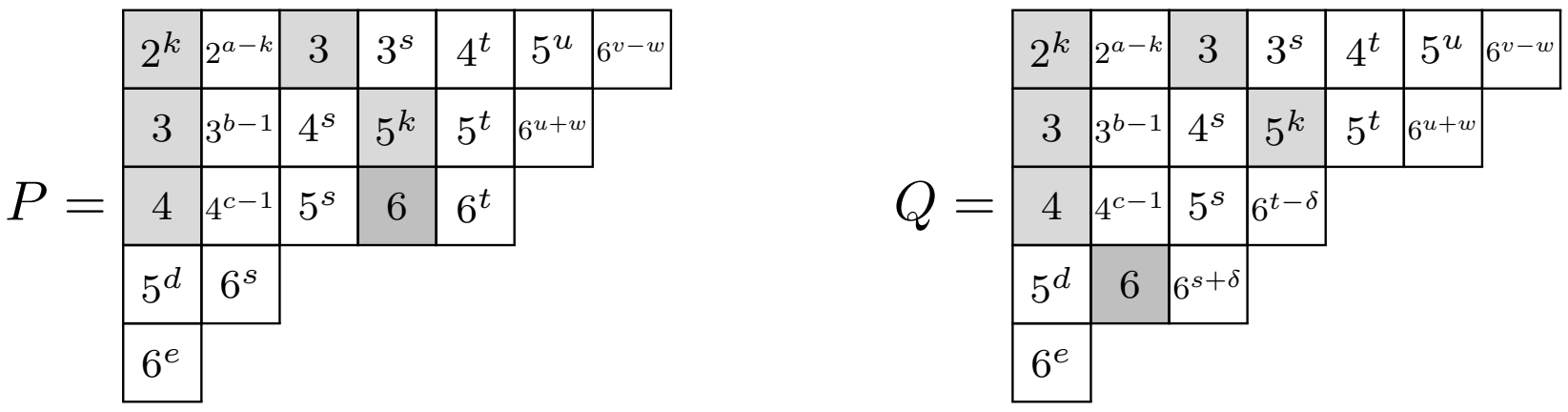

		\centering
		\[
		\begin{gathered}
			\begin{pmatrix}D_5^mU_k\\D_5^mV_k\end{pmatrix}
			\xrightarrow[\rw(R)\text{ from right to left}]{\text{reverse row insertion}}
			\begin{pmatrix}L*P\\L*Q\end{pmatrix}
			\xrightarrow[\rw(L)\text{ from left to right}]{\text{reverse column insertion}}
			\begin{pmatrix}P\\Q\end{pmatrix}
			\\[9pt]
			P=\RunTableau{
				*(entryshade)2^k & \FitTableauCell{2^{a-k}} & *(entryshade)3 & 3^s & 4^t & 5^u & \FitTableauCell{6^{v-w}}\\
				*(entryshade)3 & \FitTableauCell{3^{b-1}} & 4^s & *(entryshade)5^k & 5^t & \FitTableauCell{6^{u+w}}\\
				*(entryshade)4 & \FitTableauCell{4^{c-1}} & 5^s & *(pathshade)6 & 6^t\\
				5^d & 6^s\\
				6^e}
			\qquad\qquad
			Q=\RunTableau{
				*(entryshade)2^k & \FitTableauCell{2^{a-k}} & *(entryshade)3 & 3^s & 4^t & 5^u & \FitTableauCell{6^{v-w}}\\
				*(entryshade)3 & \FitTableauCell{3^{b-1}} & 4^s & *(entryshade)5^k & 5^t & \FitTableauCell{6^{u+w}}\\
				*(entryshade)4 & \FitTableauCell{4^{c-1}} & 5^s & \FitTableauCell{6^{t-\delta}}\\
				5^d & *(pathshade)6 & \FitTableauCell{6^{s+\delta}}\\
				6^e}
		\end{gathered}
		\]
		\caption{Removing the common contexts. The shaded blocks give the
			row counts of \(U_k\) and \(V_k\), respectively.}
		\label{fig:reverse-undo-contexts}
	\end{figure}
	Counting the shaded entries gives
	\[
	|P|=|Q|\ge(k+1)+(k+1)+2=2k+4.
	\]
	Equality holds exactly when all unshaded blocks are empty,
	that is, when \((P,Q)=(U_k,V_k)\).
\end{proof}

\begin{theorem}\label{thm:rank3-nonfinite}
	For every \(k\ge1\), the relation \(u_k\sim_3v_k\) cannot be
	generated by sound relators of length \(<2k+4\), even with
	free full-column moves.
\end{theorem}

\begin{proof}
	For \(z\in[6]^*\), put \(\pi(z)=\PA(z^\circ)^{\rm red}\),
	with reduction on \([2,6]\).
	By \eqref{eq:knuth-action} and Lemma~\ref{lem:contract},
	\(\pi(z)\) acts as \(z^\circ\) on \(\mathcal X\).
	Column reading and the centrality of \(D_5\) give
	\(\pi(\ell x r)
	=\bigl(\pi(\ell)*\pi(x)*\pi(r)\bigr)^{\rm red}\).
	Since \(D_6^\circ=D_5\), free full-column moves preserve \(\pi\).
	
	Consider any derivation from \(u_k\) to \(v_k\) by sound
	relators and free full-column moves.
	By Lemmas~\ref{lem:contract} and~\ref{lem:contract-family},
	every intermediate word \(z\) satisfies
	\(\pi(z)\in\{U_k,V_k\}\).
	By Figure~\ref{fig:rank-three-seed-suffix},
	\(\pi(u_k)=U_k\ne V_k=\pi(v_k)\).
	
	Let \(\ell x r\longrightarrow\ell y r\) be the first step
	changing \(\pi\).
	Put \((L,P,Q,R)=(\pi(\ell),\pi(x),\pi(y),\pi(r))\).
	Then \(L*P*R=D_5^{m_1}U_k\) and
	\(L*Q*R=D_5^{m_2}V_k\) for some \(m_1,m_2\in\N\).
	
	Since \(x\sim_3 y\), Lemmas~\ref{lem:contract}
	and~\ref{lem:contracted-invariants} give equal actions
	of \(P,Q\) on \(\mathcal X\) and \(\ct(P)=\ct(Q)\).
	Together with \(\ct(U_k)=\ct(V_k)\), this gives \(m_1=m_2\).
	Since \(|\pi(z)|\le |z|\), Lemma~\ref{lem:contract-degree}
	yields \(\min\{|x|,|y|\}\ge |P|=|Q|\ge2k+4\).
	Hence every such derivation requires a relator of length
	at least \(2k+4\).
\end{proof}

\subsection{Lifting the obstruction to higher ranks}

Fix \(m\ge2\) and set \(\widehat X=X+2\).
Let \(R\) be a possibly empty row on \([2m]\) and \(z\in[2,2m]^*\).
Ordinary insertion of \(z\) into \(R\) produces the row \(\tau_z(R)\)
and the emission \(\widehat{\beta_R(z)}\), where \(\beta_R(z)\in[2m-2]^*\).
No \(2\) is bumped.

For \(z\in[2m]^*\), set \(\Phi(z)=\beta_{\varepsilon}(z^\circ)\).

\begin{lemma}\label{lem:descent}
	For \(a,b\in[2m]^*\) and every possibly empty row \(R\) on
	\([3,2m]\), we have
	\[
	a\sim_m b\quad\Longrightarrow\quad
	\begin{cases}
		\tau_{a^\circ}(R)_{>2}=\tau_{b^\circ}(R)_{>2},\\
		\beta_R(a^\circ)\sim_{m-1}\beta_R(b^\circ).
	\end{cases}
	\]
	Under \(\Phi\), derivations by sound relators descend to rank
	\(m-1\) without increasing relator lengths.
	Free full-column moves descend to free full-column moves.
\end{lemma}

\begin{proof}
	For any rank-\((m-1)\) King tableau \(K\), put
	\(p=|K_1|+\max\{\ct_1(a),\ct_1(b)\}\).
	Since \(\widehat K_1\ge3\), we can apply \eqref{eq:padding-erasure}
	to the King tableau \((2^{|K_1|}R;\widehat K)\).
	For \(z\in\{a,b\}\), insertion of \(z^\circ\) is ordinary in row one.
	In the lower rows, subtracting two sends \((2i+1,2i+2)\) in row \(i+1\)
	to \((2i-1,2i)\) in row \(i\) and preserves all slide comparisons
	(Figure~\ref{fig:descent-two-stage}).
	\par\nobreak
	\begin{figure}[H]
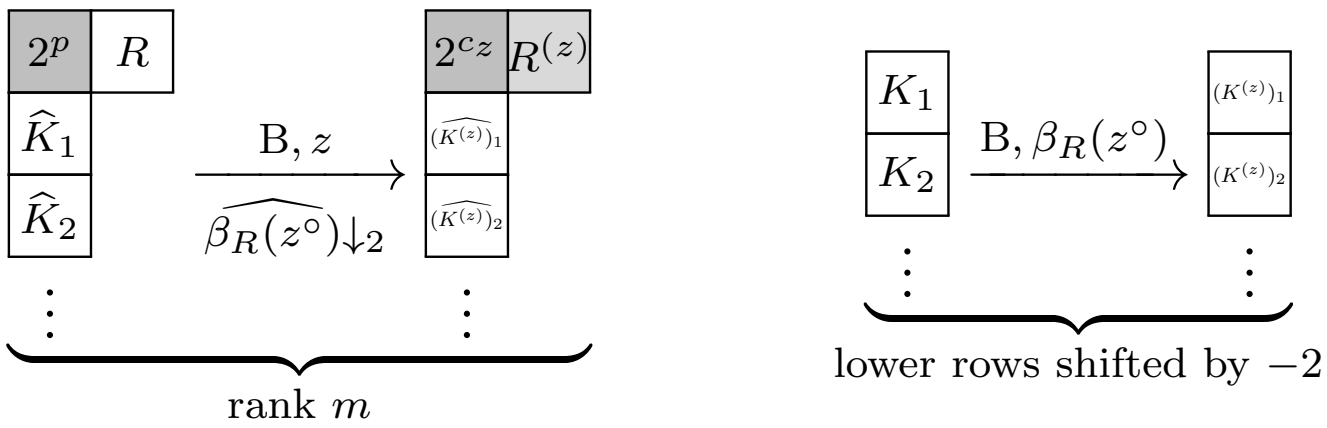

		\centering
		\[
		\begin{gathered}
			c_z=p-\ct_1(z)+\ct_2(z),\qquad R^{(z)}=\tau_{z^\circ}(R)_{>2},
			\qquad K^{(z)}=K\xleftarrow{\mathrm B}\beta_R(z^\circ)
			\\[4pt]
			\underbrace{\RunTableau{*(pathshade)2^p & R\\ \widehat K_1\\ \widehat K_2\\ \none[\vdots]}
				\xrightarrow[\widehat{\beta_R(z^\circ)}\downarrow_2]{\mathrm B,\,z}
				\RunTableau{*(pathshade)2^{c_z} & *(entryshade)R^{(z)}\\
					\FitTableauCell{\widehat{(K^{(z)})_1}}\\ \FitTableauCell{\widehat{(K^{(z)})_2}}\\ \none[\vdots]}}
			_{\text{rank }m}
			\qquad\qquad
			\underbrace{\RunTableau{K_1\\K_2\\\none[\vdots]}
				\xrightarrow{\mathrm B,\,\beta_R(z^\circ)}
				\RunTableau{\FitTableauCell{(K^{(z)})_1}\\\FitTableauCell{(K^{(z)})_2}\\\none[\vdots]}}
			_{\text{lower rows shifted by }-2}
		\end{gathered}
		\]
		\caption{First-row padding and the shifted insertion. Omit absent rows.}
		\label{fig:descent-two-stage}
	\end{figure}
	If \(a\sim_m b\), then \(R^{(a)}=R^{(b)}\) and \(K^{(a)}=K^{(b)}\).
	Since \(K\) was arbitrary, \(\beta_R(a^\circ)\sim_{m-1}\beta_R(b^\circ)\).
	
	For \(L,z,S\in[2m]^*\), write each state in
	Figure~\ref{fig:descent-context-emissions} as \((2^cR;\widehat K)\)
	with \(R>2\), using primes for successive states.
	Each input bumps at most one first-row letter, regardless of the leading \(2\)'s.
	\par\nobreak
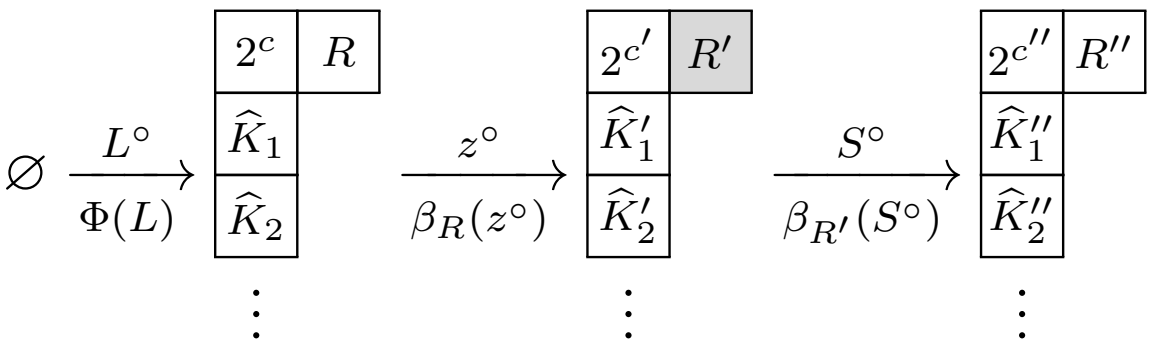
	\begin{figure}[H]
		\centering
		\[
		\begin{gathered}
			\varnothing
			\xrightarrow[\Phi(L)]{L^\circ}
			\RunTableau{2^c & R\\ \widehat K_1\\ \widehat K_2\\ \none[\vdots]}
			\xrightarrow[\beta_R(z^\circ)]{z^\circ}
			\RunTableau{2^{c'} & *(entryshade)R'\\ \widehat K'_1\\ \widehat K'_2\\ \none[\vdots]}
			\xrightarrow[\beta_{R'}(S^\circ)]{S^\circ}
			\RunTableau{2^{c''} & R''\\ \widehat K''_1\\ \widehat K''_2\\ \none[\vdots]}
			\\[5pt]
			R'=\tau_{z^\circ}(R)_{>2},\qquad
			\Phi(LzS)=\Phi(L)\,\underbrace{\beta_R(z^\circ)}_{\text{length }\le |z|}\,
			\beta_{R'}(S^\circ).
		\end{gathered}
		\]
		\caption{King tableaux with shifted emissions under the arrows.}
		\label{fig:descent-context-emissions}
	\end{figure}
	For \(a\sim_m b\), both choices give the same \(R'\).
	The middle relator is sound and has length \(\le\max\{|a|,|b|\}\).
	Iterate and omit trivial steps to obtain the claimed descent.
	
	In \(D_{2m}^\circ\), the initial \(2m\) is appended.
	Each subsequent \(j\) bumps the leftmost \(j+1\).
	In Figure~\ref{fig:descent-full-column}, \(K\) is the current
	lower tableau shifted by \(-2\).
	\par\nobreak
	\begin{figure}[H]
		\centering
		\[
		\begin{gathered}
			j=2m-1,\ldots,2,\qquad K'=K\xleftarrow{\mathrm B}(j-1)\\[3pt]
			\RunTableau{2^c & \FitTableauCell{R_{\le j}} & *(pathshade)\FitTableauCell{j+1}
				& \FitTableauCell{R_{>j}}\\
				\widehat K_1\\ \widehat K_2\\ \none[\vdots]}
			\xrightarrow[(j+1)\downarrow_2]{\mathrm B,\,j}
			\RunTableau{2^c & \FitTableauCell{R_{\le j}} & *(entryshade)j
				& \FitTableauCell{R_{>j}}\\
				\widehat K'_1\\ \widehat K'_2\\ \none[\vdots]}
			\\[5pt]
			\tau_{D_{2m}^\circ}(R)=2R,\qquad
			\beta_R(D_{2m}^\circ)=(2m-2)\cdots1=D_{2m-2}.
		\end{gathered}
		\]
		\caption{The first row bumps \(j+1\), which enters the lower tableau as \(j-1\).}
		\label{fig:descent-full-column}
	\end{figure}
	Thus \(R'=R\) for \(z=D_{2m},\varepsilon\), and the factorization in
	Figure~\ref{fig:descent-context-emissions} gives the free move
	\[
	\Phi(LD_{2m}S)=\Phi(L)\,D_{2m-2}\,\beta_R(S^\circ)
	\quad\longleftrightarrow\quad
	\Phi(L)\,\beta_R(S^\circ)=\Phi(LS).\qedhere
	\]
\end{proof}

For \(u\in[2,2m-2]^*\), set
\[
 E(u)=\prod_{a=2}^{2m-2}(a+1)^{\ct_a(u)},
\]
with factors in increasing order of \(a\).

\begin{lemma}\label{lem:lift}
	For \(x,u,v\in[2,2m-2]^*\) we have
	\[
	\Phi(\widehat x E(x))\equiv_{\mathrm K}x,\qquad
	u\sim_{m-1}v
	\quad\Longleftrightarrow\quad
	\widehat u E(u)\sim_m\widehat v E(v).
	\]
\end{lemma}

\begin{proof}
	Fix a rank-\(m\) King tableau \(T\) and set \(E=E(x)\).
	Since \(\widehat x E\ge3\), first-row insertion skips \(T_{1,\le3}\).
	Put \(R=(T_1)_{>3}\), \(A=\tau_{\widehat x}(R)\),
	\(W=\widehat{\beta_R(\widehat x)}\) and \(F=\widehat{\beta_A(E)}\).
	Since \(E\) is weakly increasing, successive insertion cuts move
	strictly to the right. Thus \(F\) is a subsequence of \(A\).
	
	For \(a\in[4,2m]\), put \(b=a-1\) and \(s=\ct_{a-2}(x)\).
	Write \(T\xleftarrow{\mathrm B}\widehat x E_{<b}
	=(La^{h_a}H;\widehat K)\) with \(L\le b<a<H\).
	Figure~\ref{fig:lift-padding-block} traces the block \(b^s\).
	\par\nobreak
	\begin{figure}[H]
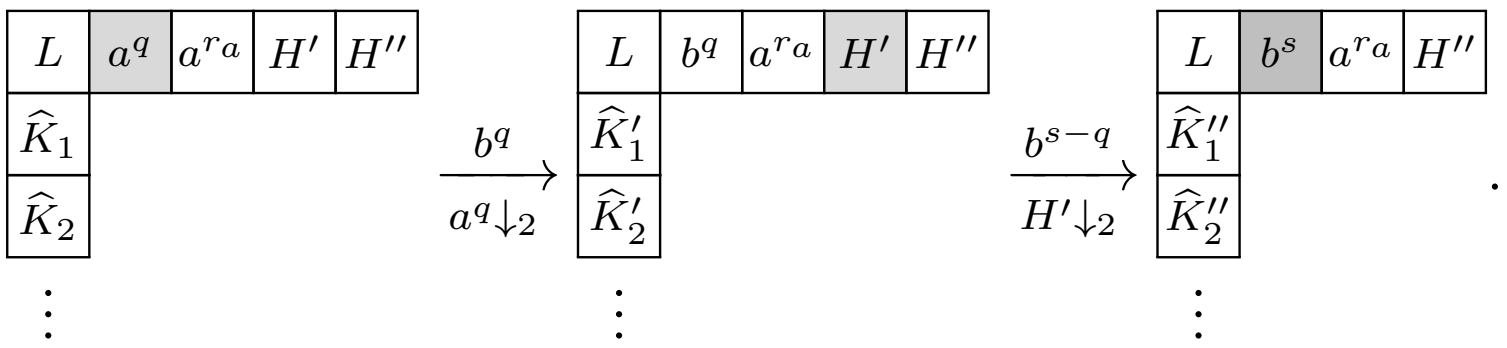

		\centering
		\[
		\begin{gathered}
			q=\min\{s,h_a\},\quad r_a=h_a-q,\quad (s-q)r_a=0,\quad
			H=H'H'',\quad |H'|=\min\{s-q,|H|\}\\[3pt]
			K'=K\xleftarrow{\mathrm B}(a-2)^q,\qquad
			K''=K'\xleftarrow{\mathrm B}(H'-2)\\[4pt]
			\RunTableau{L & *(entryshade)a^q & a^{r_a} & H' & H''\\
				\widehat K_1\\ \widehat K_2\\ \none[\vdots]}
			\xrightarrow[a^q\downarrow_2]{b^q}
			\RunTableau{L & b^q & a^{r_a} & *(entryshade)H' & H''\\
				\widehat K'_1\\ \widehat K'_2\\ \none[\vdots]}
			\xrightarrow[H'\downarrow_2]{b^{s-q}}
			\RunTableau{L & *(pathshade)b^s & a^{r_a} & H''\\
				\widehat K''_1\\ \widehat K''_2\\ \none[\vdots]}.
		\end{gathered}
		\]
		\caption{The block \(b^s\) bumps \(a^q H'\). Any remaining \(b\)'s append.}
		\label{fig:lift-padding-block}
	\end{figure}
	In \(E\), the letters before the block \(b^s\) are \(<a\)
	and those after it are \(\ge a\).
	Hence \(h_a\le\ct_a(A)\) and, by first-row content conservation,
	\begin{equation}\label{eq:lift-survivors}
		r_a=\ct_a(A)-\ct_a(F)=(h_a-s)_+
		\le(\ct_a(A)-s)_+=(\ct_a(R)-\ct_a(W))_+.
	\end{equation}
	
	Delete \(r_a\) copies of each \(a\) from \(R\) to obtain \(R'\).
	Suppose \(R\) and \(R'\) emit the same word on a prefix of \(\widehat x\).
	The updated rows still differ by \(r_a\) copies of each \(a\).
	If the next input appends in the computation from \(R\), it appends in both.

	Otherwise, suppose the computation from \(R\) bumps \(a\) for the
	\(j\)-th time. If \(r_a=0\), the two \(a\)-counts agree.
	If \(r_a>0\), the row obtained from \(R'\) contains at least
	\(\ct_a(R')-j+1\ge\ct_a(W)-j+1>0\) copies by
	\eqref{eq:lift-survivors}. Deletion cannot introduce a smaller
	eligible letter, so both rows emit \(a\).
	Thus \(\widehat{\beta_{R'}(\widehat x)}=W\) by induction.
	The weakly increasing words \(\tau_{\widehat x}(R')\) and \(F\) have
	the same content by \eqref{eq:lift-survivors}, so they agree
	(Figure~\ref{fig:lift-original-copies}).
	\par\nobreak
	\begin{figure}[H]
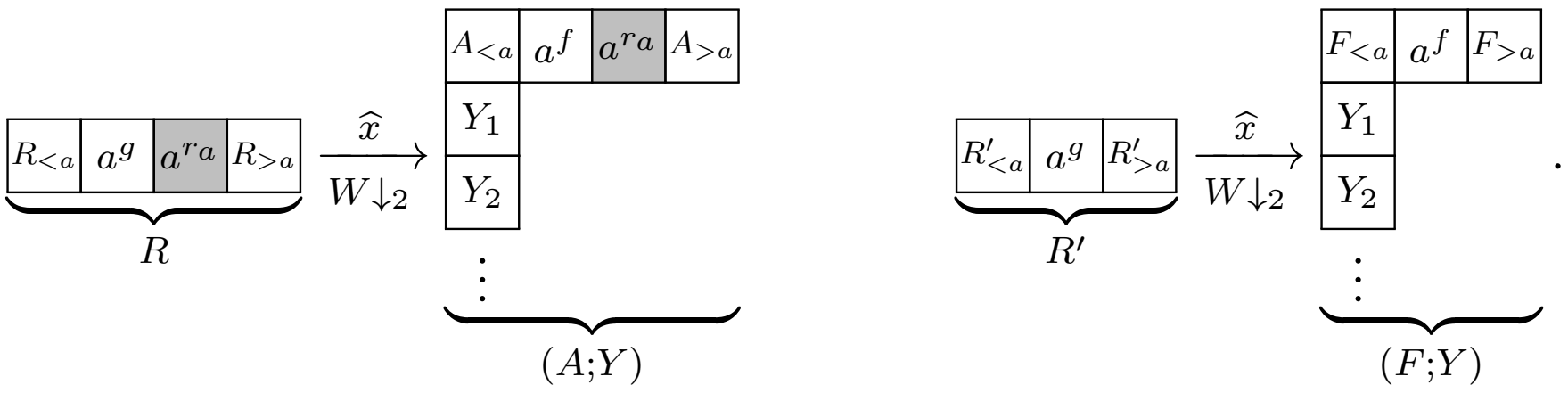

		\centering
		\[
		\begin{gathered}
			Y=\PA(W),\qquad g=\ct_a(R'),\quad f=\ct_a(F)
			\qquad(4\le a\le2m)\\[4pt]
			\underbrace{\RunTableau{\FitTableauCell{R_{<a}} & a^g & *(pathshade)a^{r_a} &
					\FitTableauCell{R_{>a}}}}_{R}
			\xrightarrow[W\downarrow_2]{\widehat x}
			\underbrace{\RunTableau{\FitTableauCell{A_{<a}} & a^f & *(pathshade)a^{r_a} &
					\FitTableauCell{A_{>a}}\\
					Y_1\\Y_2\\\none[\vdots]}}_{(A;Y)}
			\qquad\qquad
			\underbrace{\RunTableau{\FitTableauCell{R'_{<a}} & a^g &
					\FitTableauCell{R'_{>a}}}}_{R'}
			\xrightarrow[W\downarrow_2]{\widehat x}
			\underbrace{\RunTableau{\FitTableauCell{F_{<a}} & a^f &
					\FitTableauCell{F_{>a}}\\
					Y_1\\Y_2\\\none[\vdots]}}_{(F;Y)}.
		\end{gathered}
		\]
		\caption{Ordinary insertion before and after deletion,
			with common emission \(W\) and lower tableau \(Y\).}
		\label{fig:lift-original-copies}
	\end{figure}
	Row reading of \((F;Y)\) and Knuth's theorem give
	\begin{equation}\label{eq:lift-emission}
		R'\widehat x\equiv_{\mathrm K}\rw(Y)F\equiv_{\mathrm K}WF
		=\widehat{\beta_R(\widehat x E)}
		\quad\Longrightarrow\quad
		\beta_R(\widehat x E)\equiv_{\mathrm K}(R'-2)x .
	\end{equation}
	For \(R=\varepsilon\) we have \(R'=\varepsilon\), so
	\eqref{eq:lift-emission} gives \(\Phi(\widehat x E)\equiv_{\mathrm K}x\).
	The reverse implication now follows from Lemma~\ref{lem:descent}
	with the empty row and \eqref{eq:knuth-action}.
	
	Suppose \(u\sim_{m-1}v\). Neither ordinary insertion tableau
	has a full column, since both words omit \(1\).
	Theorem~\ref{thm:content}(1) gives \(\ct(u)=\ct(v)\).
	Applying \(u\sim_{m-1}v\) to the row \(R-2\) gives
	\(\tau_{\widehat u}(R)=\tau_{\widehat v}(R)\)
	since first-row insertion is ordinary.
	Both choices of \(x\) therefore give the same \(A,E,F\)
	and, by \eqref{eq:lift-survivors}, the same \(R'\).

	Shifting the lower rows as in Figure~\ref{fig:descent-two-stage}
	and applying \eqref{eq:lift-emission} and \eqref{eq:knuth-action}, we obtain
	\[
	\begin{aligned}
		(T\xleftarrow{\mathrm B}\widehat x E)_1
		&=T_{1,\le3}\,\tau_E(A),\\
		(T\xleftarrow{\mathrm B}\widehat x E)_{>1}-2
		&=(T_{>1}-2)\xleftarrow{\mathrm B}\bigl((R'-2)x\bigr).
	\end{aligned}
	\]
	Both right-hand sides agree for \(x=u,v\) by \(u\sim_{m-1}v\).
	Since \(T\) was arbitrary, we obtain
	\(\widehat u E(u)\sim_m\widehat v E(v)\).
\end{proof}

\begin{example}[Lifting from rank three to rank four]
	For \(k=1\) in \eqref{eq:rank-three-pair}, take
	\[
	E=E(u_1)=E(v_1)=344567,\qquad
	R=(55),\quad K=(4),\quad T=(R;\widehat K).
	\]
	Figure~\ref{fig:lift-rank-four} traces the insertion of \(\widehat x E\)
	into \(T\) for \(x\in\{u_1,v_1\}\).
	In \(A=\tau_{\widehat x}(R)\), \(5_o\) denotes the \(5\) inherited
	from \(R\) and \(5_n\) a \(5\) inserted by \(\widehat x\).
	\par\nobreak
	\begin{figure}[H]
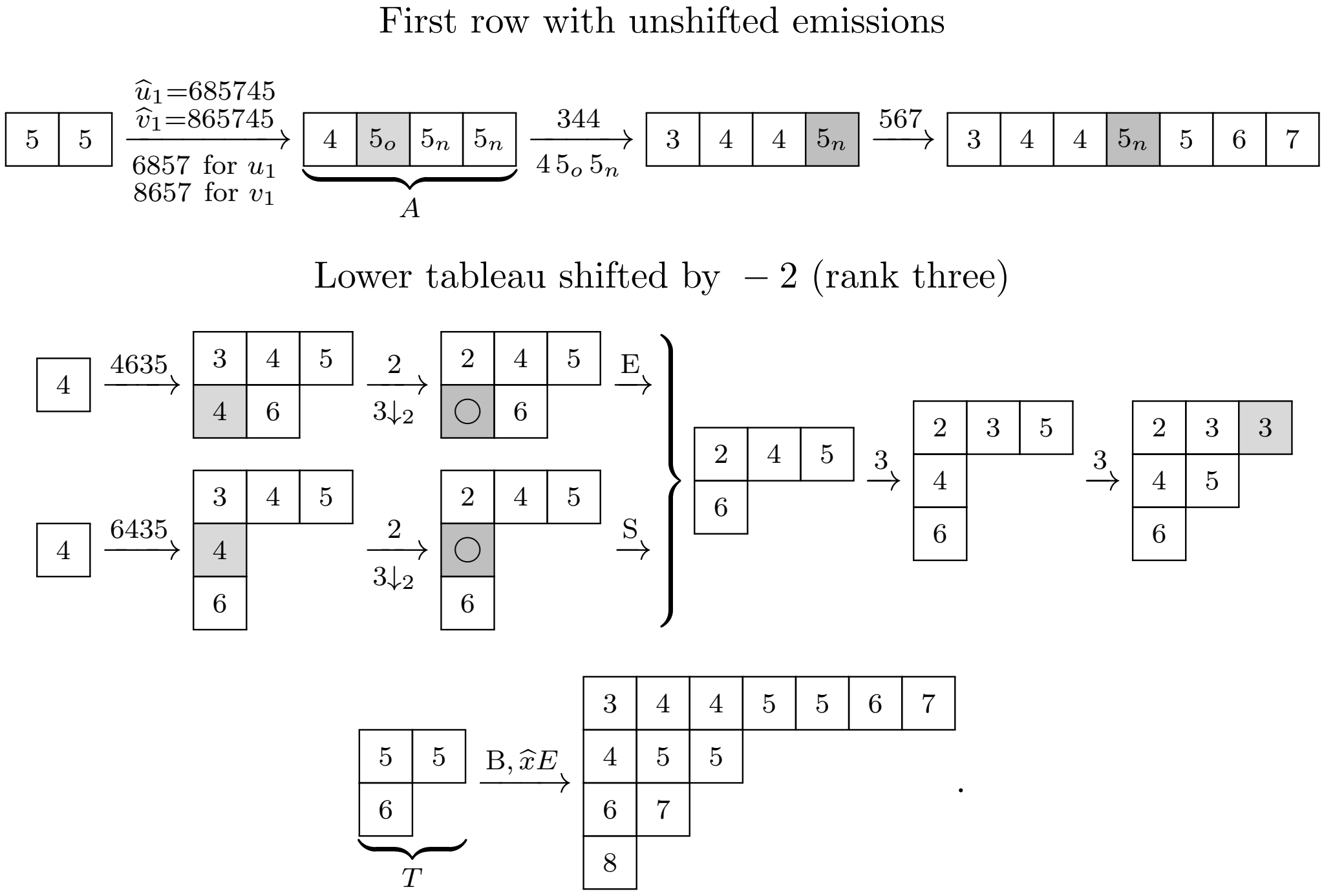

		\centering
		\[
		\begin{gathered}
			\text{First row with unshifted emissions}\\[4pt]
			\RunTableau{5 & 5}
			\xrightarrow[\substack{6857\ \text{for }u_1\\8657\ \text{for }v_1}]
			{\substack{\widehat u_1=685745\\\widehat v_1=865745}}
			\underbrace{\RunTableau{4 & *(entryshade)5_o & 5_n & 5_n}}_{A}
			\xrightarrow[4\,5_o\,5_n]{344}
			\RunTableau{3 & 4 & 4 & *(pathshade)5_n}
			\xrightarrow{567}
			\RunTableau{3 & 4 & 4 & *(pathshade)5_n & 5 & 6 & 7}
			\\[7pt]
			\text{Lower tableau shifted by }-2\text{ (rank three)}\\[4pt]
			\left.
			\begin{array}{@{}c@{\;}c@{\;}c@{\;}c@{\;}c@{\;}c@{}}
				\RunTableau{4}
				&\xrightarrow{4635}&
				\RunTableau{3 & 4 & 5\\ *(entryshade)4 & 6}
				&\xrightarrow[3\downarrow_2]{2}&
				\RunTableau{2 & 4 & 5\\ *(pathshade)\hole & 6}
				&\xrightarrow{\mathrm E}\\
				\noalign{\vskip 9pt}
				\RunTableau{4}
				&\xrightarrow{6435}&
				\RunTableau{3 & 4 & 5\\ *(entryshade)4\\ 6}
				&\xrightarrow[3\downarrow_2]{2}&
				\RunTableau{2 & 4 & 5\\ *(pathshade)\hole\\ 6}
				&\xrightarrow{\mathrm S}
			\end{array}
			\right\}
			\RunTableau{2 & 4 & 5\\ 6}
			\xrightarrow{3}
			\RunTableau{2 & 3 & 5\\ 4\\ 6}
			\xrightarrow{3}
			\RunTableau{2 & 3 & *(entryshade)3\\ 4 & 5\\ 6}
			\\[9pt]
			\underbrace{\RunTableau{5 & 5\\ 6}}_{T}
			\xrightarrow{\mathrm B,\,\widehat x E}
			\RunTableau{3 & 4 & 4 & 5 & 5 & 6 & 7\\ 4 & 5 & 5\\ 6 & 7\\ 8}.
		\end{gathered}
		\]
		\caption{The two paths meet after an east slide in one tableau and a south slide in the other.}
		\label{fig:lift-rank-four}
	\end{figure}
	By \eqref{eq:lift-survivors}, \(r_5=3-2=1\) and \(r_a=0\)
	for \(a\ne5\), so \(R'=(5)\).
	Figure~\ref{fig:lift-original-copies} and \eqref{eq:lift-emission} give
	\[
	\begin{aligned}
		\tau_{\widehat x}(R')&=455=\widehat{\beta_A(E)},\\
		\beta_R(\widehat x E)&=x\,3\equiv_{\mathrm K}3x
		\qquad(x\in\{u_1,v_1\}).
	\end{aligned}
	\]
\end{example}

\begin{theorem}\label{thm:nonfinite-all-ranks}
	For every \(m\ge3\) and \(k\ge1\) there exist
	\(u,v\in[2,2m]^*\) satisfying
	\[
	u\sim_m v,\qquad |u|=|v|=2^{m-3}(2k+4).
	\]
	The relation \(u\sim_m v\) cannot be generated by sound
	relators on \([2m]\) of length \(<2k+4\), even with
	free full-column moves.
\end{theorem}

\begin{proof}
	Fix \(k\ge1\) and induct on \(m\).
	For \(m=3\), the pair \eqref{eq:rank-three-pair}
	satisfies both assertions by Lemma~\ref{lem:contract-family}
	and Theorem~\ref{thm:rank3-nonfinite}.
	
	For \(m>3\), let \(u,v\in[2,2m-2]^*\) be a pair
	given by induction. Set
	\(U=\widehat u E(u)\) and \(V=\widehat v E(v)\).
	By Lemma~\ref{lem:lift} and \(|E(x)|=|x|\), we have
	\[
	U,V\in[3,2m]^*,\qquad U\sim_m V,\qquad
	|U|=|V|=2|u|=2^{m-3}(2k+4).
	\]
	
	Suppose a derivation from \(U\) to \(V\) uses only
	sound relators of length \(<2k+4\) and free full-column moves.
	By Lemma~\ref{lem:descent}, its image under \(\Phi\)
	is a rank-\((m-1)\) derivation with the same length bound
	and free full-column moves.
	Lemma~\ref{lem:lift} gives
	\[
	u\equiv_{\mathrm K}\Phi(U)
	\longleftrightarrow\cdots\longleftrightarrow
	\Phi(V)\equiv_{\mathrm K}v.
	\]
	The Knuth relations are sound by \eqref{eq:knuth-action}
	and have length \(3<2k+4\).
	This contradicts the induction hypothesis.
\end{proof}

\begin{corollary}\label{cor:finite-presentation}
	The monoid \(M_n\) is finitely presented if and only if \(n\le2\).
	For \(n\ge3\), the congruence
	\[
	\{(u,v)\in[2n]^*\times[2n]^*:
	u\sim_n v,\ \ct(u)=\ct(v)\}
	\]
	is not finitely generated.
\end{corollary}

\begin{proof}
	Theorem~\ref{thm:rank-two-finite} covers \(n\le2\).
	
	Suppose \(n\ge3\). The witnesses in
	Theorem~\ref{thm:nonfinite-all-ranks} omit \(1\), so their
	ordinary insertion tableaux are determinant-free.
	By Theorem~\ref{thm:content}(1), they have equal content.
	Since \(k\) is arbitrary, the relator-length bound rules out
	finite generation of both \(\sim_n\) and its equal-content
	subcongruence.
	
	A finite presentation of \(M_n\) would yield one on \([2n]\)
	by finitely many Tietze transformations.
	This would make \(\sim_n\) finitely generated, a contradiction.
\end{proof}

\section*{Tool Use}

The author used ChatGPT to check the proofs in this paper.
All numbered results have been formally verified in Lean~4
using Mathlib.

\end{document}